\documentclass[12pt]{amsart}
\usepackage{amssymb}
\usepackage[shortlabels]{enumitem}
\usepackage[all]{xy}
\usepackage{xcolor}
\usepackage[margin=1in]{geometry} 
\usepackage{graphicx}
\usepackage{hyperref}
\usepackage{mathrsfs}
\usepackage{eucal}
\usepackage[normalem]{ulem}
\usepackage{contour}
\usepackage{dsfont}
\hypersetup{bookmarksdepth=2}
\hypersetup{colorlinks=true}
\hypersetup{linkcolor=blue}
\hypersetup{citecolor=blue}
\hypersetup{urlcolor=blue}

\numberwithin{equation}{section}
\newtheorem{theorem}[equation]{Theorem}
\newtheorem{proposition}[equation]{Proposition}
\newtheorem{lemma}[equation]{Lemma}
\newtheorem{corollary}[equation]{Corollary}

\newtheorem{maintheorem}{Theorem}
\newtheorem{maincorollary}[maintheorem]{Corollary}

\theoremstyle{definition}
\newtheorem{remark}[equation]{Remark}
\newtheorem{example}[equation]{Example}

\newcommand{\cA}{\mathcal{A}}

\newcommand{\bB}{\mathbf{B}}
\newcommand{\cB}{\mathcal{B}}
\newcommand{\fB}{\mathfrak{B}}

\newcommand{\cC}{\mathcal{C}}

\newcommand{\bD}{\mathbf{D}}
\newcommand{\cD}{\mathcal{D}}

\newcommand{\rD}{\mathrm{D}}

\newcommand{\cE}{\mathcal{E}}

\newcommand{\sE}{\mathscr{E}}
\newcommand{\bF}{\mathbf{F}}
\newcommand{\cF}{\mathcal{F}}
\newcommand{\fF}{\mathfrak{F}}

\newcommand{\cG}{\mathcal{G}}

\newcommand{\rH}{\mathrm{H}}

\newcommand{\cI}{\mathcal{I}}

\newcommand{\rK}{\mathrm{K}}

\newcommand{\bL}{\mathbf{L}}
\newcommand{\cL}{\mathcal{L}}

\newcommand{\bM}{\mathbf{M}}

\newcommand{\bN}{\mathbf{N}}

\newcommand{\cO}{\mathcal{O}}

\newcommand{\bQ}{\mathbf{Q}}
\newcommand{\cQ}{\mathcal{Q}}

\newcommand{\bR}{\mathbf{R}}
\newcommand{\cR}{\mathcal{R}}

\newcommand{\rR}{\mathrm{R}}

\newcommand{\bS}{\mathbf{S}}
\newcommand{\cS}{\mathcal{S}}
\newcommand{\fS}{\mathfrak{S}}

\newcommand{\bT}{\mathbf{T}}
\newcommand{\cT}{\mathcal{T}}
\newcommand{\fT}{\mathfrak{T}}

\newcommand{\cU}{\mathcal{U}}
\newcommand{\fU}{\mathfrak{U}}

\newcommand{\bV}{\mathbf{V}}

\newcommand{\cW}{\mathcal{W}}

\newcommand{\sW}{\mathscr{W}}

\newcommand{\cX}{\mathcal{X}}
\newcommand{\fX}{\mathfrak{X}}

\newcommand{\sX}{\mathscr{X}}
\newcommand{\bY}{\mathbf{Y}}
\newcommand{\cY}{\mathcal{Y}}

\newcommand{\sY}{\mathscr{Y}}
\newcommand{\bZ}{\mathbf{Z}}
\newcommand{\cZ}{\mathcal{Z}}

\newcommand{\fr}{\mathfrak{r}}

\renewcommand{\AA}{\mathbb{A}}
\newcommand{\BB}{\mathbb{B}}
\newcommand{\EE}{\mathbb{E}}

\newcommand{\MM}{\mathbb{M}}

\newcommand{\VV}{\mathbb{V}}
\newcommand{\LL}{\mathbb{L}}
\newcommand{\TT}{\mathbb{T}}
\newcommand{\DD}{\mathbb{D}}
\newcommand{\HH}{\mathbb{H}}
\newcommand{\XX}{\mathbb{X}}
\newcommand{\YY}{\mathbb{Y}}

\newcommand{\bDelta}{\boldsymbol{\Delta}}
\newcommand{\bnabla}{\boldsymbol{\nabla}}

\makeatletter
\newcommand{\bbDelta@scaling}{0.775}\newcommand{\bbDelta@kern}{0.3}
\newcommand{\bbDelta}{\mathord{\mathpalette\bbDelta@\relax\Delta}}
\newcommand{\bbDelta@}[2]{%
  \rlap{\scalebox{\bbDelta@scaling}{$\m@th#1\mkern \bbDelta@kern mu\Delta$}}%
}
\newcommand{\vflip}[1]{\mathord{\mathpalette\vflip@aux{#1}}}
\newcommand{\vflip@aux}[2]{
  \sbox0{$#1#2$}
  \dimen0=\ht0 \advance\dimen0 by -\dp0
  \raisebox{\dimen0}{\scalebox{1}[-1]{\usebox{0}}}
}
\newcommand{\bbNabla}{\vflip{\bbDelta}}
\makeatother

\newcommand{\arxiv}[1]{\href{http://arxiv.org/abs/#1}{{\tiny\tt arXiv:#1}}}

\newcommand{\DOI}[1]{\href{http://doi.org/#1}{\color{purple}{\tiny\tt DOI:#1}}}
\newcommand{\defn}[1]{\emph{#1}}

\let\ul\underline
\let\ol\overline

\renewcommand{\phi}{\varphi}

\DeclareMathOperator{\EtAlg}{EtAlg}
\DeclareMathOperator{\Et}{Et}
\DeclareMathOperator{\Div}{Div}
\DeclareMathOperator{\len}{len}
\DeclareMathOperator{\Inj}{Inj}
\DeclareMathOperator{\End}{End}
\DeclareMathOperator{\Rep}{Rep}

\DeclareMathOperator{\Hom}{Hom}
\DeclareMathOperator{\Ind}{Ind}
\DeclareMathOperator{\Spec}{Spec}
\DeclareMathOperator{\Sp}{Sp}
\DeclareMathOperator{\Tilt}{Tilt}
\DeclareMathOperator{\Proj}{Proj}
\DeclareMathOperator{\Ext}{Ext}
\DeclareMathOperator{\im}{im}
\DeclareMathOperator{\coker}{coker}
\DeclareMathOperator{\Fun}{Fun}
\DeclareMathOperator{\uREP}{\ul{REP}}
\DeclareMathOperator{\uPOL}{\ul{POL}}

\DeclareMathOperator{\udim}{\ul{dim}}
\DeclareMathOperator{\uDim}{\ul{Dim}}
\DeclareMathOperator{\uEnd}{\ul{End}}
\DeclareMathOperator{\Bool}{\mathbf{Bool}}
\DeclareMathOperator{\Trans}{Trans}
\DeclareMathOperator{\LEx}{LEx}
\DeclareMathOperator{\bSpec}{\mathbf{Spec}}

\DeclareMathOperator{\Gr}{\mathbf{Gr}}
\DeclareMathOperator{\Pow}{Pow}
\DeclareMathOperator{\At}{At}
\DeclareMathOperator{\Dec}{Dec}
\DeclareMathOperator{\Sub}{Sub}
\DeclareMathOperator{\udeg}{\ul{de}g}
\DeclareMathOperator{\uHom}{\ul{Hom}}

\newcommand{\id}{\mathrm{id}}
\newcommand{\op}{\mathrm{op}}
\newcommand{\GL}{\mathbf{GL}}

\newcommand{\bone}{\mathbf{1}}
\newcommand{\Pol}{\mathrm{Pol}}
\newcommand{\uPol}{\ul{\Pol}}
\newcommand{\Young}{\mathrm{Young}}
\newcommand{\Perm}{\mathrm{Perm}}
\newcommand{\Ten}{\mathrm{Ten}}
\newcommand{\uYoung}{\ul{\mathrm{Youn}}\mathrm{g}}
\newcommand{\uPerm}{\ul{\mathrm{Perm}}}
\newcommand{\FI}{\mathbf{FI}}
\newcommand{\Mod}{\mathrm{Mod}}
\newcommand{\Frob}{\mathrm{Frob}}
\newcommand{\sgn}{\mathrm{sgn}}
\renewcommand{\Vec}{\mathrm{Vec}}
\newcommand{\bbone}{\mathds{1}}

\contourlength{1pt}

\contourlength{0.8pt}
\newcommand{\myuline}[1]{%
  \uline{\phantom{#1}}%
  \llap{\contour{white}{#1}}%
}
\DeclareMathOperator{\uRep}{\text{\myuline{\rm Rep}}}

\title[Deligne's category in positive characteristic]{Deligne's interpolation category \\ in positive characteristic}

\author{Karthik Ganapathy}
\address{Department of Mathematics, University of California, San Diego, CA}
\email{\href{mailto:kganapathy@ucsd.edu}{kganapathy@ucsd.edu}}
\urladdr{\url{https://sites.google.com/view/karthik-ganapathy/}}
\thanks{KG was supported by the AMS-Simons travel grant}

\author{Nate Harman}
\address{Department of Mathematics, University of Georgia, Athens, GA, USA}
\email{\href{mailto:nharman@uga.edu}{nharman@uga.edu}}
\urladdr{\url{https://www.nateharman.com/}}
\thanks{NH was supported by NSF grant DMS-2401515}

\author{Andrew Snowden}
\address{Department of Mathematics, University of Michigan, Ann Arbor, MI, USA}
\email{\href{mailto:asnowden@umich.edu}{asnowden@umich.edu}}
\urladdr{\url{http://www-personal.umich.edu/~asnowden/}}
\thanks{AS was supported by NSF grant DMS-2301871.}

\date{\today}

\begin{document}

\begin{abstract}
Deligne introduced a pre-Tannakian tensor category $\uRep(\fS_t)$ depending on a complex parameter $t$ that ``interpolates'' the complex representation theory of finite symmetric groups. In characteristic $p$, there is an analogous pre-Tannakian category $\uRep(\fS_t)$ depending on a $p$-adic integer $t$. We develop the theory of this category in detail. As a consequence, we establish its universal property and classify the abelianizations of its category of Young modules. We also introduce an interpolation category $\uPol_t$ of polynomial functors. An important theme of this work is the connection between interpolation categories and representation stability.
\end{abstract}

\maketitle
\tableofcontents

\section{Introduction}

Deligne \cite{Deligne} introduced an important pre-Tannakian category $\uRep(\fS_t)$ depending on a complex parameter $t$ that interpolates the complex representation theory of finite symmetric groups. This category has been intensively studied, and by now is quite well understood. For instance, it is known to be the abelian envelope of a preliminary additive tensor category by work of Deligne and Comes--Ostrik \cite{ComesOstrik}, it has an important universal property, and it can be constructed using the general oligomorphic framework introduced by the second and third authors \cite{repst}.

Now move to positive characteristic $p$. There is an analogous pre-Tannakian category $\uRep(\fS_t)$ depending on a $p$-adic parameter $t$. Deligne suggested a construction of this category based on ultraproducts, and the second author gave a patching construction \cite{Harman1}; however, neither is totally satisfying. Prior to the present paper, little was known about this category beyond its existence. Our purpose here is to develop the theory of this category in detail. As a consequence, we prove two main theorems about $\uRep(\fS_t)$: we establish its universal property, and we classify the abelianizations of its category $\uYoung_t$ of Young modules.

\subsection{The four main characters}

While the main focus of this paper is the category $\uRep(\fS_t)$, there are three closely related categories that play a central role. We now introduce these four categories, and discuss the relationships between them. This package is the basic toolkit for understanding $\uRep(\fS_t)$, and is essential to our main theorems.

Fix a field $k$ of characteristic $p \ge 3$ (see \S \ref{ss:future} for comments about characteristic~2), and a parameter $t \in \bZ_p$. For the purposes of the introduction, we define $\uRep(\fS_t)$ to be the $k$-linear pre-Tannakian category obtained from Deligne's ultraproduct construction (see \S \ref{ss:St}). We let $\bV$ be the basic object of $\uRep(\fS_t)$, i.e., the ultralimit of the permutation representations of finite symmetric groups.

An important theme in this paper is the connection between interpolation categories and stable representation theory. Let $\fS$ be the infinite symmetric group acting on the infinite dimension space $\VV$ with basis $\{ e_i \}_{i \ge 1}$. Let $\Rep(\fS)$ be the abelian category of $k[\fS]$-modules generated by tensor powers of $\VV$ (\S \ref{ss:Sinf}). This is a non-rigid abelian tensor category which captures the ``stable representation theory'' of symmetric groups.

Recall that an $\FI$-module is a sequence $(M_n)_{n \ge 0}$, where $M_n$ is a representation of $\fS_n$, equipped with transition maps $M_n \to M_{n+1}$ satisfying certain axioms. Given a finitely generate $\FI$-module $M$, we obtain an object of $\Rep(\fS)$ by taking the direct limit of the $M_n$. We also obtain an object of $\uRep(\fS_t)$ by simply considering the sequence $(M_n)_{n \ge0}$; indeed, an object in the ultraproduct category is by definition such a sequence. We show that the second construction factors through the first: there is an exact tensor functor
\begin{displaymath}
\pi \colon \Rep(\fS) \to \uRep(\fS_t), \qquad \VV \mapsto \bV.
\end{displaymath}
This is a positive characteristic analog of \cite{BEAH}.

A second important theme in this paper is the interaction between symmetric groups and polynomial functors. Let $\Pol_n$ denote the category of (strict) polynomial functors of degree $n$ (\S \ref{ss:poly}), and let
\begin{displaymath}
\cF_n \colon \Pol_n \to \Rep(\fS_n)
\end{displaymath}
denote the (twisted) Schur functor (\S \ref{ss:schur-fin}). We define an interpolation category $\uPol_t$ (\S \ref{ss:Polt}) and a limiting category $\Pol_{\infty}$ (\S \ref{ss:Pol-inf}), both of which are lower-finite highest weight categories. Our four main categories are bound together in a commutative square
\begin{equation} \label{eq:fourcats}
\xymatrix{
\Pol_{\infty} \ar[r]^-{\cF_{\infty}} \ar[d]_{\sigma} & \Rep(\fS) \ar[d]^{\pi} \\
\uPol_t \ar[r]^-{\cF_t} & \uRep(\fS_t). }
\end{equation}
Here $\cF_t$ is the interpolated Schur functor, $\cF_{\infty}$ is the limiting Schur functor, and $\sigma$ is defined analogously to $\pi$. The functors $\cF_{\infty}$ and $\cF_t$ are Serre quotients.

Each of the four main categories contains an important subcategory. For $\uRep(\fS_t)$, it is the category $\uYoung_t$ of interpolated Young modules, and for $\Rep(\fS)$ it is the category $\Young_{\infty}$ of infinite level Young modules. The analogous subcategories for polynomial functors are the categories of tilting modules. The Schur functors induce equivalences
\begin{displaymath}
\Tilt(\uPol_t) \to \uYoung_t, \qquad \Tilt(\Pol_{\infty}) \to \Young_{\infty}.
\end{displaymath}

\subsection{The universal property}

Our universal property of $\uRep(\fS_t)$ is formulated in terms of \'etale algebras. Before stating it, we recall two relevant definitions. Suppose $\cT$ is a rigid abelian $k$-linear tensor category, and let $A$ be an \'etale algebra in $\cT$. There are associated \'etale algebras $A^{[n]}$ and $A^{(n)}$ for $n \ge 0$; intuitively, if $X = \Spec(A)$ then $\Spec(A^{[n]})$ is the locus in $X^n$ with distinct coordinates, and $\Spec(A^{(n)})$ is the set of $n$-element subsets of $X$. Inspired by \cite{EtingofHarmanOstrik}, we say that $A$ has \defn{$p$-adic dimension $t$}, denoted $\uDim{A} = t$, if $A^{(n)}$ has dimension $\binom{t}{n}$ for all $n \ge 0$; see see \S \ref{ss:padic} for details. We say that $A$ is \defn{strictly infinite} if the unit $\bone \to A^{[n]}$ is injective for all $n \ge 0$. We note that if $A$ has $p$-adic dimension $t$ and $t \notin \bN$ then $A$ is necessarily strictly infinite (see Proposition~\ref{prop:p-adic}(d) and Remark~\ref{rmk:p-adic}).

The following theorem is our universal property for $\uRep(\fS_t)$.

\newcommand{\catdesc}[1]{%
  \biggl\{\vcenter{\hbox{\shortstack{#1}}}\biggr\}%
}
\begin{maintheorem} \label{mainthm}
For a rigid abelian tensor category $\cT$, we have an equivalence of groupoids\footnote{We use this phrase throughout the paper to mean the functor is an equivalence between the maximal groupoids in the source and target categories.}
\begin{displaymath}
\catdesc{exact tensor functors \\ $\uRep(\fS_t) \to \cT$}
\longrightarrow
\catdesc{strictly infinite \'etale algebras in $\cT$ \\ of $p$-adic dimension $t$}.
\end{displaymath}
The equivalence takes a tensor functor $\Phi$ to the \'etale algebra $\Phi(\bV)$.
\end{maintheorem}

We briefly comment on the chief difficulty of the proof, and how we overcome it. The category $\uYoung_t$ can be understood quite explicitly. In particular, given an \'etale algebra $A$ of $p$-adic dimension $t$ in $\cT$, one can construct a tensor functor $\uYoung_t \to \cT$ mapping $\bV$ to $A$. The main difficulty is extending this functor to $\uRep(\fS_t)$: not every object of $\uRep(\fS_t)$ is a quotient of a Young module, and this makes the extension problem challenging. The key idea is to first define a functor $\uPol_t \to \cT$; this is much easier to do since $\uPol_t$ is a highest weight category. We then show that this functor factors through $\uRep(\fS_t)$. See \S \ref{ss:over} for a more detailed overview of the proof.

\begin{example} \label{ex:delannoy}
Let $\cT$ be the Delannoy category over $k$ \cite{line}. This is a semi-simple pre-Tannakian category that comes with a basic \'etale algebra $\cC(\bR)$ of $p$-adic dimension $-1$. Theorem~\ref{mainthm} thus gives an exact tensor functor $\uRep(\fS_{-1}) \to \cT$. In particular, $\uRep(\fS_{-1})$ fibers over a semi-simple pre-Tannakian category. See \S \ref{ss:ssfib} for additional results in this direction.
\end{example}

\begin{remark}
In characteristic~0, the mapping property for $\uRep(\fS_t)$ is similar: exact tensor functors from it correspond to \'etale algebras of dimension $t$ in the target category. This was proved by Deligne \cite{Deligne} for $t \notin \bN$, and by Comes--Ostrik \cite{ComesOstrik} in general.
\end{remark}

\subsection{Abelianizations} \label{ss:abel}

As discussed above, the category $\uRep(\fS_t)$ contains the subcategory $\uYoung_t$ which is much easier to understand. A natural question is whether $\uRep(\fS_t)$ is the abelian envelope of $\uYoung_t$. We now explain some results that resolve this question; in particular, we will see that while $\uRep(\fS_t)$ is not the abelian envelope of $\uYoung_t$ in the usual sense, it does satisfy a closely related property.

We first recall some general results. Let $\cT$ be a (not necessarily abelian) rigid tensor category with $\End_{\cT}(\bone) = k$. Work of Coulembier \cite{HomKer} implies that there is a family of tensor functors $\{ \Phi_i \colon \cT \to \cU_i \}_{i \in I}$, where each $\cU_i$ is rigid abelian with $\End_{\cU_i}(\bone)$ a field, such that any tensor functor $\Phi \colon \cT \to \cU$, with $\cU$ rigid abelian and $\End_{\cU}(\bone)$ a field, factors as $\Phi = \Psi \circ \Phi_i$ for a unique $i \in I$ and a unique (up to isomorphism) exact tensor functor $\Psi \colon \cU_i \to \cU$. We call the $\cU_i$ the \defn{abelianizations}\footnote{Coulembier uses the term ``local abelian envelope'' to refer to the $\cU_i$ for which the functor $\Phi_i$ is faithful. We thought it would be best to avoid the term ``envelope'' when allowing non-faithful functors.} of $\cT$. If a unique faithful abelianization exists, it is called the \defn{abelian envelope} of $\cT$. We define the \defn{spectrum} of $\cT$, denoted $\bSpec(\cT)$, to be the index set $I$, i.e., the parameter space of the abelianizations. This set carries a natural Stone topology by work of Barbieri-Viale and Kahn \cite{BVK}.

Now, let $\sW$ be the set $\bZ_p \sqcup \bN$. We refer to $\bN$ as the \defn{classical locus} in $\sW$ and $\bZ_p$ as the \defn{non-classical locus}. Let $\vert \cdot \vert \colon \sW \to \bZ_p$ be the identity on $\bZ_p$ and the standard inclusion on $\bN$. The set $\sW$ carries a unique compact Hausdorff topology such that $\vert \cdot \vert$ is continuous and each classical point is isolated. Let $\sX = \sW^{\bN}$, equipped with the product topology. Let $\vert \cdot \vert \colon \sX \to \bZ_p$ be defined by $\vert x \vert = \sum_{i \ge 0} p^i \vert x_i \vert$, and let $\sX_t$ be the inverse image of $t \in \bZ_p$.

Given a point $x \in \sW$, we associate a pre-Tannakian category $\cR_x$ as follows: if $x=n$ is classical then $\cR_x = \Rep(\fS_n)$, while if $x=u$ is non-classical then $\cR_x = \uRep(\fS_u)$. For $x \in \sX$, we let $\cU_x$ be the Deligne tensor product of the categories $\cU_{x_i}$ over $i \in \bN$. We show that there is a natural tensor functor $\uYoung_t \to \cU_x$ for $x \in \sX_t$.

The following theorem is our main result on the abelianizations of $\uYoung_t$:

\begin{maintheorem} \label{mainthm2}
The abelianizations of $\uYoung_t$ are the $\cU_x$ with $x \in \sX_t$. The map
\begin{displaymath}
\sX_t \to \bSpec(\uYoung_t), \qquad x \mapsto \cU_x
\end{displaymath}
is a homeomorphism.
\end{maintheorem}

\begin{remark} \label{rmk:mainthm2}
The functor $\uYoung_t \to \cU_x$ is faithful if and only if $x_0$ is non-classical. Thus the faithful abelianizations are indexed by the points $x \in \sX_t$ with $x_0$ non-classical.
\end{remark}

There are two points in $\sX_t$ worth highlighting. Let $a \in \sX_t$ be the unique point such that $a_i$ is classical and belongs to $\{0, \ldots, p-1\}$ for all $i$; thus $t = \sum_{i \ge 0} p^i a_i$ is the base $p$ expansion of $t$. In this case, $\cU_a$ is the semisimplification of $\uYoung_t$. Let $b \in \sX_t$ be the point with $b_0=t$ non-classical and $b_i=0$ classical for all $i>0$. In this case, $\cU_b = \uRep(\fS_t)$. In particular, $\uRep(\fS_t)$ is indeed an abelianization of $\uYoung_t$.

Theorem~\ref{mainthm2} and Remark~\ref{rmk:mainthm2} show that $\uYoung_t$ has an uncountable number of faithful abelianizations. In particular, $\uRep(\fS_t)$ is not its abelian envelope. However, it is distinguished from its brethren by a simple property. Write $\EtAlg(-)$ for the category of \'etale algebras in a tensor category.

\begin{maincorollary} \label{maincor2}
The category $\uRep(\fS_t)$ is the unique abelianization of $\uYoung_t$ for which the induced functor $\EtAlg(\uYoung_t) \to \EtAlg(\uRep(\fS_t))$ preserves monomorphisms.
\end{maincorollary}

We can rephrase the corollary as follows: if $\cT$ is a rigid abelian tensor category then a faithful tensor functor $\Phi \colon \uYoung_t \to \cT$ factors through $\uRep(\fS_t)$, via an exact tensor functor, if and only if $\Phi$ preserves monomorphisms of \'etale algebras.

\begin{remark}
The additive second Delannoy category admits three abelianizations, two of which are faithful \cite{fake}. The more interesting of the two faithful abelianizations can also be distinguished as the one preserving monomorphisms of \'etale algebras.
\end{remark}

\subsection{Other results} \label{ss:other}

We now discuss a few additional noteworthy results. We have already mentioned the following, but it is worth highlighting.

\begin{maintheorem} \label{mainthm:Pol}
The category $\Pol_{\infty}$ has a lower-finite highest weight structure.
\end{maintheorem}

It is also true that $\uPol_t$ has a lower-finite highest weight structure, but this is essentially built into its definition. The highest weight structure on $\Pol_{\infty}$ is much more surprising. Indeed, it has a fundamental asymmetry: the standard and costandard objects are quite different, e.g., they do not have the same length in general. We do not know a good conceptual explanation for why this highest weight structure exists.

Our main theorem, Theorem~\ref{mainthm}, provides a universal property for $\uRep(\fS_t)$. The following results provide universal properties for some of the other important categories. See Corollary~\ref{cor:Yt-univ} and Theorem~\ref{thm:Sinf} for more precise statements.

\begin{maintheorem} \label{mainthm:Young}
Let $\cT$ be a rigid abelian tensor category.
\begin{enumerate}
\item Giving a tensor functor $\uYoung_t \to \cT$ is equivalent to giving a sequence $(A_n)_{n \ge 0}$ of \'etale algebras in $\cT$ such that $t = \sum_{n \ge 0} p^n \uDim{A_n}$.
\item Giving a tensor functor $\Young_{\infty} \to \cT$ is equivalent to giving a sequence $(A_n)_{n \ge 0}$ of \'etale algebras in $\cT$.
\end{enumerate}
\end{maintheorem}

\begin{maintheorem} \label{mainthm:Sinf}
Let $\cT$ be a rigid abelian tensor category. Giving an exact tensor functor $\Rep(\fS) \to \cT$ is equivalent to giving a strictly infinite \'etale algebra in $\cT$.
\end{maintheorem}

We briefly mention two other results. In \cite{Harman1}, the second author proved that certain truncations of the categories $\Rep(\fS_n)$ are periodic in $n$, up to equivalence. The truncations used there are somewhat awkward; in particular, they are not Serre subcategories. We prove the desired result for the Serre subcategories (Theorem~\ref{thm:serreperiodicity}). This result is useful for establishing the foundations of the interpolation category.

The second result is somewhat curious. We show that $\uRep(\fS_t)$ fibers over a semi-simple pre-Tannakian category when $t \in \bZ_p \cap \bQ$ (Corollary~\ref{cor:ratss}). The $t=-1$ case is discussed in Example~\ref{ex:delannoy}. We do not know what happens when $t$ is irrational; we leave it as an interesting open problem.

\subsection{Overview of proofs} \label{ss:over}

We now discuss the proofs of our main results in more detail. We begin with the results from \S \ref{ss:other}. The key input to proving Theorem~\ref{mainthm:Pol} are various results of the first author on the module theory of the exterior algebra internal to the category of polynomial functors \cite{Gan, GanAxioms}. To prove Theorem~\ref{mainthm:Young}(a), we use the general approach to universal properties for oligomorphic categories developed in \cite{delmap}. For Theorem~\ref{mainthm:Young}(b), we observe that this approach also applies to permutation representations of oligomorphic groups (\S \ref{ss:Perm-univ}); this could be useful more broadly. Theorem~\ref{mainthm:Sinf} is proved using the theory of $\FI$-modules; an important input is Nagpal's shift theorem \cite{nagpal}.

We now turn to Theorem~\ref{mainthm}. We have a commutative square of tensor categories:
\begin{displaymath}
\xymatrix{
\Young_{\infty} \ar[r] \ar[d] & \Rep(\fS) \ar[d]^{\pi} \\
\uYoung_t \ar[r] & \uRep(\fS_t). }
\end{displaymath}
We show (Theorem~\ref{thm:pushout}) that this is a push-out square, in the following particular sense: to give an exact tensor functor from $\uRep(\fS_t)$ to a rigid abelian tensor category is equivalent to giving an exact tensor functor from $\Rep(\fS)$ and a tensor functor from $\uYoung_t$ that agree on $\Young_{\infty}$. Theorem~\ref{mainthm} follows easily from this and the universal properties for the other categories in the square (Theorems~\ref{mainthm:Young} and~\ref{mainthm:Sinf}).

The above push-out square is aesthetically pleasing. The category $\Rep(\fS)$ is abelian and not rigid, and the category $\uYoung_t$ is rigid and not abelian. By gluing them along the common subcategory $\Young_{\infty}$, which is neither rigid nor abelian, one obtains the rigid abelian category $\uRep(\fS_t)$. We note that in the course of proving Theorem~\ref{thm:pushout}, we show that \eqref{eq:fourcats} is a push-out in the 2-category of abelian categories and exact functors (Proposition~\ref{prop:pushout0}).

Finally, Theorem~\ref{mainthm2} and Corollary~\ref{maincor2} are not difficult to deduce from Theorems~\ref{mainthm} and~\ref{mainthm:Young}.

\subsection{The construction of Deligne's category}

Deligne originally suggested a construction of $\uRep(\fS_t)$ in positive characteristic by ultraproducts. This construction is convenient, in that one simply writes it down; no preparation or auxiliary theory is required. The downside of this approach is that its conceptual meaning is quite unclear.

The work of the first author \cite{Harman1}, and our improvement Theorem~\ref{thm:serreperiodicity}, provides an alternative construction of $\uRep(\fS_t)$ by a patching procedure. We show that certain truncations $\Rep(\fS_n)^{\le r}$ of $\Rep(\fS_n)$ behave periodically in $n$, with period a power of $p$. One can thus define $\uRep(\fS_t)^{\le r}$ to be the stable value of $\Rep(\fS_n)^{\le r}$, for $n$ sufficiently close to $t$ in the $p$-adic topology, and then define $\uRep(\fS_t)$ to be the union of the $\uRep(\fS_t)^{\le r}$. This method improves on the ultraproduct approach in that it manifestly only depends on $t$ and is finite in nature. However, it still lacks some conceptual clarity.

As a consequence of our work, we obtain a new construction of $\uRep(\fS_t)$ that is conceptually clearer than the two discussed above. It proceeds in three steps:
\begin{itemize}
\item First, the category $\uYoung_t$ of interpolated Young modules is obtained from the oligomorphic framework \cite{repst}.
\item Next, the category $\uPol_t$ of interpolated polynomial functors is characterized as the unique lower-finite highest weight category with $\Tilt(\uPol_t) = \uYoung_t$. The category $\uPol_t$ can be constructed as the Ringel dual to an appropriate pre-sheaf category of $\uYoung_t$.
\item Finally, the Deligne category $\uRep(\fS_t)$ is obtained as a Serre quotient of $\uPol_t$, exactly analogous to how $\Rep(\fS_n)$ is a Serre quotient of $\Pol_n$.
\end{itemize}
We note that $\uRep(\fS_t)$ cannot be directly obtained from the oligomorphic framework, at least according to our current understanding. In particular, the category of smooth modules over the completed group algebra, discussed in \cite[Part~III]{repst}, does not give the correct category.

\subsection{Connections to previous work}

Our work ties together much previous work.
\begin{itemize}
\item The interpolation category $\uRep(\fS_t)$ goes back to Deligne: the paper \cite{Deligne} develops the theory in characteristic~0, and an unpublished letter suggests the construction we use in positive characteristic. The second author \cite{Harman1} proved Deligne's conjecture that this category depends only on the parameter $t$ and not the ultrafilter, and further studied the ultraproduct approach in \cite{Harman2}.
\item The theory of oligomorphic tensor categories \cite{repst} plays a significant role in our work: it provides an important perspective on the category $\uYoung_t$.
\item Our universal property for $\uRep(\fS_t)$ (Theorem~\ref{mainthm}) was inspired by its characteristic~0 counterpart, due to Deligne \cite{Deligne} and Comes--Ostrik \cite{ComesOstrik}.
\item Our universal property for $\Rep(\fS)$ (Theorem~\ref{mainthm:Sinf}) also has a characteristic~0 antecedent in the work of Sam and the third author \cite{infrank}.
\item Our universal property for $\uYoung_t$ (Theorem~\ref{mainthm:Young}(a)) is proved using the general universal property for oligomorphic tensor categories developed in \cite{delmap}. Our universal property for $\Young_{\infty}$ (Theorem~\ref{mainthm:Young}(b)) is proved using an analogous general result that we introduce here (\S \ref{ss:Perm-univ}).
\item We show that the natural functors $\pi \colon \Rep(\fS) \to \uRep(\fS_t)$ and $\sigma \colon \Pol_{\infty} \to \uPol_t$ are exact. These are positive characteristic analogs of \cite{BEAH}.
\item We use a number of results about $\FI$-modules in our study of $\Rep(\fS)$. We mention in particular the noetherianity theorem \cite{CEFN} and Nagpal's shift theorem \cite{nagpal}.
\item The theory of $\FI$-modules is based on symmetric group representation theory. An analogous theory based on polynomial functors was develop by the first author in a series of papers \cite{Gan, GanSym, GanDiv, GanAxioms}. This work underlies many of our results on the category $\Pol_{\infty}$, especially Theorem~\ref{mainthm:Pol}.
\item Results from \cite{KLP} provide the key input for establishing bounds on the inverse Schur functor; see Proposition~\ref{prop:Gbound}. These bounds are required to construct the interpolated inverse Schur functor $\cG_t$. This functor is used to prove the crucial result that $\uRep(\fS_t)$ is a Serre quotient of $\uPol_t$.
\item In characteristic~0, Day and Kujawa \cite{DK} introduced algebras $\bS(n,t)$ with $n \in \bN \cup \{\infty\}$ and $t$ in the coefficient field that interpolate the classical Schur algebras $\bS(n, d)$; modules over $\bS(\infty,t)$ may be viewed as degree $t$ polynomial functors.
\end{itemize}

\subsection{Future work} \label{ss:future}

We mention some possible directions for future work.
\begin{itemize}
\item We work in characteristic $p \ge 3$ to avoid subtleties in characteristic~2, especially with the inverse Schur functor (see \cite{McDowell}). We expect that our basic approach should still apply in characteristic~2, but there is definitely work required to see this through. 
\item We show that $\uRep(\fS_t)$ fibers over a semi-simple pre-Tannakian category for all rational $t$, but we do not know anything about irrational $t$. See \S \ref{ss:ssfib}.
\item The Ringel dual of $\uPol_t$ merits further study.
\item The infinite level categories $\Pol_{\infty}$ and $\Rep(\fS)$ also merit further study. In particular, it would be interesting to understand the structure of the simple objects more precisely (see Remark~\ref{rmk:Sinf-simple}).
\item In Remark~\ref{rmk:intermediate}, we suggest that there might be intermediate categories to $\Perm(G)$ and $\uPerm(G, \mu)$. It would be interesting to develop these ideas in more detail.
\item It would also be interesting to further develop the ideas in Remark~\ref{rmk:stone} related to the topology on the spectrum of a tensor category.
\item There are a number of pre-Tannakian categories in characteristic $p$ that are somewhat similar to $\uRep(\fS_t)$; for instance, the interpolation category $\uRep(\GL_t(\bF_q))$ for $p \nmid q$. Can our work be adapted to any of these other categories?
\end{itemize}

\subsection{Tensor category conventions}

We fix a field $k$ of characteristic $p \ge 3$ for the duration of the paper. A \defn{tensor category} is a $k$-linear additive category equipped with a $k$-bilinear symmetric monoidal structure, and a \defn{tensor functor} is a $k$-linear symmetric monoidal functor. We write $\bone$ for the monoidal unit. A tensor category is \defn{rigid} if every object has a dual. A \defn{pre-Tannakian category} is a rigid abelian tensor category such that every object has finite length and $\End(\bone)=k$. We refer to \cite{EGNO} for general background on tensor categories\footnote{Note that our terminology does not always agree with \cite{EGNO}.}. All functors between $k$-linear categories are assumed to be $k$-linear by default.

\subsection{AI usage}

The main mathematical ideas and proofs were obtained by the authors without AI. The writing was done entirely by the authors. We used ChatGPT for proofreading and sketching the proofs of some lemmas.

\subsection{Notation}

We list the most important notation:
\begin{description}[align=right,labelwidth=2.5cm,leftmargin=!]
\item[ $k$ ] the coefficient field, of characteristic $p \ge 3$
\item[ $t$ ] the parameter, a $p$-adic integer
\item[ $(-)^*$ ] duality in a monoidal category
\item[ $(-)^{\vee}$ ] Kuhn duality on polynomial functors (\S \ref{ss:poly})
\item[ $\bone$ ] the monoidal unit
\item[ $\bbone$ ] the final object in a lextensive category
\item[ $\cF$ ] the Schur functor, with several variants (\S \ref{ss:schur-fin}, \S \ref{ss:schur-inf}, \S \ref{ss:interp-schur})
\item[ $\pi$ ] the functor $\Rep(\fS) \to \uRep(\fS_t)$ (\S \ref{ss:St})
\item[ $\sigma$ ] the functor $\Pol_{\infty} \to \uPol_t$ (\S \ref{ss:Polt})
\end{description}

\subsection*{Acknowledgments}

The third author thanks Pavel Etingof for helpful discussions. Parts of this work were carried out during the Banff International Research Station workshop \textit{New Developments in Tensor Categories}; we thank BIRS for hosting us and the organizers of the workshop for inviting us. 

\section{Finite level categories}

In this section, we review some modular representation theory of the finite symmetric group and the theory of polynomial functors. We then establish some new results related to the Schur functor, the inverse Schur functor, and the bounded level categories.

\subsection{Partitions}

A \defn{composition} is a tuple $\lambda = (\lambda_1, \ldots, \lambda_r)$ of positive integers. A \defn{partition} is a non-increasing composition, i.e., $\lambda_1 \ge \cdots \ge \lambda_r$. By convention, we put $\lambda_i=0$ for $i>r$. We let $\Lambda$ denote the set of all partitions, and $\Lambda_n$ the set of partitions of size $n$.

Let $\lambda \in \Lambda$ be as above. We write $\vert \lambda \vert = \lambda_1+\cdots+\lambda_r$ for the size of $\lambda$ and $\ell(\lambda)=r$ for the number of parts of $\lambda$. We write $\lambda^{\dag}$ for the transposed partition. We let $\lambda[m]$ denote the padded partition $(m-\vert \lambda \vert, \lambda_1, \ldots, \lambda_r)$ provided $m$ is sufficiently large, i.e., $m \ge \vert \lambda \vert + \lambda_1$; if $m \ge \vert \lambda \vert$, we sometimes treat $\lambda[m]$ as a composition. We similarly write $\lambda(m)$ for the padded partition $(\lambda_1+1, \ldots, \lambda_r+1, 1^s)$, where $s=m-\vert \lambda \vert - r$, again, provided $m$ is sufficiently large, i.e., $m \ge \vert \lambda \vert + r$. We have $\lambda[m]^{\dag} = \lambda^{\dag}(m)$. We say that $\lambda$ is \defn{$p$-singular} if some non-zero part occurs at least $p$ times (i.e., $\lambda_i = \cdots = \lambda_{i+p-1}$ for some $i$ with $i+p-1 \le r$), and \defn{$p$-regular} otherwise. We note that if $\lambda$ is $p$-regular then so is $\lambda[m]$ for all $m \ge \vert \lambda \vert + \lambda_1 + 1$.

Let $s_i(\lambda) = \lambda_1 + \cdots + \lambda_i$. Given a second partition $\mu$, we define $\mu \unlhd \lambda$ if $s_i(\mu) \le s_i(\lambda)$ for all $i$. This defines a partial order on $\Lambda$ called the \defn{dominance order}. We note that $\mu \unlhd \lambda$ implies $\vert \mu \vert \le \vert \lambda \vert$, and so, in particular, $\Lambda$ is lower-finite under $\unlhd$ (i.e., there are only finitely many partitions below a given partition). The following observation shows that dominance order on $\Lambda$ can be viewed as a stable version of the dominance orders on the $\Lambda_n$'s.

\begin{proposition} \label{prop:stab-dom}
For $\lambda, \mu \in \Lambda$, we have $\lambda \unlhd \mu$ if and only if $\lambda(n) \unlhd \mu(n)$ for all $n \gg 0$.
\end{proposition}

\begin{proof}
Provided $\lambda(n)$ is defined, we have $s_i(\lambda(n)) = \min(n, i+s_i(\lambda))$, from which the proposition follows.
\end{proof}

\subsection{Symmetric groups} \label{ss:Sn}

Let $\Rep(\fS_n)$ denote the category of finite dimensional representations of the symmetric group $\fS_n$ of degree $n$ over the field $k$. We introduce several objects in this category; a general reference for this section is \cite{James}. In what follows, $\lambda=(\lambda_1, \ldots, \lambda_r)$ is a partition of $n$.
\begin{itemize}
\item We let $V_n=k^n$ be the permutation representation of $\fS_n$.
\item We let $M^{\lambda}$ be the permutation module with basis indexed by tuples $(A_1, \ldots, A_r)$, where $[n]=A_1 \sqcup \cdots \sqcup A_r$ and $\vert A_i \vert=\lambda_i$. Alternatively, $M^{\lambda}$ can be identified with the induction of the trivial representation from the Young subgroup $\fS_{\lambda} = \fS_{\lambda_1} \times \cdots \times \fS_{\lambda_r}$. More generally, $M^{\lambda}$ is defined in the same way when $\lambda$ is a composition. We have $V_n = M^{\lambda}$ with $\lambda=(n-1,1)$.
\item The \defn{Specht module} $S^{\lambda}$ is the intersection of the kernels of all maps $M^{\lambda} \to M^{\mu}$ where $\lambda \lhd \mu$. It is, by definition, a submodule of $M^{\lambda}$.
\item The \defn{Young module} $Y^{\lambda}$ is the unique (up to isomorphism) indecomposable module that occurs as a summand of $M^{\lambda}$ and contains the Specht module $S^{\lambda}$. It is known that every other indecomposable summand of $M^{\lambda}$ has the form $Y^{\mu}$ with $\lambda \lhd \mu$.
\item Assuming $\lambda$ is $p$-regular, we let $D^{\lambda}$ be the quotient of $S^{\lambda}$ by the kernel of its natural bilinear form. The object $D^{\lambda}$ is absolutely simple, and every simple object of $\Rep(\fS_n)$ is isomorphic to a unique $D^{\lambda}$. Every simple constituent of $S^{\lambda}$ or $M^{\lambda}$ has the form $D^{\mu}$ with $\lambda \unlhd \mu$. We put $D^{\lambda} = 0$ if $\lambda$ is not $p$-regular.
\end{itemize}

We let $\Rep(\fS_n)^{\le r}$ be the Serre subcategory of $\Rep(\fS_n)$ generated by the simple objects $D^{\lambda[n]}$ where $\lambda$ is a partition of size at most $r$ for which $\lambda[n]$ is a partition. We refer to $\Rep(\fS_n)^{\le \bullet}$ as the \defn{level filtration} of $\Rep(\fS_n)$, and define the \defn{level} of a representation $V$ to be the minimal $r$ such that $V$ belongs to $\Rep(\fS_n)^{\le r}$, with the convention that the zero representation has level $-\infty$. The above discussion shows that $S^{\lambda[n]}$ and $M^{\lambda[n]}$ have level at most $\vert \lambda \vert$. The module $V_n^{\otimes r}$ decomposes into a direct sum of modules of the form $M^{(n-s,1^s)}$ with $s \le r$ (and $M^{(1^n)}$ if $s=n$), and thus has level at most $r$. On the other hand, if $\vert \lambda \vert \le r$ then $D^{\lambda[n]}$ occurs as a subquotient of $V_n^{\otimes r}$. We thus see that $\Rep(\fS_n)^{\le r}$ can also be described as the Serre subcategory generated by $V_n^{\otimes r}$. From this it follows that if $V$ has level $r$ and $W$ has level $s$ then $V \otimes W$ has level at most $r+s$.

We let $\Perm_n$ be the full subcategory of $\Rep(\fS_n)$ spanned by modules that decompose into direct sums of modules of the form $M^{\lambda}$. We define $\Perm_n^{\le r}$ similarly, but using $M^{\lambda[n]}$ where $\vert \lambda \vert \le r$ and $\lambda[n]$ is a partition. This category is contained in $\Rep(\fS_n)^{\le r}$, however, we do not claim that it is the intersection of $\Rep(\fS_n)^{\le r}$ with $\Perm_n$. The category $\Perm_n$ is closed under tensor product, and if $V \in \Perm_n^{\le r}$ and $W \in \Perm_n^{\le s}$ then $V \otimes W \in \Perm_n^{\le r+s}$. We define $\Young_n$ and $\Young_n^{\le r}$ similarly but using the $Y^{\lambda}$ modules. We note that $\Young_n$ is the Karoubi envelope of $\Perm_n$. These categories have an important periodicity property:

\begin{proposition} \label{prop:periodicity}
Given $r$ there exists $N$ and $s$ such that the following holds: if $n,m > N$ and $n \equiv m \pmod{p^s}$ then there is a canonical equivalence of categories $\Perm_n^{\le r} \to \Perm_m^{\le r}$ satisfying $M^{\lambda[n]} \mapsto M^{\lambda[m]}$ for all partitions $\lambda$ of size $\le r$. This induces an equivalence $\Young_n^{\le r} \to \Young_m^{\le r}$ satisfying $Y^{\lambda[n]} \mapsto Y^{\lambda[m]}$.
\end{proposition}

\begin{proof}
There are now several descriptions of this equivalence in the literature; see \cite{Harman1}, \cite{HK}, \cite{HKPSYZ}. We briefly outline the proof in \cite{Harman1}. The natural permutation bases for $\Hom_{\fS_n}(M^{\lambda[n]}, M^{\mu[n]})$ stabilize combinatorially as $n \to \infty$. The structure constants for composition with respect to these bases are naturally given by integer valued polynomials in $n$, with degree bounded in terms of $|\lambda|$ and $|\mu|$. Upon reduction modulo $p$, an integer valued polynomial becomes periodic with period a power of $p$, which is bounded in terms of the degree. This gives the equivalence for categories of permutation modules. Taking Karoubi envelopes gives the version for Young modules.
\end{proof}

\subsection{Polynomial functors} \label{ss:poly}

We let $\Pol_n$ denote the category of (strict) polynomial functors of degree $n$. If $k$ is infinite, this is simply the abelian subcategory of $\Fun(\Vec, \Vec)$ generated by the functor $V \mapsto V^{\otimes n}$. When $k$ is finite, the definition is more subtle; see \cite{FS}. Alternatively, instead of strict polynomial functors, one can use the approach in \cite[\S 2.1]{charp}, which we find somewhat more natural. We refer to \cite{FS, Totaro, Weyman} for general background on polynomial functors.

It is well-known that $\Pol_n$ is a highest weight category\footnote{See \S \ref{ss:hwc} for a review of highest weight categories.} with poset $(\Lambda_n, \unlhd)$. We name some particularly important objects. Let $\lambda = (\lambda_1, \ldots, \lambda_r)$ be a partition of $n$.
\begin{itemize}
\item We let $L(\lambda)$ be the simple indexed by $\lambda$.
\item We let $\Delta(\lambda)$ be the standard (or Weyl) module indexed by $\lambda$.
\item We let $\nabla(\lambda)$ be the costandard (or Schur) module indexed by $\lambda$.
\item We let $P(\lambda)$ be the projective cover of $L(\lambda)$.
\item We let $I(\lambda)$ be the projective cover of $L(\lambda)$.
\item We let $T(\lambda)$ be the indecomposable tilting module indexed by $\lambda$.
\item We let $\Div^{\lambda}$ be the functor $V \mapsto \Div^{\lambda_1}(V) \otimes \cdots \otimes \Div^{\lambda_r}(V)$. This is a projective module. It contains $P(\lambda)$ as a summand with multiplicity one, and every other indecomposable summand has the form $P(\mu)$ with $\lambda \lhd \mu$.
\item We let $\wedge^{\lambda}$ be the functor $V \mapsto \wedge^{\lambda_1}(V) \otimes \cdots \otimes \wedge^{\lambda_r}(V)$. This is a tilting module. It contains $T(\lambda^{\dag})$ as a summand with multiplicity one, and every other indecomposable summand has the form $T(\mu^{\dag})$ with $\lambda \lhd \mu$.
\end{itemize}
We sometimes use the notation $\Div^{\lambda}$ and $\wedge^{\lambda}$ when $\lambda$ is a composition; the definition is the same. The category $\Pol_n$ has an exact duality operation $(-)^{\vee}$, called \defn{Kuhn duality}, defined by $F^{\vee}(V) = F(V^*)^*$. Duality fixes $L(\lambda)$, $T(\lambda)$, and $\wedge^{\lambda}$ (up to isomorphism), and takes the standard and projective objects to costandard and injective objects.

Let $\Lambda_n^{\le r}$ be the set of partitions of size $n$ with at most $r$ boxes outside the first column. This is a downwards closed subset of $\Lambda_n$. We let $\Pol_n^{\le r}$ be the Serre subcategory of $\Pol_n$ generated by the simples $L(\lambda)$ with $\lambda \in \Lambda_n^{\le r}$. This is a highest weight category with poset $\Lambda_n^{\le r}$, and its standard and tilting objects are the $\Delta(\lambda)$ and $T(\lambda)$ defined above; see \S \ref{ss:hwc}. We say that objects of $\Pol_n^{\le r}$ have \defn{level} at most $r$. Let $\Lambda_{\le r}$ be the set of all partitions of size $\le r$. For $n$ sufficiently large, the map $\Lambda_{\le r} \to \Lambda_n^{\le r}$ given by $\lambda \mapsto \lambda(n)$ is a bijection, and respects the dominance order by Proposition~\ref{prop:stab-dom}.

\subsection{The Schur functor} \label{ss:schur-fin}

If $M \in \Pol_n$ then $M(k^n)$ is a polynomial representation of the group $\GL_n$. The $1^n$ weight space of $M(k^n)$, taken with respect to the standard maximal torus in $\GL_n$, is naturally a representation of $\fS_n$. We define $\cF_n(M)$ to be this weight space, twisted by the sign character of $\fS_n$. This defines an exact functor
\begin{displaymath}
\cF_n \colon \Pol_n \to \Rep(\fS_n)
\end{displaymath}
called the \defn{twisted Schur functor}. We let $\cG_n$ be its right adjoint, which is sometimes called the \defn{inverse twisted Schur functor}. We note that $\cG_n$ is left-exact, but not exact in general. The word ``twisted'' indicates that we have tensored by the sign character. We will omit this word in what follows since we never use the non-twisted version. We simply write $\cF$ and $\cG$ in place of $\cF_n$ and $\cG_n$ when there is no concern of confusion.

We have
\begin{displaymath}
\cF(\wedge^{\lambda}) = M^{\lambda}, \qquad
\cF(T(\lambda^\dag)) = Y^{\lambda}, \qquad
\cF(\Delta(\lambda^{\dag})) = S^{\lambda}, \qquad
\cF(P(\lambda)) = Y^{\lambda} \otimes \sgn.
\end{displaymath}
We also have
\begin{equation} \label{eq:schurL}
\cF(L(\lambda^{\dag})) = \begin{cases}
D^{\lambda} & \text{if $\lambda$ is $p$-regular} \\
0 & \text{if $\lambda$ is $p$-singular}
\end{cases}
\end{equation}
and
\begin{displaymath}
\cG(Y^{\lambda}) = T(\lambda^{\dag}), \qquad
\cG(S^{\lambda}) = \Delta(\lambda^{\dag}).
\end{displaymath}
See \cite{Donkin, Hemmer, HemmerNakano, McDowell} for these formulas, as well as the following proposition.

\begin{proposition} \label{prop:tilt-young}
The Schur functor $\cF_n$ induces an equivalence
\begin{displaymath}
\Tilt(\Pol_n) \to \Young_n, \qquad T(\lambda^{\dag}) \mapsto Y^{\lambda}.
\end{displaymath}
This restricts to an equivalence $\Tilt(\Pol_n^{\le r}) \to \Young_n^{\le r}$ for all $r$.
\end{proposition}

As a result, we obtain the following important periodicity result. We first make one combinatorial remark. If $n$ and $m$ are sufficiently large compared to $r$, then we have a natural bijection $\Lambda_n^{\le r} \to \Lambda_m^{\le r}$, defined by $\lambda(n) \to \lambda(m)$ for $\vert \lambda \vert \le r$, which is compatible with the dominance order (by Proposition~\ref{prop:stab-dom}).

\begin{corollary} \label{cor:pol-period}
Given $r$ there exists $N$ and $s$ such that the following holds: if $m,n \ge N$ and $m \equiv n \pmod{p^s}$ then there is an equivalence of categories $\Pol_m^{\le r} \to \Pol_n^{\le r}$ respecting the highest weight structure under the above identification $\Lambda_n^{\le r} = \Lambda_m^{\le r}$.
\end{corollary}

\begin{proof}
This is \cite[Theorem~2.8]{Harman1} (and implied by \cite[Corollary~4.5]{HK}), but we explain the proof since it is short: Propositions~\ref{prop:periodicity} and~\ref{prop:tilt-young} give an equivalence on the tilting categories, and this induces an equivalence on the abelian categories by Ringel duality.
\end{proof}

\subsection{The kernel of the Schur functor}

It is well-known that $\cF_n$ is a Serre quotient. By \eqref{eq:schurL}, the kernel of $\cF_n$ is the Serre subcategory generated by the simples $L(\lambda^{\dag})$ with $\lambda$ a $p$-singular partition. The following proposition gives a different system of generators for the kernel. We let
\begin{displaymath}
\otimes \colon \Pol_n \times \Pol_m \to \Pol_{n+m}
\end{displaymath}
be the pointwise tensor product, i.e., $(M \otimes N)(V) = M(V) \otimes N(V)$. We also write $(-)^{(1)}$ for Frobenius twist, and let $\Frob_p \in \Pol_p$ be the Frobenius functor, i.e., $L(1)^{(1)}$.

\begin{proposition} \label{prop:kerFn}
The kernel of $\cF_n$ is the Serre subcategory of $\Pol_n$ generated by $\Frob_p \otimes M$ with $M \in \Pol_{n-p}$. Moreover, if $L$ is a simple object in $\Pol_n^{\le r}$ killed by the Schur functor $\cF_n$ then there is an object $G \in \Pol_{n-p}^{\le r}$ such that $L$ is a constituent of $G \otimes \Frob_p$.
\end{proposition}

\begin{proof}
Every weight of $\Frob_p \otimes M$ has some coordinate at least $p$, and so its $1^n$ weight space vanishes. Thus these objects belong to the kernel of the Schur functor.

Let $\lambda$ be a partition of $n$. Recall that $\lambda$ is called \defn{$p$-restricted} if $\lambda_i - \lambda_{i+1} \le p-1$ for all $i$; this is equivalent to $\lambda^{\dag}$ being $p$-regular. We thus see that the kernel of $\cF_n$ is the Serre subcategory of $\Pol_n$ generated by the $L(\lambda)$ with $\lambda$ not $p$-restricted. Let $\delta(\lambda) = \vert \lambda \vert - \ell(\lambda)$ be the number of boxes outside the first column.

Let $\lambda$ be a partition that is not $p$-restricted, and let $r = \delta(\lambda)$. Write $\lambda = \alpha + p\beta$, where $\alpha$ is $p$-restricted and $\beta$ is non-empty. By the Steinberg tensor product theorem, we have $L(\lambda) = L(\alpha) \otimes L(\beta)^{(1)}$, where $(-)^{(1)}$ denotes Frobenius twist. Let $\gamma$ be a partition obtained by removing a box from $\beta$; write $\gamma = \beta-\epsilon_i$, where $\epsilon_i$ is the vector with~1 in the $i$th position and~0 elsewhere. By the Pieri rule, $\Delta(\beta)$ is a subquotient of $\Delta(\gamma) \otimes L(1)$, and so $L(\beta)$ is a constituent of $\Delta(\gamma) \otimes L(1)$; here $L(1) \in \Pol_1$ is the identity functor. It follows that $L(\lambda)$ is a constituent of
\begin{displaymath}
L(\alpha) \otimes (\Delta(\gamma) \otimes L(1))^{(1)} = G \otimes \Frob_p,
\end{displaymath}
where $G = L(\alpha) \otimes \Delta(\gamma)^{(1)}$. The highest weight of $G$ is $\mu = \alpha + p\gamma = \lambda - p\epsilon_i$, which has $\delta(\mu) \le \delta(\lambda) = r$. If $L(\nu)$ is a constituent of $G$ then $\nu \unlhd \mu$, which implies $\ell(\nu) \ge \ell(\mu)$, and so $\delta(\nu) \le \delta(\mu) \le r$, as required.
\end{proof}

\begin{remark}
When $n<p$ the Schur functor is an equivalence. The proposition holds in this case with the convention $\Pol_{n-p} = 0$. We note that the proposition is not optimal: for instance, if $n \ge 2r$, then one can take $G$ to belong to $\Pol_{n-p}^{\le r-p}$.
\end{remark}

\subsection{The Schur functor in bounded level} \label{ss:Schur-level}

The Schur functor induces an exact functor
\begin{equation} \label{eq:F-level}
\cF_n \colon \Pol_n^{\le r} \to \Rep(\fS_n)^{\le r}.
\end{equation}
Indeed, it suffices to show that the simples of $\Pol_n^{\le r}$ are mapped to simples of $\Rep(\fS_n)^{\le r}$, and this follows from \eqref{eq:schurL}. We now show:

\begin{proposition} \label{prop:Schur-level}
The functor \eqref{eq:F-level} is a Serre quotient, provided $n \ge 2r+2$.
\end{proposition}

We begin with a lemma. For a subset $T$ of $[n]$, let $\fS_T$ be the usual subgroup of $\fS_n$. Let $x_T = \sum_{\sigma \in \fS_T} \sgn(\sigma) \sigma$, regarded as an element of the group algebra $k[\fS_n]$.

\begin{lemma} \label{lem:Schur-level}
Suppose $n \ge 2r+2$. Let $T_1, \ldots, T_s$ be pairwise disjoint non-empty subsets of $[n]$ such that $\sum_{i=1}^s (\vert T_i \vert - 1) \ge r+1$. Then $x = x_{T_1} \cdots x_{T_s}$ kills every object in $\Rep(\fS_n)^{\le r}$.
\end{lemma}

\begin{proof}
Singleton $T_i$'s are irrelevant so we assume each $T_i$ has size at least two. If $T \subset T'$ then $x_{T'}$ is a multiple of $x_T$ in $k[\fS_n]$; it follows that we are free to discard elements from the $T_i$'s. In particular, it suffices to treat the case where $\sum_{i=1}^s (\vert T_i \vert - 1) = r+1$. We assume this in what follows. Note that our assumptions imply $s \le r+1$.

We proceed by descending induction on $s$. We first treat the base case where $s = r+1$ and each $T_i$ has size two. Consider a pure tensor $e_{i_1} \otimes \cdots \otimes e_{i_r}$ in $V_n^{\otimes r}$. Since $T_1, \ldots, T_{r+1}$ are disjoint, there is some $j$ such that $T_j$ contains none of the indices $i_1, \ldots, i_r$. It follows that $x_{T_j}$ kills this pure tensor. We thus see that $x$ kills every basis vector of $V_n^{\otimes r}$, and thus kills the whole module. It therefore kills every subquotient, and in particular, every simple object of $\Rep(\fS_n)^{\le r}$. Now, each $T_i$ is idempotent up to a factor of 2, and so $x$ is idempotent up to a non-zero scalar. It follows that if $x$ kills two modules then it kills any extension of them. Thus $x$ kills all of $\Rep(\fS_n)^{\le r}$, as required.

Now suppose $s<r+1$ and the result has been proved for larger $s$. Suppose without loss of generality that $T=T_1$ has cardinality $\ge 3$, and write $x = x_T y$, where $y = x_{T_2} \cdots x_{T_s}$. Fix an element $j$ of $[n]$ outside of $\bigcup_{i=1}^s T_i$; note that the union has size $s+r+1<n$, and so such a $j$ exists. For $i \in T$, the inductive hypothesis shows that
\begin{displaymath}
(1 - (i\;j)) \cdot x_{T \setminus i} \cdot y \cdot V = 0.
\end{displaymath}
Since $x_T$ is a multiple of $x_{T \setminus i}$, it follows that $x V \subset x_{T \setminus i} y V$. Thus $xV$ is fixed by $(i\;j)$ for all $i \in T$. Since these transpositions generate $\fS_{T \cup \{j\}}$, it follows that this group acts trivially on $xV$, and so the subgroup $\fS_T$ does as well. However, $\fS_T$ also acts by the sign character on $xV$. We conclude $xV = 0$, as required.
\end{proof}

We now return to the proof of the proposition.

\begin{proof}[Proof of Proposition~\ref{prop:Schur-level}]
It suffices\footnote{Suppose $F \colon \cA \to \cB$ is a Serre quotient and $\cA' \subset \cA$ and $\cB' \subset \cB$ are Serre subcategories such that $F$ restricts to an essentially surjective functor $F' \colon \cA' \to \cB'$. Then $F'$ is a Serre quotient.} to show that every object of $\Rep(\fS_n)^{\le r}$ admits a lift under $\cF_n$ to $\Pol_n^{\le r}$. Let $V \in \Rep(\fS_n)^{\le r}$ be given. Define $M \in \Pol_n$ by
\begin{displaymath}
M(W) = \im \big( (W^{\otimes n} \otimes V(\sgn))_{\fS_n} \xrightarrow{\mathrm{Nm}} (W^{\otimes n} \otimes V(\sgn))^{\fS_n} \big),
\end{displaymath}
where $\mathrm{Nm}$ is the map $\sum_{\sigma \in \fS_n} \sigma$. For a partition $\alpha$ of $n$, the $\alpha$ weight space of $W^{\otimes n}$ is the permutation module $k[\fS_n/\fS_{\alpha}]$, where $\fS_{\alpha}$ is the Young subgroup, assuming $\dim{W}$ is sufficiently large. We thus see that the $\alpha$-weight space of $M(W)$ is the image of the norm map for $\fS_{\alpha}$ on $V(\sgn)$. In other words, if $[n] = \bigsqcup_{i=1}^n T_i$ is the standard partition associated to $\alpha$, then
\begin{displaymath}
M(W)_{\alpha} = x_{T_1} \cdots x_{T_n} V
\end{displaymath}
In particular, taking $\alpha=(1^n)$ shows that $M(W)_{\alpha} = V$, i.e., $\cF_n(M) = V$.

To complete the proof, it suffices to show that $M$ belongs to $\Pol_n^{\le r}$. To this end, we must show that $M(W)_{\alpha}=0$ whenever $\alpha$ is a partition with more than $r$ boxes outside of the first column. Letting $s=\ell(\alpha)$, this exactly means $\sum_{i=1}^s (\alpha_i-1) \ge r+1$. Thus the required vanishing follows from Lemma~\ref{lem:Schur-level}.
\end{proof}

Given a $k$-linear abelian category $\cE$ and a full subcategory $\cE_0$, we say that $\cE_0$ is \defn{dominant} in $\cE$ if for any $k$-linear abelian category $\cT$, the restriction functor
\begin{displaymath}
\Fun_{\rm ex}(\cE, \cT) \to \Fun(\cE_0, \cT)
\end{displaymath}
is fully faithful. We discuss dominance in some detail in \S \ref{ss:res}. We will encounter several examples of dominant subcategories; the following proposition gives the first of these.

\begin{proposition} \label{prop:Young-dom}
If $n \ge 2r+2$ then $\Young_n^{\le r}$ is a dominant subcategory of $\Rep(\fS_n)^{\le r}$.
\end{proposition}

\begin{proof}
Consider the following commutative diagram
\begin{displaymath}
\xymatrix{
\Fun_{\rm ex}(\Rep(\fS_n)^{\le r}, \cT) \ar[r] \ar[d] & \Fun(\Young_n^{\le r}, \cT) \ar[d] \\
\Fun_{\rm ex}(\Pol_n^{\le r}, \cT) \ar[r] & \Fun(\Tilt(\Pol_n^{\le r}), \cT) }
\end{displaymath}
The left functor is fully faithful since $\cF_n$ is a Serre quotient on the bounded level categories (Proposition~\ref{prop:Schur-level}), the bottom functor is fully faithful since $\Tilt(\Pol_n^{\le r})$ is dominant in $\Pol_n^{\le r}$ (Corollary~\ref{cor:tilt-dom}), and the right functor is an equivalence (Proposition~\ref{prop:tilt-young}). The result thus follows.
\end{proof}

\subsection{Inverse Schur functor bounds}

We now establish some bounds on the inverse Schur functor. These bounds are needed to interpolate this functor (see \S \ref{ss:interp-schur}).

\begin{proposition} \label{prop:Gbound}
Given $r \in \bN$ there exists $c$ such that for any $n>2r$ and any $V$ in $\Rep(\fS_n)^{\le r}$ we have: (a) $\cG(V) \in \Pol_n^{\le 2r}$; and (b) $\len{\cG(V)} \le c \cdot \len{V}$.
\end{proposition}

\begin{proof}
(a) Following \cite{KLP}, define the \defn{2-rank} of $V$, denoted $\fr_2(V)$, to be the maximum number $s$ for which there exist commuting transpositions $\tau_1, \ldots, \tau_s$ in $\fS_n$ and a non-zero vector $v \in V$ such that $\tau_i v = -v$ for all $1 \le i \le s$.

Suppose $L(\mu)$ appears in $\cG(V)$. Then there is a non-zero map $P(\mu) \to \cG(V)$, and thus, by adjunction, a non-zero map $\cF(P(\mu)) \to V$. Since $\cF(P(\mu))=Y^{\mu} \otimes \sgn$ is a summand of $M^{\mu} \otimes \sgn$, we thus have a non-zero map $M^{\mu} \otimes \sgn \to V$. By Frobenius reciprocity, this gives a non-zero map $\sgn \to V$ of $\fS_{\mu}$-representations; recall that $\fS_{\mu}$ is the Young subgroup corresponding to $\mu$. Since $\fS_{\mu_i}$ contains $\lfloor \tfrac{\mu_i}{2} \rfloor$ disjoint transpositions, we thus find
\begin{displaymath}
\sum_{i=1}^s \lfloor \tfrac{\mu_i}{2} \rfloor \le \fr_2(V),
\end{displaymath}
where $s=\ell(\mu)$. Now, for any $a \in \bN$, we have $\tfrac{1}{2} (a-1) \le \lfloor \tfrac{a}{2} \rfloor$. Also, $\sum_{i=1}^s (\mu_i-1)$ is the number of boxes in $\mu$ outside the first column; call this $\delta(\mu)$. Combining these two observations with the above yields
\begin{displaymath}
\delta(\mu) \le 2 \fr_2(V).
\end{displaymath}

We now apply the above observation to $V=D^{\lambda[n]}$ where $\lambda$ is $p$-regular and $\vert \lambda \vert \le r$. By \cite[Theorem~3.16]{KLP} (or Remark~\ref{rmk:2rank} below), we have $\fr_2(D^{\lambda[n]}) \le r$; this uses the assumption $n>2r$. The above discussion thus shows that if $L(\mu)$ appears in $\cG(D^{\lambda[n]})$ then $\delta(\mu) \le 2r$. This exactly says that $\cG(D^{\lambda[n]})$ has level $\le 2r$. The general level bound now follows by d\'evissage. In a little more detail, suppose $V$ has level $\le r$. If $V$ is non-zero then there is a short exact sequence
\begin{displaymath}
0 \to V' \to V \to D^{\lambda[n]} \to 0
\end{displaymath}
where $\lambda$ is $p$-regular and $\vert \lambda \vert \le r$. Applying $\cG$, we find
\begin{displaymath}
0 \to \cG(V') \to \cG(V) \to \cG(D^{\lambda[n]}).
\end{displaymath}
We have seen that $\cG(D^{\lambda[n]})$ has level $\le 2r$, and we can assume that $\cG(V')$ has level $\le 2r$ by induction on length. Thus $\cG(V)$ has level $\le 2r$, as required.

(b) Let $\lambda$ be $p$-regular with $\vert \lambda \vert \le r$. Suppose we have a non-zero map $L(\mu^{\dag}) \to \cG(D^{\lambda[n]})$. By adjunction, we have a non-zero map $\cF(L(\mu^{\dag})) \to D^{\lambda[n]}$. From \eqref{eq:schurL}, we see that this can only happen if $\mu=\lambda[n]$. We thus see that the socle of $\cG(D^{\lambda[n]})$ is the simple object $L(\lambda^{\dag}(n))$. Since $\cG(D^{\lambda[n]})$ belongs to $\Pol_n^{\le 2r}$ by part (a), it follows that it injects into the injective envelope of $L(\lambda^{\dag}(n))$ in this category. We thus find that the length of $\cG(D^{\lambda[n]})$ is bounded above by $c(r,n)$, the maximum length of an indecomposable injective in $\Pol_n^{\le 2r}$. By the periodicity result (Corollary~\ref{cor:pol-period}), $c(r,n)$ is bounded when $r$ is fixed and $n$ varies; say $c(r,n) \le c(r)$. We have thus shown that $\len \cG(V) \le c(r) \cdot \len{V}$ when $V$ has length $\le 1$. The general case now follows by d\'evissage, as in part (a).
\end{proof}

\begin{remark} \label{rmk:2rank}
There is a short proof of the bound on 2-rank used in the above theorem. Let $\lambda$ be a partition of $r$, let $n>2r$, and suppose $s$ is the 2-rank of $D^{\lambda[n]}$. Identify $H = (\bZ/2)^s$ with the subgroup of $\fS_n$ generated by $s$ disjoint transpositions. The restriction of $V_n$ to $H$ decomposes as $\bone^{\oplus (n-s)} \oplus \bigoplus_{i=1}^s E_i$, where $E_i$ is the 1-dimensional representation where the $i$th transposition in $H$ acts by $-1$, and the other generators act trivially. We thus see that the simple $H$-constituents in $V_n^{\otimes r}$ are obtained by tensoring together at most $r$ of the $E_i$'s. Since $\Rep(H)$ is semi-simple, the same is true for $D^{\lambda[n]}$, as it is a subquotient of $V_n^{\otimes r}$. On the other hand, $D^{\lambda[n]}$ contains a tensor product of $s$ distinct $E_i$'s; that is exactly what 2-rank $s$ means. We thus find $s \le r$, as required.
\end{remark}

We now give an application of the proposition. We first require a lemma.

\begin{lemma} \label{lem:Poln-uniform}
Given $r$ there exists $c=c(r)$ such that the following holds, for any $n$. If $M$ is an object of $\Pol_n^{\le r}$ of length $\le \ell$ then there is a complex $T^{\bullet}$ such that:
\begin{enumerate}
\item Each $T^i$ is a sum of at most $c \ell$ modules of the form $T(\lambda(n))$ with $\vert \lambda \vert \le r$.
\item $T^i$ is non-zero only for $i \in [-c, c]$.
\item $T^{\bullet}$ is exact away from degree~0.
\item $M \cong \rH^0(T^{\bullet})$.
\end{enumerate}
\end{lemma}

\begin{proof}
The natural functor $\rK^b(\Tilt(\Pol_n^{\le r})) \to D^b(\Pol_n^{\le r})$ is an equivalence (Proposition~\ref{prop:hwc}). For each simple $L_i$ in $\Pol_n^{\le r}$, choose a quasi isomorphism $X^{\bullet}_i = L_i$, where $X^{\bullet}_i$ is a tilting complex. Let $c = c(r,n)$ be such that each $X^{\bullet}_i$ is in degrees $[-c, c]$ and each $X^j_i$ is a sum of at most $c$ indecomposable tilting modules. By the periodicity result (Corollary~\ref{cor:pol-period}), $c(r,n)$ is bounded when $r$ is fixed, and so we can take $c(r)$ to be the maximum of $c(r,n)$ over $n$. Now, if $M$ has length $\le \ell$ then $M$ is quasi-isomorphic to a complex admitting a length $\ell$ filtration with graded pieces of the form $X^{\bullet}_i$, and so the result follows.
\end{proof}

The following is the application; it offers control over which tensor powers of $V_n$ an object of $\Rep(\fS_n)$ appears in.

\begin{corollary} \label{cor:Sn-uniform}
Given $r$ there exists $c=c(r)$ such that the following holds for any $n>2r$. If $V$ is an object of $\Rep(\fS_n)^{\le r}$ of length $\le \ell$ then there is a complex $Y^{\bullet}$ such that:
\begin{enumerate}
\item Each $Y^i$ is a sum of at most $c \ell$ objects of the form $Y^{\lambda[n]}$ with $\vert \lambda \vert \le 2r$.
\item $Y^i$ is non-zero only for $i \in [-c, c]$.
\item $Y^{\bullet}$ is exact away from degree~0.
\item $V \cong \rH^0(Y^{\bullet})$.
\end{enumerate}
In particular, $V$ is isomorphic to a subquotient of $(V_n^{\otimes 2r})^{\oplus c\ell}$.
\end{corollary}

\begin{proof}
Take $c_1$ to be the constant from Lemma~\ref{lem:Poln-uniform} for $2r$ and let $c_2$ be the constant from Proposition~\ref{prop:Gbound}(b) for $r$. We show that $c=c_1c_2$ works. Let $V$ be an object of $\Rep(\fS_n)^{\le r}$ of length $\le \ell$. By Proposition~\ref{prop:Gbound}, $\cG_n(V)$ belongs to $\Pol_n^{\le 2r}$ has length $\le c_2 \ell$. By Lemma~\ref{lem:Poln-uniform}, it follows that there is a complex $T^{\bullet}$ such that $T^i$ is non-zero only in degrees $[-c, c]$, each $T^i$ is a sum of at most $c \ell$ indecomposable tilting modules in $\Tilt_n^{\le r}$, and $T^{\bullet}$ is quasi-isomorphic to $\cG_n(V)$. Putting $Y^{\bullet} = \cF_n(T^{\bullet})$, it is clear that (a)--(d) holds. For the final statement, simply note that any $Y^{\lambda[n]}$ with $\vert \lambda \vert \le 2r$ is a subquotient of $V_n^{\otimes 2r}$, and so $Y_0$ is a subquotient of $(V_n^{\otimes 2r})^{\oplus c\ell}$.
\end{proof}

\subsection{Periodicity for Serre subcategories}

As a final application of the results in this section, we obtain the following periodicity theorem.

\begin{theorem} \label{thm:serreperiodicity}
Given $r$ there exists $N$ and $s$ such that the following holds: if $n,m > N$ and $n \equiv m \pmod{p^s}$ then there is a unique (up to isomorphism) equivalence of categories
\begin{displaymath}
\Rep(\fS_n)^{\le r} \to \Rep(\fS_m)^{\le r}
\end{displaymath}
extending the equivalence $\Perm_n^{\le r} \to \Perm_m^{\le r}$ from Proposition~\ref{prop:periodicity}. This functor satisfies $D^{\lambda[n]} \mapsto D^{\lambda[m]}$ and $S^{\lambda[n]} \mapsto S^{\lambda[m]}$ for a partition $\lambda$ of size $\le r$.
\end{theorem}

\begin{proof}
Let $N$ and $s$ be such that the periodicity result for $\Pol_{\bullet}^{\le 2r}$ holds (Proposition~\ref{cor:pol-period}), and also assume $N > 4r$. Let $\Psi_{n,m} \colon \Pol_n^{\le 2r} \to \Pol_m^{\le 2r}$ be the periodicity equivalence. Define
\begin{displaymath}
\Phi_{n,m} \colon \Rep(\fS_n)^{\le r} \to \Rep(\fS_m), \qquad \Phi_{n,m} = \cF_m \circ \Psi_{n,m} \circ \cG_n.
\end{displaymath}
This is well-defined since $\cG_n$ maps $\Rep(\fS_n)^{\le r}$ into $\Pol_n^{\le 2r}$ (Proposition~\ref{prop:Gbound}). The functor $\Phi_{n,m}$ is left-exact since $\cF_m$ and $\Psi_{n,m}$ are exact and $\cG_n$ is left-exact. It is clear that $\Phi_{n,m}$ maps $S^{\lambda[n]}$ to $S^{\lambda[m]}$ for $\vert \lambda \vert \le r$.

Let $V$ be an object of $\Rep(\fS_n)^{\le r}$ with simple constituents $D^{\lambda_i[n]}$, where $\lambda_1, \ldots, \lambda_a$ are partitions of size at most $r$. Since $\cF_n(\cG_n(V)) = V$, we see that the simple constituents of $\cG_n(V)$ are the $L(\lambda_i^{\dag}(n))$, together with some additional constituents the are killed by $\cF_n$, say $L(\mu_j^{\dag}(n))$ where the $\mu_j$ are $p$-singular and $1 \le j \le b$. The simple constituents of $\Psi_{n,m}(\cG_n(V))$ are the $L(\lambda_i^{\dag}(m))$ and $L(\mu_j^{\dag}(m))$. Applying $\cF_m$, we see that the simple constituents of $\Phi_{n,m}(V)$ are the $D^{\lambda_i[m]}$; note that $\mu_j^{\dag}(m)$ is $p$-singular. In particular, $\Phi_{n,m}(V)$ has level $\le r$ and the same length as $V$. Since $\Phi_{n,m}$ is left-exact and preserves length, it is thus exact. We have therefore defined an exact functor
\begin{displaymath}
\Phi_{n,m} \colon \Rep(\fS_n)^{\le r} \to \Rep(\fS_m)^{\le r}
\end{displaymath}
extending the equivalence on the $\Perm$ categories. This discussion also shows that the functor maps $D^{\lambda[n]}$ to $D^{\lambda[m]}$.

Since $\Phi_{m,n} \circ \Phi_{n,m}$ is isomorphic to the identity on $\Perm_n^{\le r}$, it is itself isomorphic to the identity (Proposition~\ref{prop:Young-dom}); similarly $\Phi_{n,m} \circ \Phi_{m,n}$ is isomorphic to the identity. We have thus shown that $\Phi_{n,m}$ is an equivalence. It is the unique equivalence extending the equivalence on the $\Perm$ categories by Proposition~\ref{prop:Young-dom}.
\end{proof}

\begin{remark}
The statement of \cite[Corollary 2.11]{Harman1} looks very similar to that of Theorem~\ref{thm:serreperiodicity}, however there is a key difference: Theorem~\ref{thm:serreperiodicity} works with Serre subcategories, whereas \cite{Harman1} uses more subtly defined categories of subquotients of prescribed permutation modules. The new ingredient that allows for this improvement is the bound on the inverse Schur functor from Proposition~\ref{prop:Gbound}.
\end{remark}

\section{Infinite level categories}

In this section, we study the categories $\Rep(\fS)$ and $\Pol_{\infty}$, and their connection to representation stability. We prove that $\Pol_{\infty}$ has a highest weight structure (Theorem~\ref{mainthm:Pol}). We also discuss the Schur functor $\cF_{\infty}$. 

\subsection{The infinite symmetric group} \label{ss:Sinf}

Let $\fS$ be the infinite symmetric group, which we define as the union of the finite symmetric groups $\fS_n$. We let $\Omega = \{ 1, 2, \ldots\}$ be the set on which $\fS$ acts. Let $\VV$ be the $k$-vector space with basis $e_i$ for $i \in \Omega$, which we regard as a representation of $\fS$. We define $\Rep(\fS)$ to be the full abelian subcategory of the category of $k[\fS]$-modules generated by tensor powers of $\VV$. Thus an object of $\Rep(\fS)$ is a subquotient of a finite direct sum of tensor powers of $\VV$. We refer to \cite[\S 3]{smod} for general background on this category.

\begin{proposition} \label{prop:Sinf-fin-len}
Every object of $\Rep(\fS)$ has finite length.
\end{proposition}

\begin{proof}
This is well-known (see, e.g., \cite[Corollary~3.5]{smod}), but we include a short proof for completeness. It suffices to show that $\VV^{\otimes r}$ has finite length for each $r$. Fix $r$. By \cite[Theorem~1]{James2} there is some $\ell$ such that $V_n^{\otimes r}$ has length $\le \ell$ as an $\fS_n$-module for all $n$. We claim that $\VV^{\otimes r}$ has length $\le \ell$. Suppose not, and let $0=M_0 \subset \cdots \subset M_{\ell+1}$ be a strict chain of $\fS$-submodules of $\VV^{\otimes r}$. Identify $V_n$ with the span of $e_1, \ldots, e_n$ in $\VV$. For each $1 \le i \le \ell+1$, choose an element $x_i$ of $M_i$ that does not belong to $M_{i-1}$. For $n$ sufficiently large, each $x_i$ belongs to $V_n^{\otimes r}$. But then $M_{\bullet} \cap V_n^{\otimes r}$ is a strict chain of length $\ell+1$ in $V_n^{\otimes r}$, a contradiction.
\end{proof}

Let $\lambda = (\lambda_1, \ldots, \lambda_r)$ be a composition of $n$. Let $\fS(n)$ be the subgroup of $\fS$ consisting of permutations that fix each of $1, \ldots, n$. Note that $\fS_n \times \fS(n)$ is a subgroup of $\fS$. We define $\MM^{\lambda}$ to be the induction of the trivial representation of $\fS_{\lambda} \times \fS(n)$ to $\fS$. Explicitly, $\MM^{\lambda}$ has a basis indexed by tuples $(A_1, \ldots, A_r)$ where $A_i$ is a subset of $\Omega$ of size $\lambda_i$ and the $A_i$'s are disjoint. One easily sees that $\MM^{\lambda}$ is a quotient of $\VV^{\otimes n}$, and thus belongs to $\Rep(\fS)$. We let $\Perm_{\infty}$ be the full subcategory of $\Rep(\fS)$ spanned by direct sums of these modules, and we let $\Young_{\infty}$ be the Karoubi envelope of $\Perm_{\infty}$. It is easy to see that these are tensor subcategories of $\Rep(\fS)$. Moreover:

\begin{proposition} \label{prop:Sinf-Young-ff}
The category $\Young_{\infty}$ is a dominant subcategory of $\Rep(\fS)$  in the sense of \S \ref{ss:Schur-level}: for any $k$-linear abelian category $\cT$, the restriction functor
\begin{displaymath}
\Fun_{\rm ex}(\Rep(\fS), \cT) \to \Fun(\Young_{\infty}, \cT)
\end{displaymath}
is fully faithful.
\end{proposition}

\begin{proof}
Any vector $v \in \VV^{\otimes r}$ is fixed by $\fS(n)$ for $n$ sufficiently large. Indeed, if we express $v$ as a linear combination of pure tensors in the basis vectors, we can take $n$ to be larger than all indices appearing. It follows that $v$ is in the image of a map $\MM^{(1^n)} \to \VV^{\otimes r}$, as the former is the induction of the trivial representation from $\fS(n)$. We thus see that every object of $\Rep(\fS)$ is a quotient of an object from $\Perm_{\infty}$; in fact, we only need direct sums of objects of the form $\MM^{(1^n)}$. The statement now follows from Proposition~\ref{prop:dom-quot}.
\end{proof}

Although dominance does not refer to the tensor product, it turns out to have consequences for tensor functors:

\begin{corollary} \label{cor:Sinf-Young-ff}
Let $\cT$ be an abelian tensor category with exact tensor product. Then
\begin{displaymath}
\xymatrix{
\Fun^{\otimes}_{\rm ex}(\Rep(\fS), \cT) \ar[r] \ar[d] & \Fun^{\otimes}(\Young_{\infty}, \cT) \ar[d] \\
\Fun_{\rm ex}(\Rep(\fS), \cT) \ar[r] & \Fun(\Young_{\infty}, \cT) }
\end{displaymath}
is a 2-cartesian square\footnote{See \S \ref{ss:2cart} for background on 2-cartesian squares.}. In particular, the restriction functor
\begin{displaymath}
\Fun^{\otimes}_{\rm ex}(\Rep(\fS), \cT) \to \Fun^{\otimes}(\Young_{\infty}, \cT)
\end{displaymath}
is fully faithful.
\end{corollary}

\begin{proof}
This follows from general categorical considerations; see \S \ref{ss:res}.
\end{proof}

Concretely, the square being 2-cartesian means that if $F \colon \Rep(\fS) \to \cT$ is an exact functor then giving $F$ a symmetric monoidal structure is equivalent to giving its restriction to $\Young_{\infty}$ a symmetric monoidal structure.

\begin{remark} \label{rmk:Ten-inf}
Let $\Ten_{\infty}$ be the full subcategory of $\Rep(\fS)$ spanned by direct sums of tensor powers of $\VV$. The module $\MM^{(1^n)}$ is a direct summand of $\VV^{\otimes n}$. Thus the proof of Proposition~\ref{prop:Sinf-Young-ff} shows that $\Ten_{\infty}$ is a dominant subcategory of $\Rep(\fS)$. In particular, there is a version of Corollary~\ref{cor:Sinf-Young-ff} with $\Ten_{\infty}$ in place of $\Young_{\infty}$.
\end{remark}

\begin{remark} \label{rmk:perm-inf}
The category $\Perm_{\infty}$ coincides with the category $\Perm(\fS, \sY)$ defined in \S \ref{ss:PermG}, where $\sY$ is the Young stabilizer class (see \S \ref{ss:symgp}).
\end{remark}

\subsection{$\FI$-modules} \label{ss:fi}

The notion of $\FI$-module, introduced in \cite{CEF}, can be quite useful in studying the representation theory of $\fS$. We recall some of the basic ideas here, and refer to \cite[\S 2]{smod} for additional background.

Let $\FI$ be the category of finite sets and injective maps. An \defn{$\FI$-module} is a functor from $\FI$ to the category of $k$-vector spaces. Concretely, an $\FI$-module $M$ is a sequence $(M_n)_{n \ge 0}$, where $M_n$ is a $k[\fS_n$]-module, equipped with transition maps $M_n \to M_{n+1}$ satisfying certain conditions; see \cite{CEF}. Given some collection $S$ of elements in $M_n$, for varying $n$, there is a smallest $\FI$-submodule of $M$ containing these elements; this is called the $\FI$-submodule \defn{generated} by $S$. In particular, we have a notion of \defn{finitely generated} $\FI$-module. An important theorem is that a finitely generated $\FI$-module is noetherian, in the sense that any $\FI$-submodule is again finitely generated \cite{CEFN}. It follows that the category of finitely generated $\FI$-modules is abelian. We denote this category by $\Mod_{\FI}$.

For two $\FI$-modules $M$ and $N$, we let $M \odot N$ be their pointwise tensor product, defined by $(M \odot N)_n = M_n \otimes N_n$. If $M$ and $N$ are finitely generated, so is $M \odot N$ \cite[Corollary~7.3.2]{catgb}. This gives $\Mod_{\FI}$ the structure of a tensor category.

Let $P_n$ be the $\FI$-module represented by $[n]$, that is, $P_n(S) = k[\Hom_{\FI}([n], S)]$. It follows from the Yoneda lemma that, for an $\FI$-module $M$, we have $\Hom_{\FI}(P_n, M) = M_n$. Since this is an exact functor of $M$, it follows that $P_n$ is projective. We call $P_n$ the \defn{principal projective} at $n$. An $\FI$-module is finitely generated if and only if it is a quotient of a finite direct sum of principal projectives.

Let $M$ be an $\FI$-module. We say that $x \in M_n$ is \defn{torsion} if it is killed by some injection $[n] \to [m]$. The torsion elements form an $\FI$-submodule of $M$. We say that $M$ is \defn{torsion} if all of its elements are. A finitely generated $\FI$-module is torsion if and only if it is supported in finitely many degrees. The full subcategory $\Mod^{\rm tors}_{\FI}$ of $\Mod_{\FI}$ spanned by the torsion modules is easily seen to be a Serre subcategory. Since the tensor product $\odot$ on $\Mod_{\FI}$ is exact and preserves the torsion category, it induces a tensor product on the Serre quotient $\Mod_{\FI}/\Mod_{\FI}^{\rm tors}$.

For an $\FI$-module $M$, put $T(M) = \varinjlim M_n$, where the transition maps are induced by the standard inclusions $[n] \to [n+1]$. One easily sees that there is a natural action of $\fS$ on $T(M)$. Moreover, if $N$ is a second $\FI$-module then is a natural isomorphism $T(M) \otimes T(N) \to T(M \odot N)$ compatible with the $\fS$-actions.

\begin{proposition} \label{prop:FI-S}
The functor $T$ induces an equivalence of tensor categories
\begin{displaymath}
\Mod_{\FI}/\Mod_{\FI}^{\rm tors} \to \Rep(\fS).
\end{displaymath}
\end{proposition}

\begin{proof}
See \cite[Proposition~3.4]{smod}; the equivalence there is for the ``big'' categories (without a finite generation assumption), but one easily sees that it restricts to an equivalence on the ``small'' categories that we are using.
\end{proof}

There is another perspective on $\FI$-modules that will be useful to us. Let $\Rep(\fS_*)$ be the product of the categories $\Rep(\fS_n)$ with $n \in \bN$. Thus an object $W$ of $\Rep(\fS_*)$, which we call an \defn{$\fS_*$-representation}, is a sequence $W = (W_n)_{n \ge 0}$, where $W_n$ is a finite dimensional $k[\fS_n]$-module. Note that a (pointwise finite) $\FI$-module has an underlying $\fS_*$-representation, simply by evaluating on $[n]$ for each $n \ge 0$. Given $\fS_*$-representations $V$ and $W$, we define a $\fS_*$-representations $V \otimes W$ by
\begin{displaymath}
(V \otimes W)_n = \bigoplus_{i+j=n} \Ind_{\fS_i \times \fS_j}^{\fS_n}(V_i \otimes W_j).
\end{displaymath}
It is well-known that $\otimes$ give $\Rep(\fS_*)$ the structure of a tensor category.

Let $\AA$ be the $\fS_*$-representation with $\AA_n=k$ for all $n$ (with trivial $\fS_n$ actions). Then $\AA$ is a commutative algebra object in the category $\Rep(\fS_*)$ with respect to $\otimes$; such algebras are called \defn{twisted commutative algebras}. We require the following essentially formal result: if $M$ is an $\fS_*$-representation then giving $M$ an $\FI$-module structure is equivalent to giving $M$ an $\AA$-module structure. Alternatively, if $E_n$ denotes the regular representation of $\fS_n$, regarded as an object of $\Rep(\fS_*)$ concentrated in degree $n$, then there is an equivalence
\begin{displaymath}
\Mod_{\AA} \to \Mod_{\FI}, \qquad \AA \otimes E_n \mapsto P_n,
\end{displaymath}
which is (isomorphic to) the identity on the underlying $\fS_*$-representations; here $\Mod_{\AA}$ is the category of finitely generated $\AA$-modules. See \cite[Proposition~7.2.5]{catgb} for details.

\begin{example} \label{ex:M}
For a partition $\lambda$, put $\tilde{\MM}^{\lambda} = \AA \otimes M^{\lambda}$. One easily sees that the degree $n$ piece of $\tilde{\MM}^{\lambda}$ is $M^{\lambda[n]}$ when $\lambda[n]$ is a composition (i.e., $n \ge \vert \lambda \vert$), and~0 otherwise. A simple computation shows that $T(\tilde{\MM}^{\lambda})$ is naturally identified with $\MM^{\lambda}$.
\end{example}

\begin{remark} \label{rmk:Sinf-simple}
The simple objects of $\Rep(\fS)$ are known to correspond to $p$-regular partitions \cite{nagpal2}. However, if $M$ is an $\FI$-module representing the simple corresponding to $\lambda$ then $M_n$ need not coincide with $D^{\lambda[n]}$; in fact, for $\lambda = (p,2)$, Kriz \cite{Kriz} has shown that $M_n$ has length at least two for all $n \gg 0$.
\end{remark}

\subsection{The algebra $\BB$} \label{ss:B}

We now turn to a limiting version $\Pol_{\infty}$ of $\Pol_n$. To construct this category, we take Proposition~\ref{prop:FI-S} as inspiration: we first define an analog of $\AA$-modules on the polynomial functor side, and then define $\Pol_{\infty}$ as a Serre quotient of this category. In \S \ref{ss:B}, we carry out the first step. See Remark~\ref{rmk:Pol-rep} for a more direct construction of $\Pol_{\infty}$.

Let $\Pol_{\ast}$ be the product of the categories $\Pol_n$. An object $F$ of $\Pol_{\ast}$ is a sequence $F=(F_n)_{n \ge 0}$, where $F_n$ is an object of $\Pol_n$. We view $F$ as an inhomogeneous (strict) polynomial functor; note that $F$ may have infinite length, but each homogeneous piece $F_n$ has finite length. We regard $\Pol_n$ as the subcategory of $\Pol_{\ast}$ consisting of homogeneous functors of degree $n$. Given $F,G \in \Pol_{\ast}$, we define $F \otimes G$ to be their pointwise tensor product:
\begin{displaymath}
(F \otimes G)(V) = F(V) \otimes G(V).
\end{displaymath}
This gives $\Pol_{\ast}$ the structure of a tensor category. Let $c$ denote the symmetry of the tensor product on $\Pol_{\ast}$. Since $\Pol_{\ast}$ is graded, we can define a new symmetry $\tilde{c}$ using the sign rule: $\tilde{c}_{F,G} = (-1)^{nm} c_{F,G}$ for $F \in \Pol_n$ and $G \in \Pol_m$. We call this the \defn{super symmetry}.

Let $\BB=\bigoplus_{n \ge 0} \wedge^n$. This is an algebra object in $\Pol_{\ast}$, using the usual product structure on exterior powers; it is even commutative under the super symmetry $\tilde{c}$. We consider $\BB$-modules internal to $\Pol_{\ast}$. A $\BB$-module is \defn{finitely generated} if it is a quotient of $\BB \otimes V$ for some finite length object $V \in \Pol_{\ast}$. It is known that $\BB$ is noetherian, in the sense that any $\BB$-submodule of a finitely generated $\BB$-module is again finitely generated \cite[Theorem~3.2]{Gan}. It follows that the category of finitely generated $\BB$-modules is abelian. We denote this category by $\Mod_{\BB}$.

We mention two specific $\BB$-modules that will play an important role. First, if $P$ is a projective object of $\Pol_n$ then $\BB \otimes P$ is a projective object of $\BB$; indeed, for any $\BB$-module $M$ we have
\begin{displaymath}
\Hom_{\BB}(\BB \otimes P, M) = \Hom_{\Pol_n}(P, M_n)
\end{displaymath}
by adjunction, which is an exact functor of $M$. One easily sees that the $\BB \otimes P$ provide enough projectives. Second, for a partition $\lambda$, we have the module $\BB \otimes \wedge^{\lambda}$. We note that $(\BB \otimes \wedge^{\lambda})_n$ is $ \wedge^{\lambda[n]}$ when $\lambda[n]$ is a composition (i.e., $n \ge \vert \lambda \vert$), and~0 otherwise.

We say that a finitely generated $\BB$-module $M$ is \defn{torsion} if it is killed by a non-zero ideal of $\BB$; equivalently, $M$ has finite length as an object of $\Pol_{\ast}$ \cite[Lemma~3.3]{Gan}. We let $\Mod_{\BB}^{\rm tors}$ denote the torsion subcategory. It is a Serre subcategory of $\Mod_{\BB}$. A $\BB$-module $M$ is called \defn{saturated} (resp.\ \defn{derived saturated}) if $\Ext^i_{\BB}(T, M) = 0$ for all torsion $\BB$-modules $T$ and for all $i \in \{0,1\}$ (resp.\ for all $i \ge 0$). We require the following result about these modules:

\begin{proposition} \label{prop:Bsat}
For any finite length $V \in \Pol_{\ast}$, the module $\BB \otimes V$ is derived saturated.
\end{proposition}

\begin{proof}
This follows from \cite[Corollary~5.14]{Gan}; \cite{Gan} assumes that $k$ is algebraically closed, but the general case can be deduced by passing to the algebraic closure.
\end{proof}

\begin{remark}
One may wonder why we use the exterior algebra $\BB$ instead of the symmetric algebra. There are several (related) reasons: (a) the exterior algebra interacts better with the twisted Schur functor; (b) the graded pieces of $\BB$ are tilting modules; and (c) the module theory of the symmetric algebra is far more complicated than that of $\BB$ \cite{GanSym}.
\end{remark}

\subsection{Stable Weyl modules}

The next proposition shows that the standard objects $\Delta(\lambda(n))$, as $n$ varies, assemble into a finitely generated $\BB$-module. 

\begin{proposition} \label{prop:stableweyl}
For a partition $\lambda$, there is a finitely generated torsion-free $\BB$-module $\tilde{\bbDelta}({\lambda})$ such that $\tilde{\bbDelta}({\lambda})_N = \Delta({\lambda(N)})$ for all $N \ge \vert \lambda \vert + \lambda_1^{\dag}$.
\end{proposition}

\begin{proof}
Given a partition $\mu$ of $d$, index the tensor factors of $V^{\otimes d}$ by the boxes of $\mu$ ordered row by row. We let $\rho_\mu\colon V^{\otimes d}\to V^{\otimes d}$ be the permutation of tensor factors which rearranges them in column order, i.e.,
\begin{displaymath}
\rho_{\mu}(v_1\otimes\cdots\otimes v_d) = \left(\bigotimes_{i=0}^{\mu_1^\dag-1}v_{s_i(\mu)+1}\right) \otimes \left(\bigotimes_{i=0}^{\mu_2^\dag-1}v_{s_i(\mu)+2}\right) \otimes\cdots,
\end{displaymath}
where we set $s_0(\mu)=0$. Let $T^d \in \Pol_d$ be the tensor power functor, i.e., $T^d(V) = V^{\otimes d}$. Recall that the Weyl module $\Delta(\mu)$ is the image of the composite
\begin{displaymath}
\xymatrix@C=3em{
\Div^\mu \ar[r]^-{i_\mu} &
T^d \ar[r]^-{\rho_\mu} &
T^d \ar[r]^-{\pi_\mu} &
\wedge^{\mu^\dag}, }
\end{displaymath}
where $i_\mu$ is the natural inclusion and $\pi_\mu$ is the tensor product of the natural projections onto the exterior powers. Denote this map by $w_{\mu}$.

Let $d=\vert \lambda \vert$, $\mu = \lambda^{\dag}$, $r=\mu_1$, and $n=d+r$. Consider the $\BB$-module $\BB \otimes \wedge^{\mu}$. Since $\lambda(N)^\dag = \mu[N]$ for $N \geq n$, we have
\begin{displaymath}
\im(w_{\lambda(N)}) \subset \BB_{N-d} \otimes \wedge^{\mu} = (\BB \otimes \wedge^{\mu})_N.
\end{displaymath}
Define $\tilde{\bbDelta}(\lambda)_N = \im(w_{\lambda(N)})$ if $N \geq n$ and $0$ otherwise. We claim that $\tilde{\bbDelta}(\lambda)$ defines a $\BB$-submodule of $\BB \otimes \wedge^{\mu}$, i.e., the multiplication map
\begin{displaymath}
\BB_1 \otimes \im(w_{\lambda(N)}) \hookrightarrow \BB_1 \otimes \BB_{N-d} \otimes \wedge^{\mu} \to \BB_{N+1-d} \otimes \wedge^{\mu}
\end{displaymath}
lands in $\im(w_{\lambda(N+1)})$ for $N \geq n$. Consider the diagram
\begin{displaymath}
\xymatrix@C=3.5em{
T^1 \otimes \Div^{\lambda(N)} \ar[d]^{\sim} \ar[r]^-{\id \otimes i_{\lambda(N)}} & 
T^1 \otimes T^N \ar[d]^{\sim} \ar[r]^-{\id \otimes \rho_{\lambda(N)}} &
T^1 \otimes T^{N-d}\otimes T^d \ar[d]^{\sim} \ar[r]^-{\id \otimes \pi_{\lambda(N)}} & 
\wedge^1 \otimes \wedge^{N-d} \otimes \wedge^{\mu} \ar[d]^{m \otimes \id} \\
\Div^{\lambda(N)} \otimes T^1 \ar[r]^-{i_{\lambda(N+1)}} &
T^N \otimes T^1 \ar[r]^-{\rho_{\lambda(N+1)}} &
T^{N-d}\otimes T^1 \otimes T^d \ar[r]^-{\pi_{\lambda(N+1)}} &
\wedge^{N+1-d} \otimes \wedge^{\mu}
}
\end{displaymath}
where the first three vertical isomorphisms are cyclic permutations of the tensor factors, and $m$ is the multiplication of $\BB$. The first two squares commute by the definitions of $i_\mu$ and $\rho_\mu$, and the last square commutes up to the sign $(-1)^{N-d}$, whence the claim follows. More succinctly, this proves the formula
\begin{displaymath}
v \cdot w_{\lambda(N)}(u) = (-1)^{N-d} w_{\lambda(N+1)}(u \otimes v),
\end{displaymath}
where $u \in \Div^{\lambda(N)}(V)$, $v \in V$, and the product on the left is in the module $\BB \otimes \wedge^{\mu}$. Since $\BB \otimes \wedge^{\mu}$ is finitely generated and torsion-free, so is $\tilde{\bbDelta}(\lambda)$; here we invoke the noetherian property of $\BB$ \cite[Theorem~3.2]{Gan} for finite generation. (In fact, noetherianity is unnecessary here: it follows from the above displayed formula that $\tilde{\bbDelta}(\lambda)$ is generated in degree $d+r$.)
\end{proof}

\begin{remark}
One can show that the analog of Proposition~\ref{prop:stableweyl} for costandards fails: for a partition $\lambda$, there is not (in general) a finitely generated $\BB$-module $M$ such that $M_n = \nabla(\lambda(n))$ for $n \gg 0$. In fact, failure occurs already for $\lambda = (1)$.
\end{remark}

\subsection{Infinite degree polynomial functors} \label{ss:Pol-inf}

We are now ready to define our category of infinite degree polynomial functors:
\begin{displaymath}
\Pol_{\infty} = \Mod_{\BB}/\Mod_{\BB}^{\rm tors}.
\end{displaymath}
We let $\bbDelta(\lambda)$ be the image of $\tilde{\bbDelta}(\lambda)$ in $\Pol_{\infty}$, and we let $\wedge^{\infty}$ be the image of $\BB$. For $M \in \Pol_n$, the functor $M \otimes -$ is an exact endofunctor of $\Mod_{\BB}$ that preserves the torsion category. It thus defines an exact endofunctor of $\Pol_{\infty}$. In other words, $\Pol_{\infty}$ is a module category for (the finite length subcategory of) $\Pol_{\ast}$. We name some additional objects of $\Pol_{\infty}$:
\begin{displaymath}
\bbNabla(\lambda) = \wedge^{\infty} \otimes \nabla(\lambda), \quad
\TT(\lambda) = \wedge^{\infty} \otimes T(\lambda), \quad
\wedge^{\lambda[\infty]} = \wedge^{\infty} \otimes \wedge^{\lambda}.
\end{displaymath}
There is one more object we need:
\begin{displaymath}
\LL(\lambda) = \im(\bbDelta(\lambda) \to \bbNabla(\lambda)),
\end{displaymath}
where we take any non-zero map; we will show that there is just one non-zero map up to scalar multiples, and so this is well-defined. The following theorem, whose proof will take the bulk of \S \ref{ss:Pol-inf}, encompasses most of what we will need about the category $\Pol_{\infty}$. It is a more precise version of Theorem~\ref{mainthm:Pol}.

\begin{theorem} \label{thm:Pol-inf}
The category $\Pol_{\infty}$ is a lower-finite highest weight category with poset $(\Lambda, \unlhd)$. The simple, standard, costandard, and indecomposable tilting objects at $\lambda$ are $\LL(\lambda)$, $\bbDelta(\lambda)$, $\bbNabla(\lambda)$, and $\TT(\lambda)$.
\end{theorem}

\begin{remark}
We initially did not expect $\Pol_{\infty}$ to have a highest weight structure, and only came to suspect that it might after we discovered some properties that are consistent with it. One reason the highest weight structure is unexpected is the asymmetry between standards and costandards. We still do not feel that we have a good conceptual understanding of why this highest weight structure exists.
\end{remark}

Write $\Tilt(\Pol_{\infty})$ for the category of tilting modules. This category is generated by the modules $\TT(\lambda)$ under direct sums, and by the modules $\wedge^{\lambda[\infty]}$ under direct sums and summands. We record the following corollary of the theorem:

\begin{corollary} \label{cor:limit-tilt-res}
The tilting category $\Tilt(\Pol_{\infty})$ is a dominant subcategory of $\Pol_{\infty}$ in the sense of \S \ref{ss:Schur-level}: for any $k$-linear abelian category $\cT$, the restriction functor
\begin{displaymath}
\Fun_{\rm ex}(\Pol_{\infty}, \cT) \to \Fun(\Tilt(\Pol_{\infty}), \cT)
\end{displaymath}
is fully faithful.
\end{corollary}

\begin{proof}
This follows from Corollary~\ref{cor:tilt-dom}.
\end{proof}

We now begin the proof of Theorem~\ref{thm:Pol-inf}. Let $\Pol_{\infty}^{\le r}$ be the Serre subcategory of $\Pol_{\infty}$ generated by the objects $\wedge^{\infty} \otimes L(\lambda)$ with $\vert \lambda \vert \le r$. Define $\HH(\lambda)$ to be the intersection of the kernels of all maps $\wedge^{\infty} \otimes L(\lambda) \to C$, where $C$ belongs to $\Pol_{\infty}^{\le r-1}$ and $r = \vert \lambda \vert$. Recall that $I(\lambda)$ is the injective envelope of $L(\lambda)$ in $\Pol_r$.

\begin{lemma} \label{lem:Pol-inf-1}
We have the following (in which $\lambda$ is a partition of size $r$):
\begin{enumerate}
\item All objects of $\Pol_{\infty}$ have finite length.
\item The simple objects of $\Pol_{\infty}$ are exactly the $\HH(\mu)$ with $\mu \in \Lambda$.
\item The object $(\wedge^{\infty} \otimes L(\lambda))/\HH(\lambda)$ belongs to $\Pol_{\infty}^{\le r-1}$.
\item The object $\wedge^{\infty} \otimes I(\lambda)$ is the injective envelope of $\HH(\lambda)$ in $\Pol_{\infty}^{\le r}$.
\end{enumerate}
\end{lemma}

\begin{proof}
This follows from the results of \cite{GanAxioms}. Precisely, make the following definitions, using the notation of \cite{GanAxioms}:
\begin{itemize}
\item $\cA$ is the Serre quotient of the category of all $\BB$-modules by its torsion subcategory. This is a Grothendieck abelian category. (Here by ``all $\BB$-modules'' we mean the category of $\BB$-modules in the ind-category of $\Pol_{\ast}$.)
\item $\cL$ is the set of all partitions, and $\cL_n$ is the set of partitions of size $n$.
\item $K_{\lambda} = \wedge^{\infty} \otimes L(\lambda)$.
\item $I_{\lambda} = \wedge^{\infty} \otimes I(\lambda)$.
\end{itemize}
The lemma now follows from \cite[Theorem~2.6]{GanAxioms}. The hypotheses of the theorem are met by the results of \cite{Gan}; see \cite[\S 4.2]{GanAxioms}. We note that \cite{GanAxioms} assumes $k$ is algebraically closed, but the result for general $k$ can be deduced by passing to the closure.
\end{proof}

Let $\Rep(\GL_r)$ denote the category of finite dimensional algebraic representations of $\GL_r$. This is well-known to be a lower-finite highest weight category. There is an evaluation functor
\begin{displaymath}
\Pol_n \to \Rep(\GL_r), \qquad M \mapsto M(k^r).
\end{displaymath}
This functor preserves (or kills) the simples, standards, costandards, and indecomposable tiltings, e.g., $L(\lambda)$ is mapped to the simple indexed by $\lambda$ is $\ell(\lambda) \le r$, and to~0 otherwise.

\begin{lemma} \label{lem:Pol-inf-2}
Let $M$ be a finitely generated $\BB$-module, let $N$ be a costandard-filtered object of $\Pol_s$ for some $s$, and let $n \in \bN$ be fixed. Then for $r$ sufficiently large, we have a natural isomorphism
\begin{displaymath}
\Ext^n_{\BB}(M, \BB \otimes N) = \Ext^n_{\GL_r}(M_{r+s}(k^r), \det \otimes N(k^r)),
\end{displaymath}
where $\det$ is the determinant on $\GL_r$ and the $\Ext$ on the right is computed in $\Rep(\GL_r)$.
\end{lemma}

\begin{proof}
In what follows, $r$ is a natural number that is to be determined. For $F \in \Pol_{\ast}$, we write $\ol{F}$ in place of $F(k^r)$, which we regard as an algebraic representation of $\GL_r$. We also put $B = \BB(k^r) = \wedge(k^r)$. Note that $B$ is a finite dimensional algebra in $\Rep(\GL_r)$. We write $\otimes$ for the tensor product on $\Rep(\GL_r)$; note that $\overline{F \otimes G} = \ol{F} \otimes \ol{G}$.

Let $P^{\bullet} \to M$ be a projective resolution of $M$, where $P^i = \BB \otimes W^i$ and $W^i$ is a finite sum of objects of the form $\Div^{\lambda}$ (for varying $\lambda$); we use cohomological indexing so that subscripts are available for degrees in $\Pol_{\ast}$. Such a resolution exists since $\BB$ is noetherian. We thus see that $\rR \Hom_{\BB}(M, \BB \otimes N)$ is computed by the complex
\begin{displaymath}
\Hom_{\BB}(P^{\bullet}, \BB \otimes N) = \Hom_{\Pol_{\ast}}(W^{\bullet}, \BB \otimes N).
\end{displaymath}
Evaluation gives a map of complexes
\begin{equation} \label{eq:compare}
\Hom_{\Pol_{\ast}}(W^{\bullet}, \BB \otimes N) \to \Hom_{\GL_r}(\ol{W}{}^{\bullet}, B \otimes \ol{N}).
\end{equation}
Now, if $F, G \in \Pol_{\ast}$ have finite length, then evaluation gives an isomorphism
\begin{displaymath}
\Hom_{\Pol_{\ast}}(F, G) \to \Hom_{\GL_r}(\ol{F}, \ol{G})
\end{displaymath}
for $r$ sufficiently large. In fact, this is true more generally if $F$ has finite length and each graded piece of $G$ has finite length, since the graded pieces of $G$ outside the support of $F$ are irrelevant. We are in this situation above: each $W^i$ has finite length and the graded pieces of $\BB \otimes N$ have finite length. We can therefore take $r$ sufficiently large so that the map \eqref{eq:compare} is an isomorphism in cohomological degrees $n-1$, $n$, and $n+1$; we fix such an $r$ in what follows. We thus find
\begin{displaymath}
\Ext^n_{\BB}(M, \BB \otimes N) = \rH^n(\Hom_{\GL_r}(\ol{W}{}^{\bullet}, B \otimes \ol{N})).
\end{displaymath}
Now, $B$ is self-injective (forgetting $\GL_r$ actions), and its socle is concentrated in top degree. Thus if $E$ is a $\GL_r$-equivariant $B$-module then $\Hom_B(E, B) = E^* \otimes \det$ holds as $\GL_r$-representations. We thus find
\begin{displaymath}
\Hom_{\GL_r}(\ol{W}{}^{\bullet}, B \otimes \ol{N})
= \Hom_{B,\GL_r}(\ol{P}{}^{\bullet}, B \otimes \ol{N})
= \Hom_{\GL_r}(\ol{P}{}^{\bullet}, \det \otimes \ol{N})
\end{displaymath}
In the final $\Hom$, all representations are polynomial and the target is concentrated in degree $r+s$. We can thus replace $\ol{P}{}^{\bullet}$ by its degree $r+s$ piece without affecting the result. Now, $\ol{P}{}^{\bullet}_{r+s}$ has a standard filtration and $\det \otimes \ol{N}$ has a costandard filtration, and so the former is acyclic for the functor $\Hom_{\GL_r}(-, \det \otimes \ol{N})$. Since $\ol{P}{}^{\bullet}_{r+s}$ resolves $\ol{M}_{r+s}$, we see that the complex above computes $\rR \Hom_{\GL_r}(\ol{M}_{r+s}, \det \otimes \ol{N})$. The result thus follows.
\end{proof}

\begin{lemma} \label{lem:Pol-inf-3}
Let $\lambda$ and $\mu$ be partitions. Then
\begin{displaymath}
\Ext^i_{\Pol_{\infty}}(\bbDelta(\lambda), \bbNabla(\mu))
\end{displaymath}
vanishes for $i>0$. For $i=0$ is 1-dimensional when $\lambda=\mu$, and vanishes otherwise.
\end{lemma}

\begin{proof}
Let $M = \tilde{\bbDelta}(\lambda)$, let $N = \nabla(\mu)$, and let $s = \vert \mu \vert$. For $r \gg 0$, we have
\begin{displaymath}
\Ext^i_{\Pol_{\infty}}(\bbDelta(\lambda), \bbNabla(\mu)) =
\Ext^i_{\BB}(M, \BB \otimes N) = 
\Ext^i_{\GL_r}(M_{r+s}(k^r), \det \otimes N(k^r)),
\end{displaymath}
The first step uses that $\BB \otimes N$ is derived saturated (Proposition~\ref{prop:Bsat}), and the second step uses Lemma~\ref{lem:Pol-inf-2}. Since $M_{r+s} = \Delta(\lambda(r+s))$, we see that $M_{r+s}(k^r)$ is either~0 or the standard object of $\Rep(\GL_r)$ of weight $\lambda(r+s)$. On the other hand, $\det \otimes N(k^r)$ is the costandard of $\Rep(\GL_r)$ with highest weight $\mu+(1^r)$. Thus the above group vanishes for $i>0$ (Proposition~\ref{prop:hwc}). For $i=0$, it is one-dimensional if $\lambda(r+s) = \mu+(1^r)$, and vanishes otherwise. But this condition exactly means $\lambda = \mu$ when $r \gg 0$, as required.
\end{proof}

\begin{lemma} \label{lem:Pol-inf-4}
We have $\LL(\lambda) = \HH(\lambda)$, and this is the socle of $\bbNabla(\lambda)$ and the head of $\bbDelta(\lambda)$.
\end{lemma}

\begin{proof}
Put $r = \vert \lambda \vert$. The injection $\nabla(\lambda) \to I(\lambda)$ gives an injection $\bbNabla(\lambda) \to \wedge^{\infty} \otimes I(\lambda)$. Since the target is the injective envelope of $\HH(\lambda)$ in $\Pol_{\infty}^{\le r}$ by Lemma~\ref{lem:Pol-inf-1}, it follows that $\HH(\lambda)$ is the socle of $\bbNabla(\lambda)$. Now, for any $\mu$, we have an injection
\begin{displaymath}
\Hom(\bbDelta(\lambda), \HH(\mu)) \to \Hom(\bbDelta(\lambda), \bbNabla(\mu)).
\end{displaymath}
Appealing to Lemma~\ref{lem:Pol-inf-3}, we see that the source above has dimension~0 if $\lambda \ne \mu$, and dimension $\le 1$ is $\lambda=\mu$. It follows that the head of $\bbDelta(\lambda)$ if $\HH(\lambda)$. Finally, we can conclude that $\HH(\lambda) = \LL(\lambda)$.
\end{proof}

\begin{lemma} \label{lem:Pol-inf-5}
Let $\tilde{M}$ be a finitely generated $\BB$-module and let $M$ be its image in $\Pol_{\infty}$. Then
\begin{displaymath}
[M : \LL(\lambda)] \le [ \tilde{M}_n : L(\lambda(n)) ]
\end{displaymath}
for all $n \gg 0$. Here $[ - : -]$ denotes Jordan--H\"older multiplicity.
\end{lemma}

\begin{proof}
Lift the surjection $\bbDelta(\lambda) \to \LL(\lambda)$ to a map $X \to L$ of $\BB$-modules. We have $X_n = \Delta(\lambda(n))$ for $n \gg 0$, and the map $X_n \to L_n$ is surjective for $n \gg 0$. Since the head of $\Delta(\lambda(n))$ is $L(\lambda(n))$, we see $[L:L(\lambda(n))] \ge 1$ for all $n \gg 0$. Now, let $0 = F_0 \subset \cdots \subset F_n = \tilde{M}$ be a filtration by $\BB$-submodules such that the image of $F_{\bullet}$ in $\Pol_{\infty}$ is a composition series for $M$. If the image of $F_i/F_{i-1}$ is isomorphic to $\LL(\lambda)$ then $F_i/F_{i-1}$ is isomorphic to $L$ in all sufficiently large degrees, and so $[F_{i,n}/F_{i-1,n} : L(\lambda(n))] \ge 1$ for all $n \gg 0$. The result thus follows.
\end{proof}

\begin{lemma} \label{lem:Pol-inf-6}
Every simple constituent of $\ker(\bbDelta(\lambda) \to \LL(\lambda))$ and $\coker(\LL(\lambda) \to \bbNabla(\lambda))$ has the form $\LL(\mu)$ with $\mu \lhd \lambda$.
\end{lemma}

\begin{proof}
By Lemma~\ref{lem:Pol-inf-5}, we have
\begin{displaymath}
[ \bbDelta(\lambda) : \LL(\mu) ] \le [ \Delta(\lambda(n)) : L(\mu(n)) ]
\end{displaymath}
for all large $n$. The right side is~1 if $\lambda=\mu$, and only non-zero if $\mu(n) \unlhd \lambda(n)$, which is equivalent to $\mu \unlhd \lambda$ (Proposition~\ref{prop:stab-dom}). This proves the statement about $\bbDelta(\lambda)$.

Suppose $\lambda$ has size $r$, and let $n$ be large. We have $(\BB \otimes \nabla(\lambda))_n = \wedge^{n-r} \otimes \nabla(\lambda)$, and so applying Lemma~\ref{lem:Pol-inf-5} again, we find
\begin{displaymath}
[ \bbNabla(\lambda) : \LL(\mu) ] \le [ \wedge^{n-r} \otimes \nabla(\lambda) : L(\mu(n)) ]
\end{displaymath}
Let $S$ be the set of partitions $\lambda'$ such that $\lambda' \subset \lambda$ and $\lambda/\lambda'$ is a vertical strip; note that $\lambda' \unlhd \lambda$ for all $\lambda' \in S$. The Pieri rule shows that $\wedge^{n-r} \otimes \nabla(\lambda)$ has a filtration with graded pieces $\nabla(\lambda'(n))$ with $\lambda' \in S$. We thus see that the right side above is~1 if $\lambda = \mu$, and if it is non-zero then $\mu(n) \unlhd \lambda'(n)$ for some $\lambda' \in S$, which implies $\mu \unlhd \lambda$.
\end{proof}

Let us now take stock of where we are. We have shown:
\begin{itemize}
\item The $\LL(\lambda)$ are exactly the simple objects of $\Pol_{\infty}$ (Lemmas~\ref{lem:Pol-inf-1} and~\ref{lem:Pol-inf-4}).
\item $\bbDelta(\lambda)$ has head $\LL(\lambda)$, and $\bbNabla(\lambda)$ has socle $\LL(\lambda)$ (Lemma~\ref{lem:Pol-inf-4}).
\item The constituents of $\bbDelta(\lambda)$ and $\bbNabla(\lambda)$ have the usual upper-triangularity (Lemma~\ref{lem:Pol-inf-6}).
\item $\bbDelta(\lambda)$ and $\bbNabla(\mu)$ have the usual $\Ext$-orthogonality (Lemma~\ref{lem:Pol-inf-3}).
\end{itemize}
These properties imply that $\Pol_{\infty}$ is a lower-finite highest weight category with standard objects $\bbDelta(\lambda)$ and costandard objects $\bbNabla(\lambda)$; see Proposition~\ref{prop:hwc-Ext}. The next lemma completes the proof of Theorem~\ref{thm:Pol-inf}.

\begin{lemma}
$\TT(\lambda)$ is the indecomposable tilting module at $\lambda$.
\end{lemma}

\begin{proof}
Since $T(\lambda)$ has a costandard filtration, it follows immediately that $\TT(\lambda)$ has a costandard filtration. Let $n = \vert \lambda \vert$ and let $\mu$ be a partition of $m$. We have
\begin{displaymath}
\Ext^i_{\Pol_{\infty}}(\TT(\lambda), \bbNabla(\mu))
= \Ext^i_{\BB}(\BB \otimes T(\lambda), \BB \otimes \nabla(\mu))
= \Ext^i_{\Pol_n}(T(\lambda), \wedge^{n-m} \otimes \nabla(\mu)),
\end{displaymath}
where $\wedge^{n-m}=0$ if $n<m$. The first step uses derived saturation of $\BB \otimes \nabla(\mu)$ (Proposition~\ref{prop:Bsat}), and the second adjunction. Since $T(\lambda)$ has a standard filtration and $\wedge^{n-m} \otimes \nabla(\mu)$ has a costandard filtration, this $\Ext$ group vanishes for $i>0$ (Proposition~\ref{prop:hwc}). It follows that $\TT(\lambda)$ has a standard filtration (Proposition~\ref{prop:hwc}), and is thus tilting.

We have
\begin{displaymath}
\End_{\Pol_{\infty}}(\TT(\lambda)) = \End_{\BB}(\BB \otimes T(\lambda)) = \End_{\Pol_n}(T(\lambda)).
\end{displaymath}
The first step uses that $\BB \otimes T(\lambda)$ is saturated (Proposition~\ref{prop:Bsat}), and the second is adjunction; note that any map $T(\lambda) \to \BB \otimes T(\lambda)$ maps into $T(\lambda)$ since $T(\lambda)$ is concentrated in a single degree. Since $T(\lambda)$ is indecomposable, the above ring has no non-trivial idempotents, and so $\TT(\lambda)$ is indecomposable. The costandard filtration constructed on $\TT(\lambda)$ at the beginning of the proof has top graded piece $\bbNabla(\lambda)$, and all other graded pieces have the form $\bbNabla(\mu)$ with $\mu \lhd \lambda$. It follows that $\TT(\lambda)$ is the indecomposable tilting module at $\lambda$.
\end{proof}

\begin{remark}
Let $\DD = \bigoplus_{n \ge 0} \Div^n$ be the divided power algebra in $\Pol_{\ast}$. Suppose $\lambda$ and $\mu$ are partitions, with $n = \vert \lambda \vert$. We have
\begin{align*}
\Hom_{\BB}(\BB \otimes \wedge^{\lambda}, \BB \otimes \wedge^{\mu})
&= \Hom_{\Pol_n}(\wedge^{\lambda}, \wedge^{\mu[n]}) \\
\Hom_{\DD}(\DD \otimes \Div^{\lambda}, \DD \otimes \Div^{\mu})
&= \Hom_{\Pol_n}(\Div^{\lambda}, \Div^{\mu[n]}).
\end{align*}
The two spaces on the right side are isomorphic via Koszul duality on $\Pol_n$ \cite[Corollary~3.8]{Krause2}. Moreover, the first space is identified with $\Hom_{\Pol_{\infty}}(\wedge^{\lambda[\infty]}, \wedge^{\mu[\infty]})$ since $\BB \otimes \wedge^{\mu}$ is saturated (Proposition~\ref{prop:Bsat}). One can show that these isomorphisms yield an equivalence
\begin{displaymath}
\Tilt(\Pol_{\infty}) = \Proj(\Mod_{\DD}),
\end{displaymath}
and so $\Mod_{\DD}$ is the Ringel dual of $\Pol_{\infty}$. The category $\Mod_{\DD}$ was studied in \cite{GanDiv}.
\end{remark}

\begin{remark} \label{rmk:Pol-rep}
Suppose $k$ is infinite and let $\GL$ be the union of the discrete groups $\GL_n(k)$. Let $\VV$ be the usual space, i.e., the vector space with basis $\{e_i\}_{i \ge 1}$, and let $\VV_*$ be the restricted dual to $\VV$, i.e., the span of the dual basis vectors $e_i^*$ in the dual space. The group $\GL$ acts on both $\VV$ and $\VV_*$. A representation of $\GL$ is \defn{algebraic} if it is a subquotient of a direct sum of representations of the form $\VV^{\otimes r} \otimes \VV_*^{\otimes s}$; this category was studied in characteristic~0 in \cite{infrank}. One can show that $\Pol_{\infty}$ is equivalent to the abelian subcategory of the category of algebraic representations generated by the objects $\VV^{\otimes r} \otimes \wedge^r{\VV_*}$ with $r \in \bN$. If $k$ is finite, this approach works provided one treats $\GL$ as an ind-algebraic group.
\end{remark}

\subsection{The Schur functor} \label{ss:schur-inf}

We now establish a limiting version of the Schur functor.

\begin{proposition} \label{prop:Finf}
We have the following:
\begin{enumerate}
\item There is a natural equivalence of categories
\begin{displaymath}
\Tilt(\Pol_{\infty}) \to \Young_{\infty}, \qquad
\wedge^{\lambda[\infty]} \mapsto \MM^{\lambda}.
\end{displaymath}
\item There is a unique (up to isomorphism) exact functor
\begin{displaymath}
\cF_{\infty} \colon \Pol_{\infty} \to \Rep(\fS)
\end{displaymath}
extending the equivalence from (a).
\item The functor $\cF_{\infty}$ is a Serre quotient and admits a right adjoint $\cG_{\infty}$.
\item The functor $\cF_{\infty}$ kills all objects of the form $\Frob_p \otimes M$ with $M$ in $\Pol_{\infty}$.
\end{enumerate}
\end{proposition}

\begin{proof}
Let
\begin{displaymath}
\cF_{\ast} \colon \Pol_{\ast} \to \Rep(\fS_{\ast}), \qquad
\cG_{\ast} \colon \Rep(\fS_{\ast}) \to \Pol_{\ast}
\end{displaymath}
be the product of the functors $\cF_n$ and $\cG_n$. The functor $\cF_{\ast}$ is exact, $\cG_{\ast}$ is its right adjoint, and the counit $\cF_{\ast} \cG_{\ast} \to \id$ is an isomorphism. It is well-known (and easily verified) that $\cF_{\ast}$ is monoidal for the tensor products $\otimes$. In fact, it is even symmetric monoidal if the super symmetry is used on $\Pol_{\ast}$, but that is not needed at the moment.

We have $\cF_{\ast}(\BB) = \AA$ as algebras, and so there is thus an induced functor
\begin{displaymath}
F \colon \Mod_{\BB} \to \Mod_{\AA}.
\end{displaymath}
The functor $F$ maps torsion modules to torsion modules, as, in both cases, torsion modules are simply those modules that are supported in finitely many degrees. It follows that $F$ induces an exact functor on the Serre quotients. We define $\cF_{\infty}$ to be this functor, after identifying the quotient of $\Mod_{\AA} = \Mod_{\FI}$ with $\Rep(\fS)$ via $T$.

(a) Let $\lambda$ be a partition of $n$. Then
\begin{displaymath}
F(\BB \otimes \wedge^{\lambda}) = \cF_*(\BB) \otimes \cF_n(\wedge^{\lambda}) = \AA \otimes M^{\lambda}
\end{displaymath}
is the $\AA$-module $\tilde{\MM}^{\lambda}$ from Example~\ref{ex:M}. This maps to $\MM^{\lambda}$ under $T$, and so $\cF_{\infty}(\wedge^{\lambda[\infty]}) = \MM^{\lambda}$.

Let $\mu$ be a partition of $m$. We have a commutative diagram:
\begin{displaymath}
\xymatrix{
\Hom_{\Pol_{\infty}}(\wedge^{\lambda[\infty]}, \wedge^{\mu[\infty]}) \ar@{=}[r] \ar[d]^{\cF_{\infty}} &
\Hom_{\BB}(\BB \otimes \wedge^{\lambda}, \BB \otimes \wedge^{\mu}) \ar@{=}[r] \ar[d]^{\cF_{\ast}} &
\Hom_{\Pol_n}(\wedge^{\lambda}, \wedge^{n-\vert \mu \vert} \otimes \wedge^{\mu}) \ar[d]^{\cF_n} \\
\Hom_{\fS}(\MM^{\lambda}, \MM^{\mu}) \ar@{=}[r] &
\Hom_{\AA}(\AA \otimes M^{\lambda}, \AA \otimes M^{\mu}) \ar@{=}[r] &\Hom_{\fS_n}(M^{\lambda}, M^{(n-\vert \mu \vert)} \otimes M^{\mu})
}
\end{displaymath}
The tensor product in the bottom right is the one in $\Rep(\fS_{\ast})$. In the top row, the first isomorphism follows from the fact that the module $\BB \otimes \wedge^{\mu}$ is saturated (Proposition~\ref{prop:Bsat}), while the second isomorphism is adjunction. Similarly, in the bottom row, the first isomorphism follows since $\AA \otimes M^{\mu}$ is saturated \cite[\S 2.9]{smod}, and the second is adjunction. The right vertical map is an isomorphism (Proposition~\ref{prop:tilt-young}), and so the left vertical map is as well. This shows that $\cF_{\infty}$ induces a fully faithful functor $\Tilt(\Pol_{\infty}) \to \Young_{\infty}$. Since the image contains $\MM^{\lambda}$ and is closed under direct sums (obvious) and summands (since it is fully faithful), it is essentially surjective.

(b) We have already constructed $\cF_{\infty}$. The fact that it is the unique exact extension of the equivalence from (a) follows from Corollary~\ref{cor:limit-tilt-res}.

(c) Let $\Mod^{\rm all}_{\AA}$ be the category of all $\AA$-modules internal to $\Pol_{\ast}$, and similarly define $\Mod^{\rm all}_{\BB}$. Let
\begin{displaymath}
\tilde{F} \colon \Mod^{\rm all}_{\AA} \to \Mod^{\rm all}_{\BB}
\end{displaymath}
be the functor induced by $\cF_{\ast}$. It is a general fact about adjoints to monoidal functors that $\cG_{\ast}$ induces a functor
\begin{displaymath}
\tilde{G} \colon \Mod^{\rm all}_{\AA} \to \Mod^{\rm all}_{\BB}
\end{displaymath}
that is right adjoint $\tilde{F}$. We claim that $\tilde{G}$ preserves finite generation. This is established in the following steps, in which we identify $\AA$-modules with $\FI$-modules.
\begin{itemize}
\item Recall that $P_d$ is the principal projective $\FI$-module. A simple calculation shows that $\tilde{G}(P_d) = \BB \otimes (\wedge^1)^{\otimes d}$, which is finitely generated.
\item An \defn{induced} $\FI$-module is one of the form $\AA \otimes V$ with $V \in \Rep(\fS_*)$ of finite length. Any such module embeds into a finite sum of principal projectives, and so $\tilde{G}(\AA \otimes V)$ is a submodule of a finitely generated $\BB$-module, and thus finitely generated by the noetherian property of $\BB$ \cite[Theorem~3.2]{Gan}.
\item A \defn{semi-induced} $\FI$-module is one that admits a finite filtration with induced pieces. It follows from the previous step and the noetherian property for $\BB$ that $\tilde{G}$ takes semi-induced modules to finitely generated modules.
\item Let $M$ be an arbitrary finitely generated $\FI$-module, and let $T$ be the torsion submodule of $M$. By \cite[Corollary~2.5]{smod}, the is an $\FI$-module injection $M/T \to I$ where $I$ is semi-induced. Thus $\tilde{G}(M/T)$ is finitely generated. Since $T$ has finite length, so does $\tilde{G}(T)$, and so it is finitely generated. It thus follows from the noetherian property that $\tilde{G}$ is finitely generated.
\end{itemize}
We thus see that $\tilde{G}$ restricts to a functor
\begin{displaymath}
G \colon \Mod_{\AA} \to \Mod_{\BB}.
\end{displaymath}
It follows from general category theory that $G$ is right adjoint to $F$.

Now, a morphism in $\Mod_{\AA}$ or $\Mod_{\BB}$ is an isomorphism in the Serre quotient by torsion modules if and only if it is an isomorphism in sufficiently large degrees. Since $G$ is defined degree-wise, it preserves such morphisms. Thus $G$ induces a functor $\cG_{\infty}$. It follows from general category theory that $\cG_{\infty}$ is right adjoint to $\cF_{\infty}$, and that the counit is an isomorphism. Thus $\cF_{\infty}$ is a Serre quotient.

(d) Let $M$ be an object of $\Pol_{\infty}$, and let $\tilde{M}$ be a finitely generated $\BB$-module representing it. Then $\cF_{\infty}(\Frob_p \otimes \tilde{M})$ is represented by the $\AA$-module $F(\Frob_p \otimes \tilde{M})$. The degree $n$ component of this module is $\cF_n(\Frob_p \otimes \tilde{M}_{n-p})$, which vanishes (Proposition~\ref{prop:kerFn}). The result follows.
\end{proof}

\begin{remark}
From the perspective of Remark~\ref{rmk:Pol-rep}, the Schur functor $\cF_{\infty}$ simply takes the zero weight space.
\end{remark}

\section{Interpolation categories} \label{s:interp}

In this section, we introduce the interpolation categories $\uRep(\fS_t)$ and $\uPol_t$ as well as the interpolated Schur functor $\cF_t$. For the remainder of the paper, we fix $t \in \bZ_p$. In this section, we also fix a non-principal ultrafilter $\fF$ on $\bN$ for which $n \to t$ in $\bZ_p$; this means that for each $r$, the set of $n$ for which $n \equiv t \pmod{p^r}$ belongs to $\fF$. All ultraproducts are taken with respect to $\fF$.

\subsection{The symmetric group} \label{ss:St}

We begin by interpolating the representation categories of symmetric groups. The most elementary approach is via patching. For $r \in \bN$, we define $\uRep(\fS_t)^{\le r}$ to be the common value of $\Rep(\fS_n)^{\le r}$ as $n \to t$ in the $p$-adic topology. To be a little more precise, by Theorem~\ref{thm:serreperiodicity} there exists $N$ and $s$ such that $\Rep(\fS_n)^{\le r}$ is canonically equivalent to $\Rep(\fS_m)^{\le r}$ whenever $n \equiv m \pmod{p^s}$ and $n,m >N$. We take $\uRep(\fS_t)^{\le r}$ to be the common value of $\Rep(\fS_n)^{\le r}$ where $n>N$ and $n \equiv t \pmod{p^s}$. More canonically, one can define $\uRep(\fS_t)^{\le r}$ as the 2-colimit of the categories at finite level, using the equivalences as transition maps. We then define $\uRep(\fS_t)$ to be the union (or 2-colimit) of the categories $\uRep(\fS_t)^{\le r}$ over $r \in \bN$.

For a partition $\lambda$, we let $\bM^{\lambda}$ be the common value of $M^{\lambda[n]}$ for $n$ sufficiently close to $t$, regarded as an object of $\uRep(\fS_t)$. We similarly define $\bS^{\lambda}$ and $\bD^{\lambda}$, and put $\bV = \bM^{(1)}$. These objects are well-defined since they are respected by the periodicity equivalences. It follows essentially by definition that $\bD^{\lambda}$ is absolutely simple when $\lambda$ is $p$-regular, and any simple of $\uRep(\fS_t)$ is isomorphic to some $\bD^{\lambda}$. We let $\uPerm_t$ be the full subcategory of $\uRep(\fS_t)$ spanned by the $\bM^{\lambda}$, and we let $\uYoung_t$ be the Karoubi envelope of $\uPerm_t$. These categories can also be constructed using the oligomorphic framework; see \S \ref{ss:young-oligo}.

We now explain how the category $\uRep(\fS_t)$ can be obtained by an ultraproduct construction. Let $\uREP(\fS_{\fF})$ be the ultraproduct of the categories $\Rep(\fS_n)$ with respect to $\fF$, and let $\tilde{\bV}$ be the object $(V_n)_{n \ge 0}$.

\begin{proposition} \label{prop:St-ultra}
Suppose $k$ is a finite field. We have the following:
\begin{enumerate}
\item There is a natural fully faithful exact $k$-linear functor
\begin{displaymath}
\Phi \colon \uRep(\fS_t) \to \uREP(\fS_\fF).
\end{displaymath}
\item The essential image of $\Phi$ is the abelian subcategory generated by tensor powers of $\tilde{\bV}$.
\item An object $(M_n)_{n \in \bN}$ belongs to the essential image of $\Phi$ if and only if there exists a set $S$ in $\fF$, and $r, \ell \in \bN$ such that $M_n$ belongs to $\uRep(\fS_n)^{\le r}$ and has length $\le \ell$ for all $n \in S$.
\end{enumerate}
\end{proposition}

\begin{proof}
(a) Fix $r \ge 0$. Let $N$ and $s$ be as in Theorem~\ref{thm:serreperiodicity}, and let $S$ be the set of integers $>N$ that are equivalent to $t$ modulo $p^s$. Thus $\Rep(\fS_n)^{\le r}$ and $\Rep(\fS_m)^{\le r}$ are canonically equivalent when $n,m \in S$. We define $\Phi$ on $\uRep(\fS_t)^{\le r}$ as follows. An object $M$ in this category is by definition an object $M_{n_0}$ in $\Rep(\fS_{n_0})^{\le r}$ for some chosen $n_0 \in S$. For $n \in S$, let $M_n$ be the corresponding object. For $n \notin S$, let $M_n = 0$. We define $\Phi(M)$ to be the sequence $(M_n)_{n \in \bN}$. One easily sees that this definition is compatible with increasing $r$, and defines a fully faithful exact functor, as required.

(b) Let $M$ be a finite direct sum of tensor powers of $\tilde{\bV}$, and let $r$ be the maxium tensor power appearing. Let $Y \subset X$ be subobjects of $M$, and let $N=X/Y$. Let $S$ be as above. For $n \in S$, the objects $M_{n_0}$ and $M_n$ coincide under the periodicity equivalence, and so the equivalence induces a bijection $\Sub(M_{n_0}) \to \Sub(M_n)$, where $\Sub(-)$ denotes the set of subobjects. Via this bijection, we can identify each of $X_n$ and $Y_n$ with an element of $\Sub(M_{n_0})$ (for $n \notin S$, make the identification at random). We thus have a partition of $\bN$ into finitely many subsets such that $X_n$ and $Y_n$ are constant on the pieces. One piece $S'$ belongs to $\fF$, and so $S \cap S'$ belongs to $\fF$ as well. Pick $n \in S \cap S'$, and regard $N_n$ as an object of $\uRep(\fS_t)^{\le r}$. Clearly, $N$ is isomorphic to $\Phi(N_n)$, as required.

(c) Suppose $M$ belongs to the essential image of $\Phi$. By (b), $M$ is a subquotient of an object $N$ that is a finite direct sum of tensor powers of $\bV$. We know that there exist $r$ and $\ell$ such that $N_n$ belongs to $\Rep(\fS_n)^{\le r}$ and has length $\le \ell$ for all $n$ (see the proof of Proposition~\ref{prop:Sinf-fin-len}). Since $M$ is a subquotient of $N$, there exists $S \in \fF$ such that $M_n$ is a subquotient of $N_n$ for all $n \in S$. Thus $M$ satisfies the stated condition.

Suppose now that $M$ satisfies the condition with $S$, $r$, and $\ell$. Let $c$ be the constant from Corollary~\ref{cor:Sn-uniform} with respect to $r$. That proposition shows that for $n \in S$ the representation $M_n$ is a subquotient of $(V_n^{\otimes 2r})^{\oplus c\ell}$. It follows that $M$ is a subquotient of $(\bV^{\otimes 2r})^{\oplus c\ell}$, and thus belongs to the essential image by (b).
\end{proof}

The proposition shows that when $k$ is finite, $\uRep(\fS_t)$ is identified with the full subcategory of $\uREP(\fS_{\fF})$ generated by $\tilde{\bV}$ under tensor product, direct sums, and subquotients; it can also be identified with the full subcategory of objects satisfying condition (c). When $k$ is infinite, one can obtain $\uRep(\fS_t)$ by taking the ultraproduct category over $\bF_p$ and then extending scalars to $k$ (see \cite{Stadler}).

\begin{remark} \label{rmk:ultra-field}
The category $\uREP(\fS_{\fF})$ is $k^*$-linear, where $k^*$ is the ultrapower of $k$. When $k$ is infinite, $k^*$ is bigger than $k$. Thus we cannot obtain a $k$-linear category by taking a full subcategory of this category. This is why we must take the ultraproduct category over the prime field and extend scalars.
\end{remark}

So far, we have only discussed $\uRep(\fS_t)$ as an abelian category. We now discuss the tensor structure on it. One can define this from the patching perspective, but this requires verifying some compatibilities of the periodicity equivalences with tensor products. It is easier to use the ultraproduct approach. Suppose $k$ is finite. Then $\uREP(\fS_{\fF})$ is a rigid abelian tensor category. It is clear that $\uRep(\fS_t)$ is identified with a rigid tensor subcategory of it, and this gives $\uRep(\fS_t)$ a tensor structure; clearly, it is pre-Tannakian. When $k$ is infinite, the same holds by extending scalars. We note that $\uPerm_t$ and $\uYoung_t$ are rigid tensor subcategories of $\uRep(\fS_t)$.

The following proposition is the characteristic $p$ analog of the main theorem of \cite{BEAH}.

\begin{proposition} \label{prop:Sinf-to-St}
There is a unique (up to isomorphism) exact tensor functor
\begin{displaymath}
\pi \colon \Rep(\fS) \to \uRep(\fS_t), \qquad \MM^{\lambda} \mapsto \bM^{\lambda}.
\end{displaymath}
\end{proposition}

\begin{proof}
Uniqueness follows from Proposition~\ref{prop:Sinf-Young-ff}. It suffices to prove existence when $k$ is finite, as the general case then follows by extending scalars; thus suppose $k$ is finite. We have a natural functor
\begin{displaymath}
\Pi \colon \Mod_{\FI} \to \uREP(\fS_{\fF}), \qquad M \mapsto (M_n)_{n \ge 0}.
\end{displaymath}
Precisely, this functor takes an $\FI$-module to the sequence $(M_n)_{n \ge 0}$, regarded as an object of $\uREP(\fS_{\fF})$. This functor is clearly exact and symmetric monoidal with respect to the tensor product $\odot$ on $\Mod_{\FI}$.

Recall that $\tilde{\MM}^{\lambda}$ is the $\FI$-module that is $M^{\lambda[n]}$ in degree $n$ (Example~\ref{ex:M}). Clearly, $\Pi(\tilde{\MM}^{\lambda}) = \bM^{\lambda}$. In particular, we find that $\Pi(P_n) = \bM^{(1^n)}$, where $P_n = \tilde{\MM}^{(1^n)}$ is the $n$th principal projective. Suppose that $M$ is a finitely generated $\FI$-module. Since $M$ is a quotient of a finite sum of principal projectives, it follows that $\Pi(M)$ belongs to $\uRep(\fS_t)$. If $M$ is also torsion then $M_n=0$ for all but finitely many $n$, and so $\Pi(M)=0$. It follows from the mapping property for Serre quotients that $\Pi$ induces an exact tensor functor $\Rep(\fS) \to \uRep(\fS_t)$. Since $\tilde{\MM}^{\lambda}$ maps to $\MM^{\lambda}$ in $\Rep(\fS)$, this functor maps $\MM^{\lambda}$ to $\bM^{\lambda}$, as required.
\end{proof}

\begin{remark}
The restriction of $\pi$ to $\Perm_{\infty}$ is induced from the standard inclusion
\begin{displaymath}
\Perm(\fS) \subset \uPerm(\fS, \mu_t),
\end{displaymath}
which exists quite generally; see Proposition~\ref{prop:Perm-subcat}.
\end{remark}

\begin{remark}
Deligne suggested defining $\uRep(\fS_t)$ as the tensor subcategory of $\uREP(\fS_{\fF})$ generated by $\tilde{\bV}$. A basic problem with this approach is showing that the resulting category depends only on $t$, and not on $\fF$ in some subtle way. Proposition~\ref{prop:St-ultra} proves this at the abelian level; this is essentially the same as the proof from \cite{Harman1}.

There is also the issue of showing that the tensor structure depends only on $t$. One can prove this by showing that the periodicity equivalences are compatible with tensor structures, thereby allowing one to construct the tensor product by patching; this is the approach taken in \cite[Proposition~2.12]{Harman1}. Alternatively, Corollary~\ref{prop:res-Yt} below (whose proof does not rely on the tensor product) shows that $\uPerm_t$ is a dominant subcategory of $\uRep(\fS_t)$. Proposition~\ref{prop:multi-dom} thus implies that the tensor product on $\uRep(\fS_t)$ is uniquely determined by its restriction to $\uPerm_t$. The oligomorphic approach to $\uPerm_t$ in \S \ref{ss:young-oligo} shows that its tensor structure only depends on $t$.
\end{remark}

\subsection{Polynomial functors} \label{ss:Polt}

We now define an interpolation of the category of polynomial functors. The most direct approach is by patching. Define $\uPol_t^{\le r}$ to be the category $\Pol^{\le r}_n$ where $n$ is sufficiently large and sufficiently close to $t$ in the $p$-adic topology, as in \S \ref{ss:St}. By Corollary~\ref{cor:pol-period}, this category is well-defined up to canonical equivalence. We then define $\uPol_t$ to be the union (or 2-colimit) of these categories for $r \in \bN$.

The category $\uPol_t$ can also be constructed using ultraproducts. We simply sketch the construction. Suppose $k$ is finite. Let $\uPOL_{\fF}$ be the ultraproduct of the categories $\Pol_n$. This contains the interpolated tilting objects $(T^{\lambda(n)})_{n \ge 0}$ for all $\lambda$. The category $\uPol_t$ is the abelian subcategory generated by these objects. One also has a characterization of $\uPol_t$ as a subcategory of $\uPOL_{\fF}$ analogous to Proposition~\ref{prop:St-ultra}(c). When $k$ is infinite, one obtains $\uPol_t$ by extending scalars from the finite field case.

We define several objects of $\uPol_t$. Let $\lambda$ be a partition of $r$. We let $\bDelta({\lambda})$ be the object of $\uPol_t^{\le r}$ corresponding to the common object $\Delta({\lambda(n)})$ in $\Pol^{\le r}_n$, for $n$ sufficiently large and close to $t$. We similarly define $\bL(\lambda)$, $\bnabla(\lambda)$, and $\bT(\lambda)$. We also let $\wedge^{\lambda[t]}$ be the object corresponding to $\wedge^{\lambda[n]}$. Since $\Pol_n^{\le r}$ is a highest weight category with poset $(\Lambda_{\le r}, \unlhd)$, for $n$ large, it follows that the same is true for $\uPol_t^{\le r}$. We thus see that $\uPol_t$ is a lower-finite highest weight category with poset $(\Lambda, \unlhd)$, in the sense of \cite{BS}. To be completely clear, the $\bL(\lambda)$ are the simple objects of $\uPol_t$, the $\bDelta(\lambda)$ are the standards, and the $\bT(\lambda)$ are the indecomposable tilting. The object $\wedge^{\lambda[t]}$ is tilting for all $\lambda$, but typically not indecomposable.

We let $\Tilt(\uPol_t)$ denote the category of tilting objects in $\uPol_t$. Explicitly, this is the full subcategory spanned by finite direct sums of the objects $\bT(\lambda)$. It follows immediately from the patching construction and Proposition~\ref{prop:tilt-young} that we have an equivalence
\begin{displaymath}
\Tilt(\uPol_t) \to \uYoung_t, \qquad \bT(\lambda^{\dag}) \mapsto \bY^{\lambda}
\end{displaymath}
We also have:

\begin{proposition} \label{prop:Polt-ff-tilt}
The tilting category $\Tilt(\uPol_t)$ is a dominant subcategory of $\uPol_t$ in the sense of \S \ref{ss:Schur-level}: for any $k$-linear abelian category $\cT$, the restriction functor
\begin{displaymath}
\Fun_{\rm ex}(\uPol_t, \cT) \to \Fun(\Tilt(\uPol_t), \cT)
\end{displaymath}
is fully faithful.
\end{proposition}

\begin{proof}
This follows from Corollary~\ref{cor:tilt-dom}.
\end{proof}

The next proposition is the polynomial functor analog of \cite{BEAH}.

\begin{proposition} \label{prop:Polinf-to-Polt}
There is a unique (up to isomorphism) exact functor
\begin{displaymath}
\sigma \colon \Pol_{\infty} \to \uPol_t
\end{displaymath}
satisfying $\wedge^{\lambda[\infty]} \mapsto \wedge^{\lambda[t]}$ and $\bbDelta(\lambda) \mapsto \bDelta(\lambda)$. Moreover $\sigma(\bbNabla(\lambda))$ admits a costandard filtration with graded pieces $\bnabla(\mu)$, where $\mu$ varies over partitions with $\mu \subset \lambda$ and $\lambda/\mu$ a vertical strip.
\end{proposition}

\begin{proof}
Uniqueness comes from Corollary~\ref{cor:limit-tilt-res}. Existence can be established using an argument similar to that in the proof of Proposition~\ref{prop:Sinf-to-St}. Suppose $\vert \lambda \vert = r$. Then $(\BB \otimes \nabla(\lambda))_n = \wedge^{n-r} \otimes \nabla(\lambda)$. Thus, working from the ultraproduct point of view, we see that $\sigma(\bbNabla(\lambda))$ is represented by the sequence $(\wedge^{n-r} \otimes \nabla(\lambda))_{n \ge 0}$. For $n \gg 0$, the Pieri rule shows that $\wedge^{n-r} \otimes \nabla(\lambda)$ admits a costandard filtration with graded piece $\nabla(\mu(n))$ as in the statement of the proposition. The result thus follows.
\end{proof}

\begin{remark}
The proposition implies that $\sigma$ maps tilting modules to tilting modules. One can show that $\sigma(\TT(\lambda))$ contains $\bT(\lambda)$ as a summand with multiplicity one, and all other summands have the form $\bT(\mu)$ with $\vert \mu \vert < \vert \lambda \vert$. The multiplicities depend on $t$, in general. For example,
\begin{displaymath}
\sigma(\TT(1)) = \begin{cases}
\bT(1) \oplus \bT(0) & \text{if $p \nmid t$} \\
\bT(1) & \text{if $p \mid t$.} \end{cases}
\end{displaymath}
\end{remark}

\subsection{The Schur functor} \label{ss:interp-schur}

The next proposition interpolates the Schur functor.

\begin{proposition} \label{prop:Ft}
There is a unique (up to isomorphism) exact functor
\begin{displaymath}
\cF_t \colon \uPol_t \to \uRep(\fS_t)
\end{displaymath}
extending the equivalence $\Tilt(\uPol_t) \to \uYoung_t$. The functor $\cF_t$ is a Serre quotient and admits a right adjoint $\cG_t$. 
\end{proposition}

\begin{proof}
We assume $k$ is finite for the majority of the proof; we comment on the general case at the end. The ultraproduct of the Schur functors $\cF_n$ defines an exact functor $\tilde{\cF}_t \colon \uPOL_{\fF} \to \uREP(\fS_{\fF})$. Since $\cF_n(\wedge^{\lambda}) = M^{\lambda}$, it follows that $\tilde{\cF}_t(\wedge^{\lambda[t]}) = \bM^{\lambda}$. Since every object of $\uPol_t$ is a subquotient of a finite sum of objects $\wedge^{\lambda[t]}$, it follows that $\tilde{\cF}_t$ maps $\uPol_t$ into $\uRep(\fS_t)$. Hence $\tilde{\cF}_t$ induces an exact functor $\cF_t$. Uniqueness follows from Proposition~\ref{prop:Polt-ff-tilt}.

The ultraproduct of the inverse Schur functors $\cG_n$ defines a functor $\tilde{\cG}_t \colon \uREP(\fS_{\fF}) \to \uPOL_{\fF}$. One easily sees that $\tilde{\cG}_t$ is right adjoint to $\tilde{\cF}_t$, and that the counit $\tilde{\cF}_t \tilde{\cG}_t \to \id$ is an isomorphism. Now, if $M$ is in $\uRep(\fS_t)$ then Proposition~\ref{prop:St-ultra}(c) bounds the lengths and levels of $M_n$ for some set in the ultrafilter. Proposition~\ref{prop:Gbound} then bounds the length and levels of $\cG_n(M_n)$. It then follows (from the $\Pol$ version of Proposition~\ref{prop:St-ultra}(c)) that $\tilde{\cG}_t(M)$ belongs to $\uPol_t$. Thus $\tilde{\cG}_t$ induces a functor $\cG_t \colon \uRep(\fS_t) \to \uPol_t$. It follows formally that $\cG_t$ is right adjoint to $\cF_t$, and that the counit $\cF_t \cG_t \to \id$ is an isomorphism. Thus $\cF_t$ is a Serre quotient.

When $k$ is infinite, the existence of $\cF_t$ and $\cG_t$ and their basic properties follows from extension of scalars. Uniqueness of $\cF_t$ follows from Proposition~\ref{prop:Polt-ff-tilt}.
\end{proof}

Since $\cF_t$ and $\cG_t$ are constructed simply as the ultraproducts of their finite level counterparts, the analogs of the formulas in \S \ref{ss:schur-fin} apply to them (excluding the formula involving $P(\lambda)$). In particular,
\begin{displaymath}
\cF_t(\bL(\lambda^{\dag})) = \begin{cases}
\bD^{\lambda} & \text{if $\lambda$ is $p$-regular} \\
0 & \text{if $\lambda$ is $p$-singular,}
\end{cases}
\end{displaymath}
which shows that the kernel of $\cF_t$ is the Serre subcategory of $\uPol_t$ generated by the simples $\bL(\lambda^{\dag})$ where $\lambda$ is $p$-singular.

The Schur functors $\cF_t$ and $\cF_{\infty}$ are compatible in the following sense:

\begin{proposition} \label{prop:F-compatible}
The square
\begin{displaymath}
\xymatrix{
\Pol_{\infty} \ar[d]_{\sigma} \ar[r]^-{\cF_{\infty}} & \Rep(\fS) \ar[d]^{\pi} \\
\uPol_t \ar[r]^-{\cF_t} & \uRep(\fS_t) }
\end{displaymath}
commutes up to canonical isomorphism.
\end{proposition}

\begin{proof}
The functors $\pi \circ \cF_{\infty}$ and $\cF_r \circ \sigma$ are clearly canonically isomorphic when restricted to $\Tilt(\Pol_{\infty})$, and thus canonically isomorphic by Corollary~\ref{cor:limit-tilt-res}.
\end{proof}

We next discuss the interpolation of Kuhn duality:

\begin{proposition}
There is a unique (up to isomorphism) exact functor $(-)^{\vee} \colon \uPol_t^{\op} \to \uPol_t$ that preserves $\Tilt(\uPol_t)$ and satisfies $\cF_t(X^{\vee}) = \cF_t(X)^*$ naturally in $X \in \uPol_t$. It is called \defn{Kuhn duality}.
\end{proposition}

\begin{proof}
We first explain uniqueness. Since $\cF_t \colon \Tilt(\uPol_t) \to \uYoung_t$ is an equivalence, we see that the restriction of $(-)^{\vee}$ to $\Tilt(\uPol_t)$ is the unique endofunctor corresponding to monoidal duality on $\uYoung_t$. Since $(-)^{\vee}$ is exact, it is determined (up to canonical isomorphism) by its restriction to $\Tilt(\uPol_t)$ (Proposition~\ref{prop:Polt-ff-tilt}). This establishes uniqueness.

We now prove existence. It suffices to treat the case where $k$ is finite, as the general case then follows by extension of scalars. Thus assume $k$ is finite. Recall Kuhn duality $(-)^{\vee}$ on $\Pol_n$ (see \S \ref{ss:poly}). This preserves indecomposable tilting objects (up to isomorphism), and thus induces an exact endofunctor of $\uPol_t$, as one easily sees using the ultraproduct description.  A direct calculation with the definition of $\cF_n$ shows that we have a natural isomorphism $\cF_n(M^{\vee}) = \cF_n(M)^*$ for $M \in \Pol_n$. The ultraproduct description of $\cF_t$ thus gives a corresponding isomorphism $\cF_t(M^{\vee}) = \cF_t(M)^*$ for $M \in \uPol_t$, as required.
\end{proof}

\begin{remark}
If one wants to be pedantic, one should define Kuhn duality as a pair $((-)^{\vee}, i)$, where $(-)^{\vee}$ is an exact contravariant functor on $\uPol_t$ preserving the tilting category, and $i \colon \cF_t((-)^{\vee}) \to \cF_t(-)^*$ is an isomorphism of functors $\uPol_t^{\op} \to \uRep(\fS_t)$. The proposition (or rather its proof) shows that such a pair exists, and any two pairs are uniquely isomorphic (in the natural sense).
\end{remark}

\begin{remark} \label{rmk:St-const}
From Proposition~\ref{prop:Ft} and the above discussion, we see that $\uRep(\fS_t)$ is equivalent to the Serre quotient of $\uPol_t$ by the Serre subcategory generated by the simples $\bL(\lambda^{\dag})$ where $\lambda$ is $p$-singular. This allows us to construct the abelian category $\uRep(\fS_t)$ directly from $\uPol_t$.
\end{remark}

\subsection{Consequences for the symmetric group}

The existence of the Schur functor and its basic properties have some useful consequences purely on the symmetric group side.

\begin{proposition} \label{prop:res-Yt}
The Young category $\uYoung_t$ is a dominant subcategory of $\uRep(\fS_t)$ in the sense of \S \ref{ss:Schur-level}: for any $k$-linear abelian category $\cT$, the restriction functor
\begin{displaymath}
\Fun_{\rm ex}(\uRep(\fS_t), \cT) \to \Fun(\uYoung_t, \cT)
\end{displaymath}
is fully faithful.
\end{proposition}

\begin{proof}
Consider the following commutative diagram
\begin{displaymath}
\xymatrix{
\Fun_{\rm ex}(\uRep(\fS_t), \cT) \ar[r] \ar[d] & \Fun(\uYoung_t, \cT) \ar[d] \\
\Fun_{\rm ex}(\uPol_t, \cT) \ar[r] & \Fun(\Tilt(\uPol_t), \cT) }
\end{displaymath}
The left functor is fully faithful since $\cF_t$ is a Serre quotient, the bottom functor is fully faithful by Proposition~\ref{prop:Polt-ff-tilt}, and the right functor is an equivalence. The result thus follows.
\end{proof}

As we observed in \S \ref{ss:Sinf} dominance has consequences for tensor functors:

\begin{corollary} \label{cor:res-Yt}
Let $\cT$ be an abelian tensor category with exact tensor product. Then
\begin{displaymath}
\xymatrix{
\Fun^{\otimes}_{\rm ex}(\uRep(\fS_t), \cT) \ar[r] \ar[d] & \Fun^{\otimes}(\uYoung_t, \cT) \ar[d] \\
\Fun_{\rm ex}(\uRep(\fS_t), \cT) \ar[r] & \Fun(\uYoung_t, \cT) }
\end{displaymath}
is a 2-cartesian square. In particular, the restriction functor
\begin{displaymath}
\Fun^{\otimes}_{\rm ex}(\uRep(\fS_t), \cT) \to \Fun^{\otimes}(\uYoung_t, \cT)
\end{displaymath}
is fully faithful.
\end{corollary}

\begin{proof}
This follows from general categorical considerations; see \S \ref{ss:res}.
\end{proof}

We will not need to use the following proposition, but it strikes us as an important property of $\uRep(\fS_t)$, and we therefore record it here.

\begin{proposition}
The natural functor
\begin{displaymath}
\rK^b(\uYoung_t) \to \rD^b(\uRep(\fS_t))
\end{displaymath}
is essentially surjective, that is, every object of $\rD^b(\uRep(\fS_t))$ is isomorphic to a bounded complex of Young modules.
\end{proposition}

\begin{proof}
Consider the commutative diagram
\begin{displaymath}
\xymatrix{
\rK^b(\Tilt(\uPol_t)) \ar[r] \ar[d]_{\cF_t} & \rD^b(\uPol_t) \ar[d]^{\cF_t} \\
\rK^b(\uYoung_t) \ar[r] & \rD^b(\uRep(\fS_t)). }
\end{displaymath}
The top arrow is an equivalence and the right arrow is essentially surjective. The result thus follows.
\end{proof}

\subsection{The oligomorphic approach} \label{ss:young-oligo}

The category $\uYoung_t$ can be constructed by patching or by using ultraproducts. We now give a third construction using the oligomorphic theory of \cite{repst}. This approach will be used when we study the universal property of $\uYoung_t$. See \S \ref{s:oligo} for general background on the oligomorphic theory.

Recall from \S \ref{ss:Sinf} that $\fS$ is the infinite symmetric group, and $\fS(n)$ is the subgroup consisting of permutations that fix each of $1, \ldots, n$. Note that $\fS_n \times \fS(n)$ is a subgroup of $\fS$. By definition, a subgroup of $\fS$ is open if it contains some $\fS(n)$. It is known \cite[Proposition~14.1]{repst} that every open subgroup of $\fS$ is conjugate to one of the form $H \times \fS(n)$ where $H$ is a subgroup of $\fS_n$. We define $\sY$ to be the collection of subgroups conjugate to one of the form $\fS_{\lambda} \times \fS(n)$ where $\lambda$ is a partition of $n$. One readily checks that $\sY$ is a stabilizer class.

Recall that $\Omega = \{1, 2, \ldots\}$ is the set on which $\fS$ acts. Let $\Omega^{[n]}$ be the subset of $\Omega^n$ consisting of tuples with distinct coordinates, and let $\Omega^{(n)}$ be the set of $n$-element subsets of $\Omega$. For a partition (or composition) $\lambda$ of $n$, let $\Omega^{(\lambda)}$ be the quotient $\Omega^{[n]}/\fS_{\lambda}$. Concretely, if $\lambda=(\lambda_1, \ldots, \lambda_r)$ then an element of $\Omega^{(\lambda)}$ is a tuple $(A_1, \ldots, A_r)$ where $A_i$ is a subset of $\Omega$ of size $\lambda_i$, and the $A_i$'s are disjoint. Note that $\Omega^{(\lambda)}$ indexes the basis of the permutation representation $\MM^{\lambda}$. From the classification of open subgroups, it follows that every transitive $\fS$-set is isomorphic to one of the form $\Omega^{[n]}/H$, where $H$ is a subgroup of $\fS_n$; note that $\Omega^{(n)} = \Omega^{[n]}/H$ when $H = \fS_n$. Essentially by definition, the transitive $\sY$-smooth $\fS$-sets are the $\Omega^{(\lambda)}$.

By \cite[\S 14.7]{repst}, the group $\fS$ admits a unique $k$-valued measure $\mu_t$ satisfying
\begin{displaymath}
\mu_t(\Omega^{(n)}) = \binom{t}{n} \pmod{p}.
\end{displaymath}
We therefore have the oligomorphic tensor category $\uPerm(\fS, \mu_t)$. Its objects are denoted $[X]$, where $X$ is an $\fS$-set. We also have the subcategory $\uPerm(\fS, \sY, \mu_t)$ whose objects are indexed by the $\sY$-smooth $\fS$-sets. Both of these are rigid tensor categories. The following is the relevant result:

\begin{proposition} \label{prop:perm-oligo}
The tensor category $\uPerm_t$ is equivalent to $\uPerm(\fS, \sY, \mu_t)$.
\end{proposition}

\begin{proof}
By definition, every object of $\uPerm(\fS, \sY, \mu_t)$ is a direct sum of objects of the form $[\Omega^{(\lambda)}]$. The space of morphisms $[\Omega^{(\lambda)}] \to [\Omega^{(\mu)}]$ admits a canonical basis indexed by the $\fS$-orbits on $\Omega^{(\lambda)} \times \Omega^{(\mu)}$. The space of morphisms $\bM^{\lambda} \to \bM^{\mu}$ in $\uPerm_t$ also admits an explicit basis, namely, the Carter--Lusztig basis. The equivalence takes $\bM^{\lambda}$ to $[\Omega^{(\lambda)}]$ on objects, and identifies the natural bases of morphism spaces on either side. It is a straightforward calculation to show that this is well-defined. See \cite[\S 2.1]{Harman1} for some relevant details.
\end{proof}

\section{The pushout theorem} \label{s:pushout}

One of the main results of this paper, Theorem~\ref{mainthm}, is a universal property for $\uRep(\fS_t)$, i.e., a description of tensor functors out of $\uRep(\fS_t)$. In this section, we describe $\uRep(\fS_t)$ as a pushout. This gives a description of functors out of $\uRep(\fS_t)$ in terms of the other categories in the square, and is one of the main components in the proof of Theorem~\ref{mainthm}.

\subsection{An abelian pushout}

We begin by describing the abelian category $\uRep(\fS_t)$ as a pushout. This result ignores the tensor structure.

\begin{proposition} \label{prop:pushout0}
The square
\begin{displaymath}
\xymatrix{
\Pol_{\infty} \ar[d]_{\sigma} \ar[r]^-{\cF_{\infty}} & \Rep(\fS) \ar[d]^{\pi} \\
\uPol_t \ar[r]^-{\cF_t} & \uRep(\fS_t) }
\end{displaymath}
is a push-out in the 2-category of $k$-linear abelian categories and exact functors.
\end{proposition}

Let us unravel what the above proposition means. Quite literally, it means that for any $k$-linear abelian category $\cT$, the square
\begin{displaymath}
\xymatrix{
\Fun_{\rm ex}(\uRep(\fS_t), \cT) \ar[r] \ar[d] & \Fun_{\rm ex}(\Rep(\fS), \cT) \ar[d] \\
\Fun_{\rm ex}(\uPol_t, \cT) \ar[r] & \Fun_{\rm ex}(\Pol_{\infty}, \cT) }
\end{displaymath}
is 2-cartesian. At the level of isomorphism classes, this means that giving an exact functor $F \colon \uRep(\fS_t) \to \cT$ is equivalent to giving a triple $(G, H, \alpha)$, where $G \colon \Rep(\fS) \to \cT$ and $H \colon \uPol_t \to \cT$ are exact functors, and $\alpha \colon G \circ \cF_{\infty} \to H \circ \sigma$ is an isomorphism.

Since $\cF_{\infty}$ and $\cF_t$ are Serre quotients (Propositions~\ref{prop:Finf} and~\ref{prop:Ft}), Proposition~\ref{prop:pushout0} follows formally from the following lemma. See Proposition~\ref{prop:2pushout} for the general statement and its proof.

\begin{lemma}
The kernel of $\cF_t$ is the Serre subcategory of $\uPol_t$ generated by the objects $\sigma(X)$ where $X$ belongs to the kernel of $\cF_{\infty}$.
\end{lemma}

\begin{proof}
Suppose $X$ belongs to the kernel of $\cF_{\infty}$. We have
\begin{displaymath}
\cF_t(\sigma(X)) = \pi(\cF_{\infty}(X)) = 0
\end{displaymath}
where in the first step we used Proposition~\ref{prop:F-compatible}. Thus $\sigma(X)$ belongs to the kernel of $\cF_t$.

Recall that the kernel of $\cF_t$ is generated by the simple objects $\bL(\lambda^{\dag})$ where $\lambda$ is a $p$-singular partition. Thus fix a $p$-singular partition $\lambda$. To complete the proof, we show that $\bL(\lambda^{\dag})$ is a constituent of $\sigma(\Frob_p \otimes \bbDelta(\mu))$ for some $\mu$; note that $\Frob_p \otimes \bbDelta(\mu)$ belongs to the kernel of $\cF_{\infty}$ by Proposition~\ref{prop:Finf}(d). It suffices to prove this for finite $k$, as the general case then follows by extension of scalars. We thus assume $k$ is finite in what follows.

For $n \gg 0$, the partition $\lambda[n]$ is $p$-singular, and so $L(\lambda[n]^{\dag})  = L(\lambda^{\dag}(n))$ belongs to the kernel of $\cF_n$. By Proposition~\ref{prop:kerFn}, $L(\lambda^{\dag}(n))$ is a constituent of $\Frob_p \otimes G_n$ for some $G_n \in \Pol_{n-p}^{\le r}$, where $r = \vert \lambda \vert$. It follows that $L(\lambda^{\dag}(n))$ is a constituent of $\Frob_p \otimes G'_n$ for some simple constituent $G'_n$ of $G_n$. We have $G'_n = L(\mu_n(n-p))$ for some partition $\mu_n$ of size at most $r$. Since $G'_n$ is a quotient of $\Delta(\mu_n(n-p))$, we see that $L(\lambda^{\dag}(n))$ is a constituent of $\Frob_p \otimes \Delta(\mu_n(n-p))$.

There are finitely many choices for each $\mu_n$. Thus there is some set $U$ in the ultrafilter $\fF$ such that $\mu_n=\mu$ for all $n \in U$. We see that $L(\lambda^{\dag}(n))$ is a constituent of $(\Frob_p \otimes \bbDelta(\mu))_n$ for all $n \in U$, which exactly means that $\bL(\lambda^{\dag})$ is a constituent of $\sigma(\Frob_p \otimes \bbDelta(\mu))$, as required.
\end{proof}

\subsection{A tensor category pushout} \label{ss:pushout}

Consider the square
\begin{displaymath}
\xymatrix{
\Young_{\infty} \ar[r]^i \ar[d]_{\ol{\pi}} & \Rep(\fS) \ar[d]^{\pi} \\
\uYoung_t \ar[r]^j & \uRep(\fS_t) }
\end{displaymath}
Here $\ol{\pi}$ is the restriction of $\pi$, and $i$ and $j$ are the inclusions. Our next theorem, which is the main result of \S \ref{s:pushout}, shows that this square is a pushout in a particular sense.

\begin{theorem} \label{thm:pushout}
Suppose $\cT$ is a rigid abelian tensor category. Then the square
\begin{displaymath}
\xymatrix{
\Fun^{\otimes}_{\rm ex}(\uRep(\fS_t), \cT) \ar[r] \ar[d] & \Fun^{\otimes}_{\rm ex}(\Rep(\fS), \cT) \ar[d] \\
\Fun^{\otimes}(\uYoung_t, \cT) \ar[r] & \Fun^{\otimes}(\Young_{\infty}, \cT) }
\end{displaymath}
is 2-cartesian.
\end{theorem}

We break the proof up into a few lemmas. Introduce the following notation:
\begin{align*}
\cW &= \Fun_{\rm ex}^{\otimes}(\uRep(\fS_t), \cT), &
\cX &= \Fun_{\rm ex}^{\otimes}(\Rep(\fS), \cT), \\
\cY &= \Fun^{\otimes}(\uYoung_t, \cT), &
\cZ &= \Fun^{\otimes}(\Young_{\infty}, \cT).
\end{align*}
We must show that the natural functor
\begin{equation} \label{eq:pushout-1}
\cW \to \cX \times_{\cZ} \cY
\end{equation}
is an equivalence.

\begin{lemma} \label{lem:pushout-1}
The functor \eqref{eq:pushout-1} is fully faithful.
\end{lemma}

\begin{proof}
This is a formal consequence of the facts that $i^* \colon \cX \to \cZ$ is fully faithful (Corollary~\ref{cor:Sinf-Young-ff}) and $j^* \colon \cW \to \cY$ is fully faithful (Corollary~\ref{cor:res-Yt}). See Proposition~\ref{prop:2fib-ff}.
\end{proof}

To complete the proof, we must show that \eqref{eq:pushout-1} is essentially surjective. We now prove a lemma that simplifies this task. Let $\ol{\cW}$, $\ol{\cX}$, $\ol{\cY}$, $\ol{\cZ}$ be defined like their unbarred counterparts, but without the symmetric monoidal structure, e.g., $\ol{\cW} = \Fun_{\rm ex}(\uRep(\fS_t), \cT)$.

\begin{lemma} \label{lem:pushout-5}
The square
\begin{displaymath}
\xymatrix{
\cW \ar[r] \ar[d] & \ol{\cW} \ar[d] \\
\cX \times_{\cZ} \cY \ar[r] & \ol{\cX} \times_{\ol{\cZ}} \ol{\cY} }
\end{displaymath}
is 2-cartesian. In particular, an object of $\cX \times_{\cZ} \cY$ belongs to the essential image of $\cW$ if and only if the corresponding object of $\ol{\cX} \times_{\ol{\cZ}} \ol{\cY}$ belongs to the essential image of $\ol{\cW}$.
\end{lemma}

\begin{proof}
Let $\tilde{\cW}$ be the 2-fiber product of $\ol{\cW}$ and $\cX \times_{\cZ} \cY$ over $\ol{\cX} \times_{\ol{\cZ}} \ol{\cY}$. Since $i^* \colon \ol{\cX} \to \ol{\cZ}$ and $j^* \colon \ol{\cW} \to \ol{\cY}$ are fully faithful, Proposition~\ref{prop:2fib-ff} shows that $\ol{\cW} \to \ol{\cX} \times_{\ol{\cZ}} \ol{\cY}$ is fully faithful. Since $\cW \to \cX \times_{\cZ} \cY$ is fully faithful (Lemma~\ref{lem:pushout-1}), another application of Proposition~\ref{prop:2fib-ff} shows that $\cW \to \tilde{\cW}$ is fully faithful. To complete the proof, we must show that it is essentially surjective.

An object of $\tilde{\cW}$ is a sextuple $(F, G, H, \alpha, \beta, \gamma)$ where:
\begin{itemize}
\item $F \colon \uRep(\fS_t) \to \cT$ is an exact functor
\item $G \colon \Rep(\fS) \to \cT$ is an exact tensor functor
\item $H \colon \uYoung_t \to \cT$ is a tensor functor
\item $\alpha \colon G \circ i \to H \circ \ol{\pi}$ is an isomorphism of monoidal functors
\item $\beta \colon G \to F \circ \pi$ is an isomorphism of functors, and
\item $\gamma \colon H \to F \circ j$ is an isomorphism of functors
\end{itemize}
such that the square
\begin{displaymath}
\xymatrix{
G \circ i \ar[r]^{\alpha} \ar[d]_{\beta} & H \circ \ol{\pi} \ar[d]^{\gamma} \\
F \circ \pi \circ i \ar@{=}[r] & F \circ j \circ \ol{\pi} }
\end{displaymath}
commutes. Indeed, $(G, H, \alpha)$ is an object of $\cX \times_{\cZ} \cY$, and $(\beta,\gamma)$ defines an isomorphism between its image in $\ol{\cX} \times_{\ol{\cZ}} \ol{\cY}$ and the image of $F$.

Fix an object of $\tilde{\cW}$ as above. By Corollary~\ref{cor:res-Yt}, $F$ carries a unique symmetric monoidal structure such that $\gamma$ is monoidal. Since $\alpha$ and $\gamma$ are monoidal, the above square shows that $i^*(\beta)$ is monoidal, and then Corollary~\ref{cor:Sinf-Young-ff} shows that $\beta$ is monoidal. We thus see that the given object is isomorphic to the image of $F \in \cW$, which completes the proof.
\end{proof}

Fix an object $(G, H, \alpha)$ of $\cX \times_{\cZ} \cY$, meaning that $G \colon \Rep(\fS) \to \cT$ is an exact tensor functor, $H \colon \uYoung_t \to \cT$ is a tensor functor, and $\alpha \colon G \circ i \to H \circ \ol{\pi}$ is an isomorphism of tensor functors. We show that $(G, H, \alpha)$ belongs to the essential image of \eqref{eq:pushout-1}.

The Schur functor $\cF_t \colon \Tilt(\uPol_t) \to \uYoung_t$ is an equivalence, and the natural functor $\rK^b(\Tilt(\uPol_t)) \to \rD^b(\uPol_t)$ is an equivalence by highest weight theory. We can thus transfer $H$ to a functor $\tilde{K}$ on $\rD^b(\uPol_t)$. That is, we let
\begin{displaymath}
\tilde{K} \colon \rD^b(\uPol_t) \to \rD^b(\cT)
\end{displaymath}
be the unique triangulated functor such that $\tilde{K}$ and $H \circ \cF_t$ agree on $\rK^b(\Tilt(\uPol_t))$. We first show that $\tilde{K}$ interacts well with Kuhn duality.

\begin{lemma} \label{lem:pushout-3}
We have a natural isomorphism $\tilde{K}(X^{\vee}) = \tilde{K}(X)^*$ for $X \in \rD^b(\uPol_t)$.
\end{lemma}

\begin{proof}
It suffices to treat the case where $X$ is a complex of tilting modules. We then have
\begin{displaymath}
\tilde{K}(X^{\vee}) = H(\cF_t(X^{\vee})) = H(\cF_t(X)^*) = H(\cF_t(X))^* = \tilde{K}(X)^*.
\end{displaymath}
The first step uses the definition of $\tilde{K}$, noting that $X^{\vee}$ is a complex of tilting modules; the second step uses a defining property of Kuhn duality; the third step uses that $H$ is monoidal; and the final step again uses the definition of $\tilde{K}$.
\end{proof}

The next two results show that $\tilde{K}$ is t-exact. This is the heart of the proof of Theorem~\ref{thm:pushout}.

\begin{lemma} \label{lem:pushout-2}
$\tilde{K}$ maps standard-filtered objects of $\uPol_t$ into $\cT$.
\end{lemma}

\begin{proof}
We begin with a general observation. For an object $X$ of $\Tilt(\Pol_{\infty})$, we have natural isomorphisms
\begin{displaymath}
\tilde{K}(\sigma(X)) = H(\cF_t(\sigma(X))) = H(\ol{\pi}(\cF_{\infty}(X))) = G(\cF_{\infty}(X)).
\end{displaymath}
We now explain. The object $\sigma(X)$ belongs to $\Tilt(\uPol_t)$. By definition, $\tilde{K}$ is equal to $H \circ \cF_t$ on $\Tilt(\uPol_t)$. This explains the first isomorphism. Next, we have $\cF_t \circ \sigma = \pi \circ \cF_{\infty}$ (Proposition~\ref{prop:F-compatible}), and we can change $\pi$ to $\ol{\pi}$ when we apply this to $X$ since $\ol{\pi}$ is simply the restriction of $\pi$. This explains the second isomorphism. Finally, the third isomorphism is simply the natural isomorphism $\alpha$, with $i$ omitted from the notation. The above identifications also hold if $X$ is a complex in $\Tilt(\Pol_{\infty})$.

Now, it suffices to show that $\tilde{K}$ maps standard objects of $\uPol_t$ into $\cT$. Fix a partition $\lambda$. Let $\bbDelta(\lambda) \to T^{\bullet}$ be a finite length tilting coresolution in $\Pol_{\infty}$, which exists by general highest weight theory; see Proposition~\ref{prop:hwc}. We have
\begin{displaymath}
\tilde{K}(\bDelta(\lambda)) = \tilde{K}(\sigma(T^{\bullet})) = G(\cF_{\infty}(T^{\bullet}))
\end{displaymath}
The first identification follows from the quasi-isomorphism $\bDelta(\lambda) \to \sigma(T^{\bullet})$; note that $\sigma$ is exact and carries $\bbDelta(\lambda)$ to $\bDelta(\lambda)$. The second identification follows from the discussion in the previous paragraph. Now, since $T^{\bullet}$ is exact in $\Pol_{\infty}$ away from degree~0 and the functors $\cF_{\infty}$ and $G$ are exact, it follows that the above complex is exact away from degree~0, which completes the proof.
\end{proof}

\begin{lemma} \label{lem:pushout-4}
$\tilde{K}$ maps every object of $\uPol_t$ into $\cT$.
\end{lemma}

\begin{proof}
Let $X$ be an object of $\uPol_t$. Then $X$ has a finite leftwards resolution by standard-filtered objects (Proposition~\ref{prop:hwc}), and so $\tilde{K}(X)$ only has cohomology in non-positive degrees by Lemma~\ref{lem:pushout-2}. Applying the same argument to $X^{\vee}$, we see that $\tilde{K}(X^{\vee})$ only has cohomology in non-positive degrees. By Lemma~\ref{lem:pushout-3}, we see that $\tilde{K}(X)^* = \tilde{K}(X^{\vee})$ only has cohomology in non-positive degrees, meaning $\tilde{K}(X)$ only has cohomology in non-negative degrees. This establishes the claim.
\end{proof}

As a consequence of the above lemmas, $\tilde{K}$ induces an exact functor on abelian categories:

\begin{lemma}
There is an exact functor
\begin{displaymath}
K \colon \uPol_t \to \cT
\end{displaymath}
equipped with a natural isomorphism $K(T) = H(\cF_t(T))$ for $T \in \Tilt(\uPol_t)$.
\end{lemma}

\begin{proof}
We take $K$ to be the restriction of $\tilde{K}$ to $\uPol_t$. This is exact by Lemma~\ref{lem:pushout-4}, and the formula for its values on tilting objects follows from the definition of $\tilde{K}$.
\end{proof}

We are now able to construct the desired functor $F$.

\begin{lemma}
There is an exact functor $F \colon \uRep(\fS_t) \to \cT$ equipped with isomorphisms $\beta \colon G \to F \circ \pi$ and $\gamma \colon H \to F \circ j$ such that the square
\begin{displaymath}
\xymatrix{
G \circ i \ar[r]^{\alpha} \ar[d]_{\beta} & H \circ \ol{\pi} \ar[d]^{\gamma} \\
F \circ \pi \circ i \ar@{=}[r] & F \circ j \circ \ol{\pi} }
\end{displaymath}
commutes; the objects in this diagram are functors $\Young_{\infty} \to \cT$.
\end{lemma}

\begin{proof}
Consider the two functors $\Pol_{\infty} \to \cT$ given by $K \circ \sigma$ and $G \circ \cF_{\infty}$. For $X \in \Tilt(\Pol_{\infty})$, we have natural isomorphisms
\begin{displaymath}
K(\sigma(X)) = H(\cF_t(\sigma(X))) = H(\ol{\pi}(\cF_{\infty}(X))) = G(\cF_{\infty}(X)).
\end{displaymath}
Thus the two functors are canonically isomorphic when restricted to $\Tilt(\Pol_{\infty})$. By Corollary~\ref{cor:limit-tilt-res}, the above isomorphism extends uniquely to an isomorphism $\tilde{\alpha} \colon G \circ \cF_{\infty} \to K \circ \sigma$. We can thus regard $(G, K, \tilde{\alpha})$ as an object in the 2-fiber product of $\Fun_{\rm ex}(\Rep(\fS), \cT)$ and $\Fun_{\rm ex}(\uPol_t, \cT)$ over $\Fun_{\rm ex}(\Pol_{\infty}, \cT)$.  By Proposition~\ref{prop:pushout0}, it is thus isomorphic to the image of an object $F \in \Fun_{\rm ex}(\uRep(\fS_t), \cT)$. This exactly means that we have isomorphisms $\beta \colon G \to F \circ \pi$ and $\tilde{\gamma} \colon K \to F \circ \cF_t$ such that the square
\begin{displaymath}
\xymatrix{
G \circ \cF_{\infty} \ar[r]^{\tilde{\alpha}} \ar[d]_{\beta} & K \circ \sigma \ar[d]^{\tilde{\gamma}} \\
F \circ \pi \circ \cF_{\infty} \ar@{=}[r] & F \circ \cF_t \circ \sigma }
\end{displaymath}
commutes. Let $T$ be a tilting object of $\uPol_t$, and let $Y = \cF_t(T)$ be the corresponding object of $\uYoung_t$. Then $\tilde{\gamma}_T \colon K(T) \to F(\cF_t(T))$ becomes an isomorphism $H(Y) \to F(Y)$. We thus see that $\tilde{\gamma}$ induces an isomorphism $\gamma \colon H \to F \circ j$. Moreover, the above commutative square translates to the one in the statement of the lemma.
\end{proof}

The above lemma shows that the image of $(G, H, \alpha)$ in $\ol{\cX} \times_{\ol{\cZ}} \ol{\cY}$ comes from $F \in \ol{\cW}$. Thus Lemma~\ref{lem:pushout-5} shows that $(G, H, \alpha)$ belongs to the essential image of \eqref{eq:pushout-1}, which completes the proof of Theorem~\ref{thm:pushout}.

\begin{remark}
A lot goes into the proof of Theorem~\ref{thm:pushout}. We wish to highlight one ingredient that we regard as particularly important, namely, that the standard objects of $\uPol_t$ and their tilting resolutions lift to $\Pol_{\infty}$. This is the key point that allows us to transfer exactness of $G$ to t-exactness of $\tilde{K}$ (see Lemma~\ref{lem:pushout-2}).
\end{remark}

\begin{remark}
In Remark~\ref{rmk:Ten-inf}, we introduced the category $\Ten_{\infty}$, and noted that Corollary~\ref{cor:Sinf-Young-ff} holds using it in place of $\Young_{\infty}$. For Theorem~\ref{thm:pushout}, we cannot replaced $\Young_{\infty}$ with $\Ten_{\infty}$. The tilting resolutions of $\bbDelta(\lambda)$ live in $\Young_{\infty}$, but typically not in $\Ten_{\infty}$; this explains why our proof does not yield a proof with $\Ten_{\infty}$.

There is also a relatively simple counterexample. Let $u = t-p$, let $\cT = \uRep(\fS_u)$, and let $G \colon \uRep(\fS) \to \cT$ be the functor $\pi$ (for the parameter $u$). We let $H \colon \uYoung_t \to \cT$ be the functor described by the equivalence of Corollary~\ref{cor:Yt-univ} whose degree~1 atom is $\bV_u \in \cT$, and whose degree $p$ atom is $\bone$, and whose other atoms are empty. Note that $\uDim(\bV_u) + p \uDim(\bone) = u + p = t$, as required. One easily sees that $G$ and $H$ are not isomorphic on $\Young_{\infty}$, and so they do not glue to a functor from $\uRep(\fS_t)$. However, they are isomorphic on $\Ten_{\infty}$.
\end{remark}

\begin{remark}
It is natural to ask whether a version of Theorem~\ref{thm:pushout} holds for other interpolating families such as $\uRep(\GL_t(\bF_q))$ in characteristic $p \nmid q$. There are natural analogs of all of the categories involved in the statement of the theorem, however the proof relies heavily on the connection to polynomial functors, which seems to be special to the symmetric group situation. 
\end{remark}

\section{Universal properties of Young modules} \label{s:young}

In this section, we establish universal properties for the categories $\uYoung_t$ and $\Young_{\infty}$ of Young modules. The main results are in \S \ref{ss:y-univ}, and include Theorem~\ref{mainthm:Young}. We also prove a universal property for the combinatorial category $\cY$ of $\sY$-smooth $\fS$-sets, which is an important intermediate result.

\subsection{The general plan}

Let $\fS$ be the infinite symmetric group acting on $\Omega = \{1, 2, \ldots\}$. Let $\sY$ be the class of Young subgroups of $\fS$, i.e., those subgroups conjugate to $\fS_{\lambda} \times \fS(n)$ for some partition $\lambda$ of $n$, and let
\begin{displaymath}
\cY = \bS(\fS, \sY)
\end{displaymath}
be the category of finitary $\sY$-smooth $\fS$-sets (see \S \ref{ss:oligo}). The transitive objects of $\cY$ are exactly the $\Omega^{(\lambda)}$ with $\lambda$ a partition.

We have a natural identification
\begin{displaymath}
\uPerm_t = \uPerm(\fS, \sY, \mu_t)
\end{displaymath}
where $\mu_t$ is the measure on $\fS$ with parameter $t$ (Proposition~\ref{prop:perm-oligo}). If $X \in \cY$ then $[X]$ is an \'etale algebra in $\uPerm_t$. Suppose that $\Phi \colon \uPerm_t \to \cT$ is a tensor functor. Let $\Et(\cT)$ be the category of \'etale schemes in $\cT$, i.e., the opposite to the category of \'etale algebras in $\cT$; for an \'etale algebra $A$, we write $\Sp{A}$ for the corresponding \'etale scheme. We have a natural functor
\begin{displaymath}
\hat{\Phi} \colon \cY \to \Et(\cT), \qquad X \mapsto \Sp{\Phi([X])}.
\end{displaymath}
This functor is additive (compatible with finite co-products), left-exact (compatible with finite limits), and compatible with $\mu_t$ in a certain sense (see \S \ref{ss:bool-num}). A general result from \cite{delmap} (see Proposition~\ref{prop:oligo-univ}) states that the functor
\begin{displaymath}
\Fun^{\otimes}(\uPerm_t, \cT) \to \LEx^{\oplus}_{\mu_t}(\cY, \Et(\cT)), \qquad \Phi \mapsto \hat{\Phi}
\end{displaymath}
is an equivalence of groupoids; here the right side is the category of additive left-exact functors compatible with $\mu_t$. We use this result to classify tensor functors $\uPerm_t \to \cT$, in two steps: we first determine the additive left-exact functors $\cY \to \Et(\cT)$, which is a purely combinatorial problem, and we then determine which are compatible with $\mu_t$.

We also have a natural identification
\begin{displaymath}
\Perm_{\infty} = \Perm(\fS, \sY),
\end{displaymath}
see Remark~\ref{rmk:perm-inf}. If $\Phi \colon \Perm_{\infty} \to \cT$ is a tensor functor, with $\cT$ rigid, then we similarly get an induced functor
\begin{displaymath}
\hat{\Phi} \colon \cY \to \Et(\cT), \qquad X \mapsto \Sp{\Phi(k[X])}.
\end{displaymath}
that is additive, left-exact, and now compatible with finite morphisms (see \S \ref{ss:bool-num}). Another general result (Proposition~\ref{prop:Perm-univ}) states the functor
\begin{displaymath}
\Fun^{\otimes}(\Perm_{\infty}, \cT) \to \LEx^{\oplus}_{\rm fin}(\cY, \Et(\cT)), \qquad \Phi \mapsto \hat{\Phi}
\end{displaymath}
is an equivalence, where the fin subscript indicates compatibility with finite morphisms. We use this result to determine the tensor functors $\Perm_{\infty} \to \cT$, similar to the $\uPerm_t$ case.

The above discussion shows that it is important to classify the additive left-exact functors $\cY \to \Et(\cT)$. For any tensor category, $\Et(\cT)$ is a lextensive category with complements. If $\cT$ is rigid abelian then $\Et(\cT)$ is a Boolean pretopos, and if $\cT$ is pre-Tannakian then $\Et(\cT)$ is pre-Galois. See \S \ref{ss:extensive} for background on the relevant category theory. We actually classify additive left-exact functors $\cY \to \cS$, where $\cS$ is an arbitrary lextensive category, and then obtain finer results by imposing additional assumptions on $\cS$. The key observation to understanding the universal property of $\cY$ is that the ind-object
\begin{displaymath}
\bR = \coprod_{n \ge 0} \Omega^{(n)}
\end{displaymath}
is a (generalized) Boolean algebra.

The remainder of this section essentially follows the above discussion in reverse order. We begin by discussing Boolean algebras and their incarnations in various kinds of set-like categories. We then establish the universal property for $\cY$, i.e., we described additive left-exact functors from $\cY$ to lextensive categories $\cS$. We then analyze the numerical compatibility conditions when $\cS = \Et(\cT)$. Finally, we put all of the pieces together to obtain the universal properties for $\uYoung_t$ and $\Young_{\infty}$.

\subsection{Boolean algebras}

Recall that a \defn{generalized Boolean algebra}\footnote{The adjective ``generalized'' refers to the possible lack of unit.} is a non-unital ring $R$ such that $x^2 = x$ for all $x \in R$; this implies that multiplication is commutative. Let $R$ be such an algebra. As usual, we put
\begin{equation}
x \land y = xy, \qquad x \lor y = x+y+xy, \qquad x \setminus y = x+xy.
\end{equation} \label{eq:land}
A \defn{valuation} on $R$ is a function $\nu \colon R \to \bN$ satisfying
\begin{equation} \label{eq:val}
\nu(x)+\nu(y) = \nu(x \land y) + \nu(x \lor y).
\end{equation}
A \defn{graded generalized Boolean algebra} (GGBA) is a pair $(R, \nu)$ where $R$ is a generalized Boolean algebra and $\nu$ is a valuation on $R$ such that $R_0 = \{0\}$ consists of solely of the additive identity. We typically write $R_n = \nu^{-1}(n)$, and say that its elements have \defn{degree} $n$. A \defn{morphism} of GGBA's is a non-unital ring homomorphism preserving the valuations. We note that any morphism is injective\footnote{Suppose $f \colon R \to S$ is a morphism. If If $f(x) = 0$ then $x$ has degree~0, since $f$ preserves degrees, and so $x=0$, since $R_0 = \{0\}$. Since $f$ is a homomorphism of additive groups, it is thus injective.}. We let $\Bool$ be the category of GGBA's.

\begin{example}
Let $X$ be any set, let $R$ be the set of all finite subsets of $X$ (i.e., the finite power set of $X$), and let $\nu \colon R \to \bN$ be the map taking a finite subset to its cardinality. Then $(R, \nu)$ is a GGBA. In particular, the object $\bR$ of $\cY$ is obtained by this construction: it is the finite power set of $\Omega$.
\end{example}

Let $\fB$ be the full subcategory of $\Bool$ spanned by finite GGBA's $T$, by which we mean that $T$ has finitely many elements. For $d \ge 1$, let $T^{(d)}$ be the object of $\fB$ with a single atom of degree $d$; thus $T^{(d)}_n$ has one element for $n=0$ and $n=d$, and is empty otherwise. For a composition $\lambda = (\lambda_1, \ldots, \lambda_r)$, let $T^{\lambda} = \prod_{i=1}^r T^{(\lambda_i)}$, which is naturally an object of $\fB$; the algebra $T^{\lambda}$ has $r$ atoms of degrees $\lambda_1, \ldots, \lambda_r$. Every object of $\fB$ is isomorphic to $T^{\lambda}$ for a unique partition $\lambda$. Let $\Trans(\cY)$ denote the category of transitive objects in $\cY$. The following proposition makes the relevance of Boolean algebras to $\cY$ quite apparent:

\begin{proposition} \label{prop:B-Y}
We have an equivalence of categories
\begin{displaymath}
\Hom_{\Bool}(-, \bR) \colon \fB^{\op} \to \Trans(\cY), \qquad T^{\lambda} \mapsto \Omega^{(\lambda)}.
\end{displaymath}
\end{proposition}

\begin{proof}
Let $\Phi$ be the functor in question, i.e., $\Phi(T) = \Hom_{\Bool}(T, \bR)$. Note that $\fS$ acts on $\Phi(T)$ through its action on $\bR$. Fix partitions $\lambda = (\lambda_1, \ldots, \lambda_r)$ and $\mu = (\mu_1, \ldots, \mu_s)$.

Giving a morphism $T^{\lambda} \to \bR$ in $\Bool$ amounts to giving disjoint subsets $A_1, \ldots, A_r$ of $\Omega$ with $\vert A_i \vert = \lambda_i$. We thus have a natural identification $\Phi(T^{\lambda}) = \Omega^{(\lambda)}$. This shows that $\Phi$ maps into $\Trans(\cY)$ and is essentially surjective. Now, a morphism $\alpha \colon T^{\lambda} \to T^{\mu}$ induces a morphism $\alpha^* \colon \Phi(T^{\mu}) \to \Phi(T^{\lambda})$ by precomposition. Suppose $\beta \colon T^{\lambda} \to T^{\mu}$ is a second morphism and $\alpha^* = \beta^*$. Then for any $\sigma \in \Phi(T^{\mu})$, we have $\sigma \circ \alpha = \sigma \circ \beta$. Since $\sigma$ is injective, this implies $\alpha = \beta$. We thus see that $\Phi$ is faithful.

Finally, suppose we have an $\fS$-equivariant map $f \colon \Phi(T^{\mu}) \to \Phi(T^{\lambda})$. Let $x_1, \ldots, x_r$ and $y_1, \ldots, y_s$ be the atoms of $T^{\lambda}$ and $T^{\mu}$. Let $\tau \colon T^{\mu} \to \bR$ be a fixed embedding, and put $B_i = \tau(y_i)$; note that $\im(\tau)$ is the Boolean subalgebra of $\bR$ generated by the $B_i$'s. Let $\sigma = f(\tau)$. Thus $\sigma \colon T^{\lambda} \to \bR$ is an embedding; put $A_i = \sigma(x_i)$. Let $U \subset \fS$ be the subgroup preserving each $B_i$; this is the stabilizer of $\tau$, and a Young subgroup of $\fS$. Since $f$ is $\fS$-equivariant, it follows that $\sigma$ is fixed by $U$. This implies that $r \le s$ and each $A_i$ is a union of some $B_j$'s. We thus see that $\sigma$ restricts to an embedding $\alpha \colon T^{\lambda} \to T^{\mu}$. Essentially by definition, $\alpha^*(\tau) = \sigma$. Thus $f$ and $\alpha^*$ are two maps of transitive $\fS$-sets that agree at a point, and so they are equal. This shows that $\Phi$ is full, which completes the proof.
\end{proof}

\begin{remark}
Proposition~\ref{prop:B-Y} implies that $\bR$ is a homogeneous object of $\Bool$, in the following sense: if $T$ and $T'$ are two finite subalgebras then an abstract isomorphism $T \to T'$ in $\Bool$ is induced by an automorphism of $\bR$. Indeed, we can regard $T$ and $T'$ as two different embeddings of $T^{\lambda}$, and the space of embeddings $T^{\lambda} \to \bR$ is transitive under $\fS$. We can therefore interpret $\bR$ as the Fra\"iss\'e limit of $\fB$. Here, we should use the categorical version of the Fra\"iss\'e limit, as discussed in \cite[Appendix~A]{homoten}.
\end{remark}

We now examine the structure of the category $\fB$ in more depth. For positive integers $n$ and $m$, there are natural maps
\begin{displaymath}
T^{(n+m)} \to T^{(n,m)}, \qquad \bbone \to T^{(n)}.
\end{displaymath}
The first takes the atom of $T^{(n+m)}$ to $y_1 \lor y_2$, where $y_1$ and $y_2$ are the atoms of $T^{(n,m)}$, while the second is simply the unit. We call these \defn{rudimentary maps} of type~1 and~2. Now, let $\lambda = (\lambda_1, \ldots, \lambda_r)$ be a composition. Taking the product of the previous maps with $T^{\lambda}$ gives maps
\begin{displaymath}
T^{\lambda \cup (n+m)} \to T^{\lambda \cup (n,m)}, \qquad
T^{\lambda} \to T^{\lambda \cup (n)}.
\end{displaymath}
where $\cup$ denotes concatenation of compositions. We call these maps, or any maps isomorphic to them, \defn{basic maps} of type~1 and type~2.

\begin{proposition}
Every map in $\fB$ is a composition of basic maps and automorphisms.
\end{proposition}

\begin{proof}
Consider a map $f \colon T^{\lambda} \to T^{\mu}$ in $\fB$. Let $x_1, \ldots, x_r$ be the atoms of $T^{\lambda}$ and let $y_1, \ldots, y_s$ be the atoms of $T^{\mu}$. For each $i$, there is some subset $I_i$ of $[s]$ such that $f(x_i) = \lor_{j \in I_i} y_j$. The set $I_i$ is not empty, since $f$ preserves degrees, and $I_i$ and $I_j$ are disjoint for $i \ne j$, since $x_i \land x_j = 0$. Relabeling if necessary, we assume that $I_1 \cup \cdots \cup I_r = [q]$, and we let $\nu = (\mu_1, \ldots, \mu_q)$. Then $f$ factors as $T^{\lambda} \to T^{\nu} \to T^{\mu}$, and one easily sees that the first map is a composition of type~1 basic maps, while the second is a composition of type~2 basic maps.
\end{proof}

We also have maps
\begin{displaymath}
\Omega^{(n,m)} \to \Omega^{(n+m)}, \qquad
\Omega^{(n)} \to \bbone,
\end{displaymath}
where the first is the union map and the second is the projection map. We call these \defn{rudimentary maps} of type~1 and~2. As with $\fB$, there are similar maps after concatenating with a composition $\lambda$. We call these maps (or any isomorphic to them) the \defn{basic maps} of types~1 and~2. The rudimentary and basic maps in $\fB$ and $\cY$ correspond under the equivalence of Proposition~\ref{prop:B-Y}, and so we find:

\begin{corollary} \label{cor:Y-basic}
Every map in $\Trans(\cY)$ is a composition of basic maps and automorphisms.
\end{corollary}

\subsection{Boolean algebras in lextensive categories}

Let $\cS$ be a lextensive category. This means that $\cS$ has finite co-products, finite limits, and the extensive property: if $X$ and $Y$ are objects of $\cS$, then the natural functor
\begin{displaymath}
\cS_{/X} \times \cS_{/Y} \to \cS_{/(X \amalg Y)}, \qquad (A, B) \mapsto A \amalg B
\end{displaymath}
is an equivalence, where $\cS_{/X}$ denotes the category of objects over $X$. We write $\bbone$ for the final object of $\cS$ and $\varnothing$ for the initial object. See \S \ref{ss:extensive} for additional background on lextensive categories.

A \defn{generalized Boolean algebra} in $\Ind(\cS)$ is a non-unital ring object $R$ satisfying $x^2=x$ identically. The ring structure is encoded by morphisms
\begin{displaymath}
+ \colon R \times R \to R, \qquad \cdot \colon R \times R \to R, \qquad 0 \colon \bbone \to R
\end{displaymath}
satisfying the usual axioms. We define the Boolean operations as in \eqref{eq:land}. Write $\bN_{\bbone}$ for the ind-object $\coprod_{n \ge 0} \bbone$, thought of as an additive monoid in $\Ind(\cS)$. A \defn{valuation} on $R$ is a map $\nu \colon R \to \bN_{\bbone}$ satisfying the identity \eqref{eq:val}; the two sides of that equation now represent maps $R \times R \to \bN_{\bbone}$. A \defn{graded generalized Boolean algebra} (GGBA) in $\cS$ is a pair $(R, \nu)$ where $R$ is a generalized Boolean algebra in $\Ind(\cS)$ and $\nu$ is a valuation on $R$ such that $R_n = \nu^{-1}(n)$ belongs to $\cS$ for each $n$, and $0 \colon \bbone \to R_0$ is an isomorphism. We write $\Bool(\cS)$ for the category of GGBA's in $\cS$. We note that if $\Psi \colon \cS \to \cS'$ is an additive left-exact functor then $\Psi$ naturally induces a functor $\Bool(\cS) \to \Bool(\cS')$.

Let $(R, \nu)$ be a GGBA. Then $R_n$ is, by definition, an object of $\cS$, as is $R_{\le n} = \coprod_{m \le n} R_m$. The natural map $\coprod_{n \ge 0} R_n \to R$ is an isomorphism of ind-objects. The valuation axiom implies that $\land$, $\lor$ and $\setminus$ define maps
\begin{displaymath}
\land \colon R_n \times R_m \to R_{\le \max(n,m)}, \qquad
\lor \colon R_n \times R_m \to R_{\le n+m}, \qquad
\setminus \colon R_n \times R_m \to R_{\le n}.
\end{displaymath}
These are morphisms in the category $\cS$. We can therefore define a GGBA as a sequence of objects $(R_n)_{n \ge 0}$ in $\cS$, with $R_0 = \bbone$, equipped with maps as above such that the natural axioms hold. This allows us to define GGBA's without using ind-objects.

We introduce an important piece of notation. We let $R_{n,m}$ be the inverse image of~0 under the map $\land \colon R_n \times R_m \to R_{\le \max(n,m)}$. More generally, for a composition $\lambda = (\lambda_1, \ldots, \lambda_r)$, we let
\begin{displaymath}
R_{\lambda} \subset R_{\lambda_1} \times \cdots \times R_{\lambda_r}.
\end{displaymath}
be the intersections of the inverse images of $R_{\lambda_i, \lambda_j}$ for all $i \ne j$. If we work in the category of sets and take $R$ to be the finite power set of $X$ then $R_{\lambda}$ consists of tuples $(A_1, \ldots, A_r)$ where $\vert A_i \vert = \lambda_i$ and $A_i$ and $A_j$ are disjoint for $i \ne j$. Letting $n = \vert \lambda \vert$, the valuation axiom shows that $\lor$ induces a map $R_{\lambda} \to R_n$. We note that if $\Psi \colon \cS \to \cS'$ is an additive left-exact functor then $\Psi(R_{\lambda}) = \Psi(R)_{\lambda}$, as the construction is built from disjoint union and fiber products.

\subsection{Boolean algebras in Boolean pretopoi}

Suppose now that $\cS$ is a Boolean pretopos. This means that $\cS$ is lextensive, every subobject has a complement, and that equivalence relations are effective. Boolean pretopoi are very nice, and behave like the category of sets in many ways. In fact, one can find a family of functors
\begin{displaymath}
\omega_i \colon \cS \to \mathbf{Sets}, \qquad i \in I,
\end{displaymath}
called \defn{fiber functors}, such that: each $\omega_i$ is additive, left-exact, and preserves quotients by equivalence relations; each $\omega_i$ preserves monomorphisms, epimorphisms, and isomorphisms; and the $\omega_i$ are jointly faithful, and jointly reflect monomorphisms, epimorphisms, and isomorphisms. If one wants to avoid these categorical details, one can simply consider the case where $\cS$ is pre-Galois; in this case, $\cS$ can be identified with the category of $G$-sets for a pro-oligomorphic group $G$. Ultimately, the Boolean pretopos case is needed for our universal properties when the target category is rigid abelian, while the pre-Galois case suffices for a pre-Tannakian target.  See \S \ref{ss:extensive} for additional background on Boolean pretopoi and pre-Galois categories.

Suppose $X$ is an object of $\cS$. We let $X^{[2]}$ be the complement of the diagonal in $X \times X$, and we define $X^{[n]}$ to be the intersection of the pullbacks of $X^{[2]}$ under the projection maps $X^n \to X^2$. We note that $X^{[n]}$ can also be characterized as the unique subobject of $X^n$ such that $\omega_i(X^{[n]})$ consists of those elements of $\omega_i(X)^n$ with distinct coordinates. We define $X^{(n)}$ to be the quotient of $X^{[n]}$ by the action of $\fS_n$. Thus $\omega_i(X^{(n)})$ is the set of $n$-element subset of $\omega_i(X)$. More generally, for a composition $\lambda$, we define $X^{(\lambda)}$ to be the quotient of $X^{[n]}$ by the Young subgroup $\fS_{\lambda}$.

Now, suppose $X$ is considered to have degree $d \ge 1$. We regard $X^{(n)}$ as living in degree $dn$. The ind-object
\begin{displaymath}
\Pow(X) = \coprod_{n \ge 0} X^{(n)}
\end{displaymath}
is naturally a GGBA, under union and intersection of finite subsets. Let $\Gr(\cS)$ denote the category of positively graded objects of $\cS$; thus an object of $\Gr(\cS)$ is a tuple $X = (X_d)_{d \ge 1}$ where $X_d$ is an object of $\cS$. For such an object $X$, we define
\begin{displaymath}
\Pow(X) = \prod_{d \ge 1} \Pow(X_d),
\end{displaymath}
where $\Pow(X_d)$ is defined as before, with $X_d$ placed in degree $d$. We make a few comments on the definition. Suppose $\{R_i\}_{i \in I}$ is a family of GGBA's in $\cS$. If $I$ is finite then $\prod_{i \in I} R_i$ is easily seen to carry a natural GGBA structure, though it is not the product in the category $\Bool(\cS)$. If $I$ is infinite and for each degree $d \ge 1$ we have $(R_i)_d = \varnothing$ for all but finitely many $i$, then $\prod_{i \in I} R_i$ is naturally a GGBA. The key point here is that in each degree we have a finite expression, and so the result belongs to $\cS$. It is this observation we use to define $\Pow(X)$ above. Explicitly, we have
\begin{displaymath}
\Pow(X)_n = \coprod_{m_1+2m_2+\cdots+nm_n = n} ( X_1^{(m_1)} \times \cdots \times X_n^{(m_n)} )
\end{displaymath}
We note that $\omega_i(\Pow(X)_n)$ is the set of finite subsets of $\omega_i(X)$ of total weight $n$, where elements of $\omega_i(X_d)$ are given weight $d$.

Suppose $R$ is a GGBA in $\cS$. Define the \defn{decomposable locus} in $R_n$ by
\begin{displaymath}
\Dec(R)_n = \bigcup_{\substack{i+j=n, \\ i,j \ge 1}} \im(\lor \colon R_{i,j} \to R_n).
\end{displaymath}
Essentially, these are the elements of $R_n$ which can be obtained from elements of strictly lower degree using $\lor$. Define the \defn{atomic locus} in $R_n$ by
\begin{displaymath}
\At(R)_n = R_n \setminus \Dec(R)_n.
\end{displaymath}
We regard $\At(R)$ as an object of $\Gr(\cS)$. The construction $\At(-)$ is not functorial for all morphisms in $\Bool(\cS)$, but it is functorial for isomorphisms.

\begin{proposition} \label{prop:atom-pow}
The functors $\Pow$ and $\At$ define quasi-inverse equivalences of groupoids
\begin{displaymath}
\Bool(\cS) \leftrightarrow \Gr(\cS).
\end{displaymath}
\end{proposition}

\begin{proof}
The proposition is easily seen to be true when $\cS$ is the category of sets, using the natural constructions (described in detail below). We use this case, which we refer to as the ``set case,'' to deduce the general case. Note that the functors $\omega_i$ are compatible with all the constructions we have been using, such as $(-)^{[n]}$, $(-)^{(n)}$, $\At$, and $\Pow$.

Suppose $X \in \Gr(\cS)$.  Then $X$ and $\At(\Pow(X))$ are both naturally subobjects of $\Pow(X)$. They coincide after applying each $\omega_i$ by the set case, which implies that they already coincide. Thus there is a unique isomorphism $X \to \At(\Pow(X))$ compatible with the embeddings of each into $\Pow(X)$.

Now suppose $R \in \Bool(\cS)$. Let $X = \At(R)$. If $n \ne m$ then the map $\land \colon X_n \times X_m \to R_{\le \max(n,m)}$ is easily seen to land in $R_0$ after applying each $\omega_i$, and thus it lands in~0 in $\cS$. Thus the map $X_n \times X_m \to R_n \times R_m$ lands in $R_{n,m}$. Similarly, the map $\land \colon X_n^{[2]} \to R_{\le n}$ lands in $R_0$. Suppose $\lambda$ is a partition of $n$, and let $m_i$ be the multiplicity of $i$ in $\lambda$. The above implies we have a map
\begin{displaymath}
X_1^{[m_1]} \times \cdots \times X_n^{[m_n]} \to R_{\lambda} \to R_n,
\end{displaymath}
where the second map is $\lor$. This map is invariant under $\fS_{m_1} \times \cdots \times \fS_{m_n}$, and thus factors through the quotient of the source by this map. The coproduct of these quotients taken over partitions $\lambda$ of $n$ is $\Pow(X)_n$. We have thus defined a map $\Pow(X) \to R$ of ind-objects compatible with degrees. This is algebra isomorphism after applying each $\omega_i$ by the set case, which implies that it is in isomorphism in $\Bool(\cS)$. This completes the proof.
\end{proof}

\subsection{The universal property for $\cY$}

We are now ready to establish the universal property for the category $\cY$. An object $X$ in a lextensive category is called \defn{$\Delta$-complemented} if the diagonal in $X \times X$ admits a complementary subobject. In this case, we can define $X^{[n]}$ for all $n \ge 0$, just as above. We say that $X$ is \defn{finite-like} if $X^{[n]} = \varnothing$ for some $n$, and otherwise say $X$ is \defn{infinite-like}. We say that $X$ is \defn{strictly infinite} if $X \to \bbone$ is a universal epimorphism. See \S \ref{ss:tuples} for details on these concepts.

\begin{proposition} \label{prop:Y-comb}
For any lextensive category $\cS$, we have an equivalence of groupoids
\begin{displaymath}
\LEx^{\oplus}(\cY, \cS) \to \Bool(\cS), \qquad \Psi \mapsto \Psi(\bR).
\end{displaymath}
Moreover, $\Psi \in \LEx^{\oplus}(\cY, \cS)$ is faithful if and only if $\Psi(\Omega)$ is infinite-like\footnote{Since $\Omega$ is $\Delta$-complemented, so is its image, and so infinite-like is defined for it}.
\end{proposition}

We obtain a more explicit result in the case of a Boolean pretopos:

\begin{corollary} \label{cor:Y-comb}
For a Boolean pretopos $\cS$, we have an equivalence of groupoids
\begin{displaymath}
\LEx^{\oplus}(\cY, \cS) \to \Gr(\cS), \qquad \Psi \mapsto \At(\Psi(\bR)).
\end{displaymath}
Let $\Psi \in \LEx^{\oplus}(\cY, \cS)$ and let $X$ be the corresponding graded object. Then $\Psi$ is faithful if and only if $X_1$ is infinite-like, and $\Psi$ is epimorphism-preserving if and only if $X_1$ is strictly infinite and $X_n=\varnothing$ for $n \ge 2$.
\end{corollary}

\begin{proof}
The equivalence follows immediately from Propositions~\ref{prop:atom-pow} and~\ref{prop:Y-comb}, as does the characterization of faithfulness. We explain the final statement. Let $R=\Psi(\bR)$, so that $X=\At(R)$ and $R = \Pow(X)$ by Proposition~\ref{prop:atom-pow}. Suppose $\Psi$ preserves epimorphisms. Since $\lor \colon \Omega^{[n]} \to \Omega^{(n)}$ is an epimorphism in $\cY$, it follows that $\lor \colon R_1^{[n]} \to R_n$ is an epimorphism in $\cS$. Thus for $n \ge 2$, the decomposable locus of $R_n$ is all of $R_n$, which implies that the atomic locus is empty, as required.

Now suppose $X_n = \varnothing$ for $n \ge 2$, so that $R = \Pow(X_1)$. It suffices to show that $\Psi$ takes maps of transitive objects in $\cY$ to epimorphisms. By Corollary~\ref{cor:Y-basic}, it thus suffices to show that $\Psi$ takes basic morphisms of $\cY$ to epimorphisms. We are thus reduced to showing that the maps $X_1^{(\lambda,n)} \to X_1^{(\lambda)}$ and $X_1^{(\lambda,n,m)} \to X_1^{(\lambda,n+m)}$ are epimorphisms. These maps are clearly surjective after applying the fiber functors $\omega_i$, and are thus epimorphisms.
\end{proof}

To prove Proposition~\ref{prop:Y-comb}, we construct the inverse functor. Thus let $\cS$ be a lextensive category and let $R \in \Bool(\cS)$ be given. We construct an additive left-exact functor $\Psi \colon \cY \to \cS$ satisfying $\Psi(\bR) = R$.

Our functor $\Psi$ is defined on transitive objects of $\cY$ by $\Psi(\Omega^{(\lambda)}) = R_{\lambda}$, and then extended additively. We must define $\Psi$ on morphisms, show compatibility with composition, and show left-exactness. It is possible to do all this fairly directly, by describing all morphisms in $\cY$ and constructing the corresponding morphisms on $\Psi$ by hand, but we will take a more conceptual route that reduces the amount of explicit calculation.

We aim to define an object $\uHom(T, R)$ of $\cS$, for $T \in \fB$. We define this object by its functor of points. For an object $U$ of $\cS$, let $\cS_{/U}$ be the category of objects over $U$, which is again lextensive, and put $\bB(U) = \Bool(\cS_{/U})$. We write $(-)_U$ for base change to $U$. We let $T_{\bbone} = T \times \bbone$, which is naturally an object of $\Bool(\cS)$, and let $T_U$ be its base change to $U$. Finally, we put
\begin{displaymath}
\uHom(T, R)(U) = \Hom_{\bB(U)}(T_U, R_U).
\end{displaymath}
Thus $\uHom(T, R)$ is a presheaf of sets on $\cS$.

\begin{lemma}
The functor $\uHom(T, R)$ is representable by an object of $\cS$; more precisely, $\uHom(T^{\lambda}, R)$ is represented by $R_{\lambda}$.
\end{lemma}

\begin{proof}
It suffices to prove representability for $T=T^{\lambda}$. Let $x_1, \ldots, x_r$ be the atoms of $T$. Suppose we have morphism $f \colon T_U \to R_U$. By definition, $T_U$ is $U^{\coprod 2^r}$. The map $f$ is determined by the morphisms $f_i \colon U \to R$ for $1 \le i \le r$ on the atoms. Since $f_i$ respects degrees, it maps into $R_{\lambda_i}$. The condition that $f$ is a map of algebras exactly means that $(f_i, f_j) : U \to R_{\lambda_i} \times R_{\lambda_j}$ maps into $R_{\lambda_i,\lambda_j}$. We thus see that $f$ defines a morphism $U \to R_{\lambda}$. This process can be reversed as well, that is a morphism $U \to R_{\lambda}$ defines a morphism $T_U \to R_U$. We thus have an identification
\begin{displaymath}
\Hom_{\bB(U)}(T_U, R_U) = \Hom_{\cS}(U, R_{\lambda})
\end{displaymath}
naturally in $U$, which completes the proof of representability. It is clear that the presheaf $\uHom(T, R)$ is functorial in $T$, and so the final claim follows.
\end{proof}

The construction defines a functor
\begin{displaymath}
\uHom(-, R) \colon \fB^{\op} \to \cS
\end{displaymath}
We have seen (Proposition~\ref{prop:B-Y}) that $\fB^{\op}$ is equivalent to $\Trans(\cY)$. Thus $\Psi$ can now be defined on transitive objects as the composition
\begin{displaymath}
\Trans(\cY) \to \fB^{\op} \to \cS,
\end{displaymath}
where the first functor is the aforementioned equivalence, and the second is $\uHom(-, R)$. We then extend $\Psi$ additively to general objects. We thus have a well-defined additive functor $\Psi \colon \cY \to \cS$ satisfying $\Psi(\bR) = R$. We now verify left-exactness.

\begin{lemma}
The functor $\Psi$ is left-exact.
\end{lemma}

\begin{proof}
It suffices by Proposition~\ref{prop:lex} to show that $\Psi$ preserves products. One can simply show directly that $R_{\lambda} \times R_{\mu}$ decomposes into a disjoint union of $R_{\nu}$'s in the same way that $\Omega^{(\lambda)} \times \Omega^{(\mu)}$ decomposes into $\Omega^{(\nu)}$'s. We omit the details.
\end{proof}

It is clear that the construction $R \mapsto \Psi$ is functorial for isomorphisms in $R$. It thus defines a functor
\begin{displaymath}
\Bool(\cS) \to \LEx^{\oplus}(\cY, \cS).
\end{displaymath}
One readily verifies that this functor is quasi-inverse to $\Psi \mapsto \Psi(\bR)$. This completes the proof of the equivalence in Proposition~\ref{prop:Y-comb}. The following lemma proves the remaining statement.

\begin{lemma}
Let $\Psi \colon \cY \to \cS$ be an additive left-exact functor. Then $\Psi$ is faithful if and only if $\Psi(\Omega)$ is infinite-like.
\end{lemma}

\begin{proof}
By \cite[Proposition~4.7]{delmap} (or really, a minor variant allowing stabilizer classes), we see that $\Psi$ is faithful if and only if $\Psi$ sends transitive objects of $\cY$ to non-empty objects of $\cS$. Thus if $\Psi$ is faithful then $\Psi(\Omega^{[n]}) = \Psi(\Omega)^{[n]}$ is non-empty for all $n$, which shows that $\Psi(\Omega)$ is infinite-like. Conversely, suppose $\Psi(\Omega)$ is infinite-like, meaning $\Psi(\Omega)^{[n]}$ is non-empty for all $n$. Let $\lambda$ be a composition of $n$. The quotient map $\Omega^{[n]} \to \Omega^{(\lambda)}$ induces a map $\Psi(\Omega)^{[n]} \to \Psi(\Omega^{(\lambda)})$. Since the source is non-empty, so is the target. Thus $\Psi$ sends transitive objects of $\cY$ to non-empty objects, and is therefore faithful.
\end{proof}

\subsection{Numerical conditions} \label{ss:bool-num}

Let $\cT$ be a Karoubian tensor category. Let $\EtAlg(\cT)$ be the category of \'etale algebras in $\cT$. Let $\Et(\cT)$ be the opposite category to $\EtAlg(\cT)$, which we call the category of \'etale schemes; this category is lextensive with complements. For an \'etale algebra $A$, we write $\Sp{A}$ for the corresponding \'etale scheme, and for an \'etale scheme $X$, we write $\cO(X)$ for the corresponding \'etale algebra. If $f \colon Y \to X$ is a map of \'etale schemes, we write $f^* \colon \cO(X) \to \cO(Y)$ for the corresponding algebra homomorphism, and $f_* \colon \cO(Y) \to \cO(X)$ for the dual of $f^*$. Assuming $X$ is non-empty, we say that $f$ is \defn{uniform} of degree $a \in k$ if $f_*(1) = a$; we then write $\udeg{f} = a$. See \S \ref{s:etale} for the above claims and additional background.

Let $\Psi \colon \cY \to \Et(\cT)$ be an additive left-exact functor. Recall that $\mu_t$ is the measure on $\fS$ with parameter $t \in \bZ_p$ (see \S \ref{ss:young-oligo} or \S \ref{ss:symgp}). We say:
\begin{itemize}
\item $\Psi$ is \defn{compatible with finite morphisms} if for any $d$-to-1 morphism $f \colon Y \to X$ of transitive objects in $\cY$ with $\Psi(X) \ne \varnothing$, the morphism $\Psi(f)$ is uniform of degree $d$.
\item $\Psi$ is \defn{compatible with $\mu_t$} if for any morphism $f \colon Y \to X$ of transitive objects in $\cY$ with $\Psi(X) \ne \varnothing$, the morphism $\Psi(f)$ is uniform of degree $\mu_t(f)$.
\end{itemize}
We now aim to characterize the above numerical conditions on $\Psi$ in terms of its corresponding Boolean algebra. Let $R$ be an object of $\Bool(\Et(\cT))$. We consider the following numerical conditions on $R$:
\begin{enumerate}
\item[(A1)] The union map $\lor \colon R_{n,m} \to R_{n+m}$ is uniform of degree $\binom{n+m}{n}$ when $R_{n+m}$ is non-empty.
\item[(A2)] The dimension of $R_n$ is $\binom{t}{n}$.
\end{enumerate}
Here we regard both binomial coefficients as elements of $k$ by reducing modulo $p$. The following proposition provides the characterization we are after:

\begin{proposition} \label{prop:bool-num}
Let $\Psi \colon \cY \to \Et(\cT)$ be an additive left-exact functor, and let $R = \Psi(\bR)$ be the corresponding object of $\Bool(\Et(\cT))$. Then:
\begin{enumerate}
\item $\Psi$ is compatible with finite morphisms if and only if $R$ satisfies (A1).
\item $\Psi$ is compatible with $\mu_t$ if and only if $R$ satisfies (A1) and (A2).
\end{enumerate}
\end{proposition}

\begin{proof}
We break the proof into three steps. We freely use the basic properties of degree stated in Propsoition~\ref{prop:uniform}.

\textit{Step 1.} We establish the forward implications in (a) and (b). If $\Psi$ is compatible with finite morphisms then (A1) holds by applying the compatibility to the rudimentary morphisms of type~1. Similarly, if $\Psi$ is compatible with $\mu_t$ then (A2) also holds by applying the compatibility to rudimentary morphisms of type~2.

\textit{Step 2.} We establish the reverse implication in (a). Thus suppose (A1) holds. Let $\Sigma$ be the set of all finite-to-one morphisms of transitive sets in $\cY$, and let $\Pi \subset \Sigma$ be those $f \colon Y \to X$ for which $\Psi(X) = \varnothing$ or $\Psi(f)$ is uniform of the same degree as $f$. We must show $\Pi = \Sigma$. Of course, $\Pi$ contains all isomorphisms, and assumption (A1) exactly means that $\Pi$ contains the rudimentary maps of type~1. Observe that the square
\begin{displaymath}
\xymatrix{
\Omega^{\lambda \cup (n,m)} \ar[r] \ar[d]_{f'} & \Omega^{(n,m)} \ar[d]^f \\
\Omega^{\lambda \cup (n+m)} \ar[r] & \Omega^{(n+m)} }
\end{displaymath}
is cartesian, where the horizontal maps are the natural projections, $f$ is the rudimentary map of type~1, and $f'$ is the basic map of type~1. Let $d = \binom{n+m}{n}$ be the common degree of $f$ and $f'$. Since $\Psi(f)$ is uniform of degree $d$ and $\Psi(f')$ is a base change of $\Psi(f)$, it follows that $\Psi(f')$ is also uniform of degree $d$. Thus $f' \in \Pi$. We have therefore shown that $\Pi$ contains all basic morphisms of type~1. Now, $\Pi$ is closed under composition, and every morphism in $\Sigma$ is a composition of isomorphisms and basic morphisms of type~1. (Indeed, suppose $f \in \Sigma$. By Corollary~\ref{cor:Y-basic}, $f$ is a composition of isomorphisms and basic morphisms. Since a basic morphism of type~2 is not finite-to-one, it cannot appear in the factorization of $f$.) It follows that $\Pi = \Sigma$, as desired.

\textit{Step 3.} We establish the reverse implication in (b). Thus suppose (A1) and (A2) hold. Let $\Sigma$ be the set of all morphisms of transitive sets in $\cY$, and let $\Pi \subset \Sigma$ be those $f \colon Y \to X$ for which $\Psi(X) = \varnothing$ or $\Psi(f)$ is uniform of degree $\mu_t(f)$. We must once again show $\Pi = \Sigma$. By Step~2, we see that $\Pi$ contains all finite morphisms in $\Sigma$. The assumption (A2) means that $\Pi$ contains all rudimentary morphisms of type~2.

We now show that $f$ contains all basic maps of type~2. Define the \defn{level} of a type~2 basic map to be the size of the set it forgets, e.g., $\Omega^{(n,m)} \to \Omega^{(n)}$ has level $m$. We proceed by induction on level. Thus let $m$ be given, and suppose $\Pi$ contains all type~2 basic maps of level $<m$. We show that $\Pi$ contains the type~2 basic maps of level $m$.

Let $\lambda = (\lambda_1, \ldots, \lambda_r)$ be a composition, and consider the type~2 basic map
\begin{displaymath}
f \colon \Omega^{(\lambda,m)} \to \Omega^{(\lambda)}.
\end{displaymath}
If $\Psi(\Omega^{(\lambda)}) = \varnothing$ then $f \in \Pi$, so suppose this is not the case. Consider the cartesian square
\begin{displaymath}
\xymatrix{
X \ar[r] \ar[d]_{g'} & \Omega^{(m)} \ar[d]^g \\
\Omega^{(\lambda)} \ar[r] & \bbone. }
\end{displaymath}
Thus $X$ consists of all tuples $(A_1, \ldots, A_r, B)$ where the $A_i$ and $B_i$ are subsets of $\Omega$ such that $A_i$ has size $\lambda_i$, $B$ has size $m$, and $A_i$ and $A_j$ are disjoint for $i \ne j$. For a composition $\mu = (\mu_1, \ldots, \mu_r)$, let $X_{\mu}$ be the subset of $X$ where $\vert A_i \cap B \vert = \mu_i$. Thus $X$ is the disjoint union of the $X_{\mu}$'s. Let $g'_{\mu}$ be the restriction of $g'$ to $X_{\mu}$. We have a finite map
\begin{displaymath}
\pi_{\mu} \colon X_{\mu} \to \Omega^{(\lambda, m-\vert \mu \vert)}, \qquad (A_1, \ldots, A_r, B) \mapsto (A_1, \ldots, A_r, C)
\end{displaymath}
where $C = B \setminus (A_1 \cup \cdots \cup A_r)$. Let $h_{\mu} \colon \Omega^{(\lambda, m-\vert \mu \vert)} \to \Omega^{(\lambda)}$ be the projection map. Then $g'_{\mu}$ factors as $h_{\mu} \circ \pi_{\mu}$.

Now, as already noted, the rudimentary map $g$ belongs to $\Pi$. Since $\Pi$ contains all finite maps, we see that $\pi_{\mu}$ belongs to $\Pi$. If $\vert \mu \vert \ne 0$ then $h_{\mu}$ is a type~2 basic map of level $<m$, and thus belongs to $\Pi$ by the inductive hypothesis. When $\mu = (0^r)$ is the zero composition, $g'_{\mu}$ is the map $f$ of interest. Now, since $g \in \Pi$, the map $\Psi(g)$ is uniform of degree $\mu_t(g)$. Thus $\Psi(g')$ is also uniform of this degree. Since $\Psi(X)$ decomposes into the pieces $\Phi(X_{\mu})$ and $g'$ is known to be uniform on all but the $\mu = \varnothing$ piece, it is also uniform on this piece. Moreover, we have
\begin{displaymath}
\deg \Psi(g') = \sum_{\mu} \deg \Psi(g'_{\mu}).
\end{displaymath}
Now, we know $\deg \Psi(g') = \mu_t(g)$, and $\deg \Psi(g'_{\mu}) = \mu_t(g'_{\mu})$ for $\mu \ne \varnothing$. The above equation therefore gives
\begin{displaymath}
\mu_t(g') = \deg \Psi(f) + \sum_{\mu \ne \varnothing} \mu_t(g'_{\mu}).
\end{displaymath}
The measure axiom gives
\begin{displaymath}
\mu_t(g') = \mu_t(f) + \sum_{\mu \ne \varnothing} \mu_t(g'_{\mu}).
\end{displaymath}
We conclude $\deg \Psi(f) = \mu_t(f)$, and so $f \in \Pi$.

We have shown that $\Pi$ contains all basic maps, and so $\Pi = \Sigma$ by Corollary~\ref{cor:Y-basic}.
\end{proof}

\begin{remark}
The argument in Step~3 of the above proof shows that the rudimentary maps are $\Theta$-generators for $\cY$ in the sense of \cite[\S 2.5]{delmap}.
\end{remark}

Suppose now that $\cT$ is a rigid abelian tensor category. In this case, $\Et(\cT)$ is a Boolean pretopos, and so $\Bool(\Et(\cT))$ is equivalent to $\Gr(\Et(\cT))$ (Proposition~\ref{prop:atom-pow}). We now translate the numerical conditions on Boolean algebras to the corresponding graded objects. Let $X$ be an object of $\Gr(\Et(\cT))$, that is, a sequence $(X_n)_{n \ge 1}$ where $X_n$ is an object of $\Et(\cT)$. We consider the following two conditions:
\begin{enumerate}
\item[(B1)] $X_n = \varnothing$ unless $n$ is a power of $p$.
\item[(B2)] We have
\begin{displaymath}
t = \sum_{r \ge 0} p^r \uDim{\cO(X_{p^r})}.
\end{displaymath}
\end{enumerate}
We remind the reader of one point. Let $\fX$ be the Stone space $\Spec(\End_{\cT}(\bone))$. If $Y$ is an \'etale algebra of $\cT$ then its $p$-adic dimension $\uDim{Y}$ is a continuous function $\fX \to \bZ_p$. Thus the equality in (B2) is one of functions on $\fX$, where $t$ denotes the constant function. Of course, if $\End_{\cT}(\bone)$ is a field then $\fX$ is a point and $\uDim{Y}$ is just a $p$-adic integer. The following is the result we are after:

\begin{proposition} \label{prop:young-preT}
Let $\cT$ be a rigid abelian category, let $R$ be an object of $\Bool(\Et(\cT))$, and let $X = \At(R)$ be the corresponding graded object of $\Et(\cT)$. Then
\begin{enumerate}
\item $R$ satisfies (A1) if and only if $X$ satisfies (B1).
\item $R$ satisfies (A1) and (A2) if and only if $X$ satisfies (B1) and (B2).
\end{enumerate}
\end{proposition}

\begin{proof}
(A1) $\Rightarrow$ (B1). Suppose $n$ is not a power of $p$. Write $n=a+b$ where there is no carry when computing the sum in base $p$, meaning $\binom{n}{b}$ is non-zero modulo $p$. By (A1), the map $R_{a,b} \to R_n$ is uniform of non-zero degree, and is therefore an epimorphism. Thus there are no atoms in degree $n$, meaning $X_n = 0$.

(B1) $\Rightarrow$ (A1). Let $a,b \in \bN$ be given, and put $c=a+b$. The result is clear if $c=0$, so suppose $c>0$. We have
\begin{displaymath}
R_c = \coprod_{c = \ell_0+p \ell_1+\cdots+p^r \ell_r} (X_1^{(\ell_0)} \times \cdots \times X_{p^r}^{(\ell_r)})
\end{displaymath}
where $r$ and the $\ell_i$'s vary over non-negative integers with $\ell_r \ne 0$. Fix a choice $\ul{\ell}=(\ell_0, \ldots, \ell_r)$, let $R_c(\ul{\ell})$ be the corresponding summand, and let $R_{a,b}(\ul{\ell})$ be its inverse image in $R_{a,b}$. Let $S(\ul{\ell})$ be the set of tuples $\ul{m}=(m_0, \ldots, m_r)$ where $m_i \le \ell_i$ and $a = m_0 + pm_1 + \cdots + p^r m_r$. We have
\begin{displaymath}
R_{a,b}(\ul{\ell}) = \coprod_{\ul{m} \in S(\ul{\ell})} (X_1^{(m_0,n_0)} \times \cdots \times X_{p^r}^{(m_r,n_r)})
\end{displaymath}
where $n_i=\ell_i-m_i$. The map $R_{a,b}(\ul{\ell}) \to R_c(\ul{\ell})$ is induced from the disjoint union maps $X_i^{(m,n)} \to X_i^{(m+n)}$ on each factor. For any \'etale scheme $Y$, the map $Y^{(m,n)} \to Y^{(m+n)}$ is uniform of degree $\binom{n+m}{n}$. We thus see that $R_{a,b}(\ul{\ell}) \to R_c(\ul{\ell})$ is uniform of degree
\begin{displaymath}
\sum_{\ul{m} \in S(\ul{\ell})} \binom{\ell_0}{m_0} \cdots \binom{\ell_r}{m_r}.
\end{displaymath}
This is the coefficient of $x^a$ in
\begin{displaymath}
(1+x)^{\ell_0} (1+x^p)^{\ell_1} \cdots (1+x^{p^r})^{\ell_r} = (1+x)^c,
\end{displaymath}
and thus equal to $\binom{c}{a}$. We thus see that $R_{a,b} \to R_c$ is uniform of degree $\binom{c}{a}$ for any $a,b \in \bN$, as required.

Now suppose (B1) holds. We show that (A2) and (B2) are equivalent. Put $d_r = \uDim{\cO(X_{p^r})}$. Note that the categorical dimension of $X_{p^r}^{(\ell)}$ is $\binom{d_r}{\ell}$, considered as an element of $\End_{\cT}(\bone)$, i.e, a function $\fX \to k$. Using the decomposition of $R_c$ above, we find
\begin{displaymath}
\udim{R_c} = \sum_{c=\ell_0+p\ell_1+\cdots+p^r \ell_r} \binom{d_0}{\ell_0} \cdots \binom{d_r}{\ell_r}.
\end{displaymath}
Multiply by $x^c$ and sum over $c \in \bN$, where $x$ is an indeterminate. We find
\begin{displaymath}
\sum_{c \ge 0} (\udim{R_c}) x^c = \prod_{i \ge 0} (1+x^{p^i})^{d_i} = (1+x)^{\sum_{i \ge 0} p^i d_i}.
\end{displaymath}
If (A2) holds then the left side is $(1+x)^t$, and so, equating exponents gives (B2). If (B2) holds, then the right side is $(1+x)^t$, and so, equating coefficients gives (A2).
\end{proof}

\subsection{The universal properties} \label{ss:y-univ}

Before getting to our main results, we make some general comments. Every object $X \in \cY$ defines an object $[X]$ in $\uPerm_t$, which naturally has the structure of an \'etale algebra. Thus if $\Phi \colon \uPerm_t \to \cT$ is a tensor functor then $\Phi([X])$ is an \'etale algebra of $\cT$. We thus have a functor
\begin{displaymath}
\hat{\Phi} \colon \cY \to \Et(\cT), \qquad X \mapsto \Sp{\Phi([X])}
\end{displaymath}
which is easily seen to be additive, left-exact, and compatible with $\mu_t$. Similarly, each such $X$ defines an object $k[X]$ in $\Perm_{\infty}$, which naturally has the structure of a non-unital Frobenius algebra (see \S \ref{ss:Frob}). Thus if $\Phi \colon \Perm_{\infty} \to \cT$ is a tensor functor with $\cT$ rigid then $\Phi(k[X])$ is an \'etale algebra in $\cT$ by Proposition~\ref{prop:Frob-unit}. We thus again have a functor
\begin{displaymath}
\hat{\Phi} \colon \cY \to \Et(\cT), \qquad X \mapsto \Sp{\Phi(k[X])}
\end{displaymath}
that is additive, left-exact, and compatible with finite morphisms; see \S \ref{ss:Perm-univ} for details.

For a tensor category $\cT$, define $\Bool_{\rm fin}(\Et(\cT))$, resp.\ $\Bool_t(\Et(\cT))$, to be the full subcategory of $\Bool(\Et(\cT))$ spanned by those algebras satisfying (A1), resp., (A1) and (A2). The following theorem is the main result of \S \ref{s:young}.

\begin{theorem} \label{thm:Yt-univ}
Let $\cT$ be a Karoubian tensor category. We have the following:
\begin{enumerate}
\item The functor
\begin{displaymath}
\Fun^{\otimes}(\uYoung_t, \cT) \to \Bool_t(\Et(\cT)), \qquad
\Phi \mapsto \hat{\Phi}(\bR).
\end{displaymath}
is an equivalence of groupoids. Moreover, $\Phi \in \Fun^{\otimes}(\uYoung_t, \cT)$ is faithful if and only if $\Phi(\bV) \in \EtAlg(\cT)$ is infinite-like.
\item Assuming $\cT$ is rigid, the functor
\begin{displaymath}
\Fun^{\otimes}(\Young_{\infty}, \cT) \to \Bool_{\rm fin}(\Et(\cT)), \qquad
\Phi \mapsto \hat{\Phi}(\bR).
\end{displaymath}
is an equivalence of groupoids.
\end{enumerate}
\end{theorem}

\begin{proof}
(a) By Proposition~\ref{prop:oligo-univ}, the construction $\Phi \mapsto \hat{\Phi}$ defines an equivalence of groupoids between $\Fun^{\otimes}(\uYoung_t, \cT)$ and the category of additive left-exact functors $\cY \to \Et(\cT)$ compatible with $\mu_t$. By Propositions~\ref{prop:Y-comb} and~\ref{prop:bool-num}, the latter groupoid is equivalent to $\Bool_t(\Et(\cT))$.

As to the faithfulness statement, Proposition~\ref{prop:oligo-univ} shows that $\Phi$ is faithful if and only if $\hat{\Phi}$ sends transitive objects of $\cY$ to non-empty objects of $\bV$. If $\Phi$ is faithful then $\hat{\Phi}(\Omega)^{[n]}$ is the image of $\Omega^{[n]}$ and thus non-empty for all $n$, and so $\Phi(\bV)$ is infinite-like. Conversely, suppose $\Phi(\bV)$ is infinite-like. For any partition $\lambda$ of $n$ there is a map $\Omega^{[n]} \to \Omega^{(\lambda)}$, and thus a map $\hat{\Phi}(\Omega)^{[n]} \to \hat{\Phi}(\Omega^{(\lambda)})$. Since the source is non-empty, so is the target, and so $\Phi$ is faithful. (We note that $\bV$ is the \'etale algebra corresponding to $\Omega$.)

(b) By Proposition~\ref{prop:Perm-univ}, the construction $\Phi \mapsto \hat{\Phi}$ defines an equivalence of groupoids between $\Fun^{\otimes}(\Young_{\infty}, \cT)$ and the category of additive left-exact functors $\cY \to \Et(\cT)$ compatible with finite morphisms. By Propositions~\ref{prop:Y-comb} and~\ref{prop:bool-num}, the latter groupoid is equivalent to $\Bool_{\rm fin}(\Et(\cT))$.
\end{proof}

Suppose now that $\cT$ is rigid abelian. Define $\Gr_{\rm fin}(\Et(\cT))$, resp.\ $\Gr_t(\Et(\cT))$, to be the full subcategory of $\Gr(\Et(\cT))$ spanned by those objects satisfying (B1), resp.\ (B1) and (B2).

\begin{corollary} \label{cor:Yt-univ}
Let $\cT$ be a rigid abelian tensor category. We have the following:
\begin{enumerate}
\item The functor
\begin{displaymath}
\Fun^{\otimes}(\uYoung_t, \cT) \to \Gr_t(\Et(\cT)), \qquad
\Phi \mapsto \At(\hat{\Phi}(\bR)).
\end{displaymath}
is an equivalence of groupoids. Moreover, $\Phi \in \Fun^{\otimes}(\uYoung_t, \cT)$ is faithful if and only if $\Phi(\bV) \in \EtAlg(\cT)$ is infinite-like.
\item The functor
\begin{displaymath}
\Fun^{\otimes}(\Young_{\infty}, \cT) \to \Gr_{\rm fin}(\Et(\cT)), \qquad
\Phi \mapsto \At(\hat{\Phi}(\bR)).
\end{displaymath}
is an equivalence of groupoids.
\end{enumerate}
\end{corollary}

\begin{proof}
By Proposition~\ref{prop:atom-pow}, we have an equivalence of groupoids $\Bool(\Et(\cT)) = \Gr(\Et(\cT))$. By Proposition~\ref{prop:young-preT}, this equivalence matches $\Bool_{\ast}(\Et(\cT))$ with $\Gr_{\ast}(\Et(\cT))$, where $\ast \in \{ t, {\rm fin} \}$. Thus the result follows from Theorem~\ref{thm:Yt-univ}.
\end{proof}

\begin{example} \label{ex:young-sum}
Let $\cT$ be a tensor category, let $R \in \Bool_t(\Et(\cT))$ and let $S \in \Bool_u(\Et(\cT))$. One can then show that $R \times S$ belongs to $\Bool_{t+s}(\Et(\cT))$. This provides a natural tensor functor $\uYoung_{t+u} \to \uYoung_t \boxtimes \uYoung_u$.
\end{example}

\begin{example} \label{ex:young-regrade}
Let $\cT$ be a tensor category and let $R \in \Bool_t(\Et(\cT))$. Let $R(p)$ be the regrade of $R$, where $R(p)_{pn} = R_{n}$ and $R(p)_{j} = \emptyset$ if $p \nmid j$. One can show $R(p) \in \Bool_{pt}(\Et(\cT))$. This provides a natural tensor functor $\uYoung_{pt} \to \uYoung_t$.  These interpolate functors $\text{Young}_{pn} \to \text{Young}_n$  in the finite rank setting coming from the Brauer construction that was defined by Erdmann in \cite{Erdmann} and further studied by Gill in \cite{GillTensor} and \cite{GillYoung}.
\end{example}

\section{The universal property of \texorpdfstring{$\Rep(\fS)$}{Rep(S)}} \label{s:Sinf}

\subsection{Statement of results}

We fix a rigid abelian tensor category $\cT$ for the duration of \S \ref{s:Sinf}. Recall that an \'etale algebra $E$ in $\cT$ is \defn{strictly infinite} if the unit $\bone \to E^{[n]}$ is injective for all $n$; if $\End_{\cT}(\bone)$ is a field, this simply means that $E^{[n]}$ is non-zero for all $n$. Recall that $\VV$ is the permutation representation of $\fS$ with basis $\{e_i\}_{i \ge 1}$. This is naturally a non-unital algebra in $\Rep(\fS)$, by declaring the $e_i$ to be orthogonal idempotents. The purpose of this section is to prove the following theorem, which establishes a universal property for $\Rep(\fS)$. It is a more precise version of Theorem~\ref{mainthm:Sinf}.

\begin{theorem} \label{thm:Sinf}
We have an equivalence of groupoids
\begin{displaymath}
\Fun_{\rm ex}^{\otimes}(\Rep(\fS), \cT) \to \{ \text{strictly infinite \'etale algebras in $\cT$} \}
\end{displaymath}
given by $\Phi \mapsto \Phi(\VV)$.
\end{theorem}

\begin{example}
We have already constructed an exact tensor functor
\begin{displaymath}
\pi \colon \Rep(\fS) \to \uRep(\fS_t), \qquad \VV \mapsto \bV
\end{displaymath}
in Proposition~\ref{prop:Sinf-to-St}. This functor can also be obtained from Theorem~\ref{thm:Sinf}.
\end{example}

\begin{remark}
It is crucial in Theorem~\ref{thm:Sinf} that the target category $\cT$ is rigid. Indeed, the identity functor $\Phi \colon \Rep(\fS) \to \Rep(\fS)$ is an exact tensor functor, but $\Phi(\VV)$ is not an \'etale algebra; it is not even rigid or unital.
\end{remark}

\subsection{Initial observations}

We now make some initial observations and reductions. A tensor functor $\Phi \colon \Rep(\fS) \to \cT$ induces an additive left-exact functor $\hat{\Phi} \colon \cY \to \Et(\cT)$, as in \S \ref{ss:y-univ}. In particular $\Phi(\VV)$ is an \'etale algebra; the key point here is Proposition~\ref{prop:Frob-unit}. The next lemma implies that the functor appearing in Theorem~\ref{thm:Sinf} is well-defined.

\begin{lemma} \label{lem:Sinf-Y-exact}
Let $\Phi \colon \Rep(\fS) \to \cT$ be an exact tensor functor. Then the functor $\hat{\Phi} \colon \cY \to \Et(\cT)$ is epimorphism preserving. In particular, $\Phi(\VV)$ is a strictly infinite \'etale algebra.
\end{lemma}

\begin{proof}
If $f \colon Y \to X$ is an epimorphism in $\cY$ then the associated map $f_* \colon k[Y] \to k[X]$ in $\Rep(\fS)$ is surjective, and so $\Phi(f_*)$ is surjective in $\cT$, and so the dual is an injective map of \'etale algebras, and thus a monomorphism in the category $\EtAlg(\cT)$. It follows that the map $\hat{\Phi}(f)$ is an epimorphism in $\Et(\cT)$, as required. Now, let $X = \hat{\Phi}(\Omega)$. Since $\Omega^{[n]} \to \bbone$ is an epimorphism in $\cY$, it follows that $X^{[n]} \to \bbone$ is an epimorphism in $\Et(\cT)$. Thus $X$ is a strictly infinite object of $\Et(\cT)$, and so $\cO(X) = \Phi(\VV)$ is a strictly infinite \'etale algebra.
\end{proof}

The next lemma shows that the functor in Theorem~\ref{thm:Sinf} is fully faithful, and thus reduces us to proving essential surjectivity, which will take the remainder of \S \ref{s:Sinf}.

\begin{lemma} \label{lem:Sinf-Y-exact-2}
We have a commutative square of groupoids
\begin{displaymath}
\xymatrix{
\Fun^{\otimes}_{\rm ex}(\Rep(\fS), \cT) \ar[r] \ar[d] &
\Fun^{\otimes}(\Young_{\infty}, \cT) \ar[d] \\
\Et(\cT) \ar[r] & \Gr_{\rm fin}(\Et(\cT)) }
\end{displaymath}
where the top map is restriction, the left map is the functor in Theorem~\ref{thm:Sinf} (followed by $\Sp$), the right map is the equivalence of Corollary~\ref{cor:Yt-univ}, and the bottom functor takes $X \in \Et(\cT)$ to the graded object that is $X$ in degree~1, and $\varnothing$ in other degrees. In particular, the functor in Theorem~\ref{thm:Sinf} is fully faithful.
\end{lemma}

\begin{proof}
Let $\Phi \colon \Rep(\fS) \to \cT$ be an exact tensor functor. By Lemma~\ref{lem:Sinf-Y-exact}, the functor $\hat{\Phi} \colon \cY \to \Et(\cT)$ is epimorphism preserving. Thus the associated object $\At(\hat{\Phi}(\bR))$ of $\Gr_{\rm inf}(\Et(\cT))$ is concentrated in degree~1 by Corollary~\ref{cor:Y-comb}. It thus follows that the diagram commutes. The top functor is fully faithful (Corollary~\ref{cor:Sinf-Young-ff}), the bottom functor is fully faithful (obvious), and the right functor is fully faithful (Corollary~\ref{cor:Yt-univ}). Thus the left functor is fully faithful.
\end{proof}

\subsection{$\FI^{\op}$-spaces}

Let $\cS$ be a lextensive category, and let $\FI$ be the category of finite sets and injections, as in \S \ref{ss:fi}. An \defn{$\FI^{\op}$-space} valued in $\cS$ is a functor $\XX \colon \FI^{\op} \to \cS$. Fix such an object. We define $r$th \defn{shift} of $\XX$, denoted $\Sigma^r \XX$, to be the $\FI^{\op}$-space given by $(\Sigma^r{\XX})(S) = \XX(S \sqcup [r])$, with natural transition maps. We note that $\Sigma^r$ is indeed the $r$-fold iterate of $\Sigma = \Sigma^1$.

We define the $r$th \defn{co-shift} of $\XX$, denoted $\Pi^r \XX$, to be the following $\FI^{\op}$-space. For a finite set $S$, we put
\begin{displaymath}
(\Pi^r \XX)(S) = \coprod_{\alpha \colon [r] \dashrightarrow S} \XX(S \setminus \im{\alpha}),
\end{displaymath}
where $\alpha$ varies over partial injections\footnote{A \defn{partial injection} $A \dashrightarrow B$ is a pair $(A_0, \alpha)$ where $A_0$ is a subset of $A$ and $\alpha \colon A_0 \to B$ is an injection.}. For an injection $f \colon S \to T$, we define $f^* \colon (\Pi^r \XX)(T) \to (\Pi^r \XX)(S)$ as follows. Let $\alpha \colon [r] \dashrightarrow T$ be given with domain $E \subset [r]$. Let $F = \alpha^{-1}(\im(f))$, and let $\beta \colon F \to S$ be the map with $\alpha \vert_F = f \circ \beta$. We regard $\beta$ as a partial injection $[r] \dashrightarrow S$. Note that $f$ restricts to an injection $g \colon S \setminus \im{\beta} \to T \setminus \im{\alpha}$. We define $f^* \colon \XX(T \setminus \im{\alpha}) \to \XX(S \setminus \im{\beta})$ to be the map $g^*$. We note that $\Pi = \Pi^1$ is given by
\begin{displaymath}
(\Pi \XX)(S) = \XX(S) \sqcup \coprod_{a \in S} \XX(S \setminus a),
\end{displaymath}
and that $\Pi^r$ is indeed the $r$-fold iterate of $\Pi$.

Before continuing, we observe an elementary set-theoretic lemma.

\begin{lemma} \label{lem:FI-space}
Let $X$ be a set, let $S$ be a finite set, and let $r \in \bN$. We have a natural bijection
\begin{displaymath}
X^{[r]} \times \Inj(S, X) \to \coprod_{\alpha \colon [r] \dashrightarrow S} \Inj((S \setminus \im{\alpha}) \sqcup [r], X)
\end{displaymath}
where $\alpha$ varies over partial injections. Precisely, this bijection is natural with respect to injections in $S$ and $X$.
\end{lemma}

\begin{proof}
Let $(x_i)_{i \in [r]}$ be an element of $X^{[r]}$ and let $(y_j)_{j \in S}$ be an element of $\Inj(S, X)$. Let $T \subset S$ be the set of indices $j$ such that $y_j$ is equal to some $x_i$, and let $\alpha \colon [r] \dashrightarrow S$ be the partial injection with image $T$ such that $x_i = y_{\alpha(i)}$. Then $(x_i)_{i \in [r]}$ and the $(y_j)_{j \in S \setminus T}$ define an element of the right side, and this is how the bijection is defined. We leave the details to the reader.
\end{proof}

Now, suppose $X \in \cS$ is $\Delta$-complemented, meaning that the diagonal in $X \times X$ admits a complementary subobject $X^{[2]}$. We then have an $\FI^{\op}$-space given by $\XX([n]) = X^{[n]}$. More canonically, $\XX(S) = \Inj(S, X)$. We require the following result about this space.

\begin{proposition} \label{prop:FI-space}
We have a natural isomorphism of $\cS$-valued $\FI^{\op}$-spaces
\begin{displaymath}
X^{[r]} \times \XX = \Pi^r \Sigma^r \XX.
\end{displaymath}
\end{proposition}

\begin{proof}
Let $\Omega$ be the set on which $\fS$ acts. Let $\YY$ be the set-valued $\FI^{\op}$-space given by $\YY(S) = \Inj(S, \Omega)$. We have
\begin{displaymath}
(\Omega^{[r]} \times \YY)(S) = \Omega^{[r]} \times \Inj(S, \Omega)
\end{displaymath}
and
\begin{displaymath}
(\Pi^r \Sigma^r \YY)(S) = \coprod_{\alpha \colon [r] \dashrightarrow S} \Inj((S \setminus \im(\alpha)) \sqcup [r], \Omega)
\end{displaymath}
where $\alpha$ varies over partial injections. Lemma~\ref{lem:FI-space} thus provides a natural isomorphism of $\FI^{\op}$-spaces
\begin{equation} \label{eq:FI-space}
\Omega^{[r]} \times \YY \to \Pi^r \Sigma^r \YY.
\end{equation}
Since this isomorphism is natural for bijections in $\Omega$, it is $\fS$-equivariant. In other words, it is an isomorphism of $\FI^{\op}$-spaces valued in the category of $\fS$-sets.

In fact, we can be more precise. Let $\sE$ be the stabilizer class of $\fS$ consisting of conjugates of the subgroups $\fS(n)$, and consider the category $\bS(\fS, \sE)$ of finitary $\sE$-smooth $\fS$-sets. The transitive objects in this category are exactly the sets $\Omega^{[n]}$ with $n \ge 0$. We thus see that $\YY$ is in fact an $\FI^{\op}$-space valued in $\bS(\fS, \sE)$. The category $\bS(\fS, \sE)$ has an important mapping property: the functor
\begin{displaymath}
\LEx^{\oplus}(\bS(\fS, \sE), \cS) \to \{ \text{$\Delta$-complemented objects in $\cS$} \}, \qquad \Psi \mapsto \Psi(\Omega)
\end{displaymath}
is an equivalence of groupoids (Proposition~\ref{prop:Sym-E-univ}). We thus see that there is an additive left-exact functor $\Psi \colon \bS(\fS, \sE) \to \cS$ with $\Psi(\Omega) = X$. The functor $\Psi$ induces a functor on $\FI^{\op}$-spaces and is compatible with the shift and co-shift operations. We have $\XX = \Psi(\YY)$, and so applying $\Psi$ to the isomorphism \eqref{eq:FI-space} gives the desired result.
\end{proof}

\subsection{$\FI$-modules}

Let $M$ be an $\FI$-module (see \S \ref{ss:fi}). We define the $r$-fold \defn{shift} of $M$, denoted $\Sigma^r{M}$, to be the $\FI$-module $(\Sigma^r{M})(S) = M(S \sqcup [r])$. We define the $r$-fold \defn{co-shift} of $M$, denoted $\Pi^r M$, by
\begin{displaymath}
(\Pi^r M)(S) = \bigoplus_{\alpha \colon [r] \dashrightarrow S} M(S \setminus \im{\alpha}),
\end{displaymath}
where the sum is over partial injections. The transition maps in the co-shift are defined similarly to the $\FI^{\op}$-space case. As in that case, $\Sigma^r$ and $\Pi^r$ are the $r$-fold iterates of $\Sigma = \Sigma^1$ and $\Pi = \Pi^1$. It is well-known\footnote{Let $\Pi'$ be the right-adjoint to $\Sigma$, which exists by the adjoint functor theorem. Then $(\Pi' M)_n = \Hom_{\FI}(P_n, \Pi' M) = \Hom_{\FI}(\Sigma P_n, M)$. A simple calculation shows $\Sigma(P_n) = P_n \oplus P_{n-1}^{\oplus n}$. Thus $(\Pi' M)_n = M_n \oplus M_{n-1}^{\oplus n} = (\Pi M)_n$ as vector spaces, and one verifies that this gives an $\FI$-module isomorphism.} that $\Sigma$ is left-adjoint to $\Pi$.

Let $\cT$ be a $k$-linear abelian category. A \defn{$\cT$-valued $\FI$-module} is a functor $\EE \colon \FI \to \cT$. The plain term ``$\FI$-module'' will always mean $\FI$-module valued in vector spaces. Let $\EE$ be a $\cT$-valued $\FI$-module. There is then a left-exact functor
\begin{displaymath}
\Hom_{\FI}(-, \EE) \colon \Mod_{\FI}^{\op} \to \cT, \qquad P_n \mapsto \EE_n,
\end{displaymath}
where here $\Mod_{\FI}$ is the category of finitely generated $\FI$-modules, and $P_n$ is the projective $\FI$-module represented by $[n]$. The shift and co-shift operations are defined analogously on $\cT$-valued $\FI$-modules. The adjunction still holds in the following form: for $M \in \Mod_{\FI}$ and a $\cT$-valued $\FI$-module $\EE$, we have a natural isomorphism
\begin{displaymath}
\Hom_{\FI}(\Sigma M, \EE) = \Hom_{\FI}(M, \Pi{\EE})
\end{displaymath}
in the category $\cT$. One can deduce this from the ordinary $\FI$-module case by appealing to the Freyd--Mitchell embedding theorem.

Suppose now that $\cT$ is an abelian tensor category. Consider a functor $\EE \colon \FI \to \EtAlg(\cT)$. Thus $\EE$ is a $\cT$-valued $\FI$-module such that each $\EE(S)$ has the structure of an \'etale algebra, and the transition maps are algebra homomorphisms. It is clear that shifting preserves such objects. It is also true for co-shift: one gives $\Pi^r{\EE}$ the obvious algebra structure (the direct sum is interpreted as a product of algebras), and then verifies that the transition maps are algebra homomorphisms. Of course, $\Sp(\EE)$ is an $\FI^{\op}$-space valued in $\Et(\cT)$. One verifies that $\EE \mapsto \Sp(\EE)$ is compatible with shift and co-shift.

\subsection{The key result}

Let $E$ be an \'etale algebra in $\cT$. We have a natural functor $\EE \colon \FI \to \EtAlg(\cT)$ given by $\EE([n]) = E^{[n]}$. The following is the key result we need:

\begin{proposition} \label{prop:key}
Suppose $E$ is strictly infinite. Then the functor
\begin{displaymath}
\Hom_{\FI}(-, \EE) \colon \Mod_{\FI}^{\op} \to \cT
\end{displaymath}
is exact and kills torsion $\FI$-modules.
\end{proposition}

\begin{proof}
We proceed in several steps.

\textit{Step 1.} For $r \in \bN$, we claim that there is a natural isomorphism
\begin{displaymath}
E^{[r]} \otimes \Hom_{\FI}(M, \EE) = \Hom_{\FI}(\Sigma^r M, \Sigma^r \EE)
\end{displaymath}
where $M$ is an $\FI$-module. By the adjunction between shift and co-shift, we have
\begin{displaymath}
\Hom_{\FI}(\Sigma^r M, \Sigma^r \EE) = \Hom_{\FI}(M, \Pi^r \Sigma^r \EE).
\end{displaymath}
It is therefore enough to construct an isomorphism of $\cT$-valued $\FI$-modules
\begin{displaymath}
E^{[r]} \otimes \EE = \Pi^r \Sigma^r \EE.
\end{displaymath}
Both sides are functors $\FI \to \EtAlg(\cT)$. Proposition~\ref{prop:FI-space} provides an isomorphism between the associated $\FI^{\op}$-spaces valued in $\Et(\cT)$, and so the claim follows.

\textit{Step 2.} The functor $\Mod_{\FI} \to \Rep(\fS_n)$ given by evaluating on the finite set $n$ has a left adjoint $\cI_n$. From the perspective of $\AA$-modules (see \S \ref{ss:fi}), we have $\cI_n(V) = \AA \otimes V$. We say that an $\FI$-module is \defn{induced} if it belongs to the essential image of $\cI_n$ (for some $n$), and \defn{semi-induced} if it admits a finite filtration whose graded pieces are induced. 

We claim that $\Ext^i_{\FI}(M, \Sigma^r{\EE}) = 0$ for $r \ge 0$ and $i>0$ when $M$ is a semi-induced $\FI$-module. By d\'evissage, we immediately reduce to the case where $M=\cI_n(V)$. We have
\begin{displaymath}
\Ext^i_{\FI}(\cI_n(V), \Sigma^r{\EE}) = \Ext^i_{\fS_n}(V, E^{[n+r]}) = \Ext^i_{\fS_m}(W, E^{[m]}),
\end{displaymath}
where $m = n+r$ and $W$ is the induction of $V$ from $\fS_n$ to $\fS_m$; in the first step, we used adjunction for $\cI$, and in the second Shaprio's lemma. Now, $E^{(m)} \to E^{[m]}$ is an $\fS_m$-torsor (Proposition~\ref{prop:et-torsor}). Precisely, we can find a faithfully flat map $E^{(m)} \to R$, for some \'etale algebra $R$ in $\cT$, such that $R \otimes_{E^{(m)}} E^{[m]} = R \otimes \cO(\fS_m)$, where the isomorphism holds as $\fS_m$-equivariant $R$-algebras. We thus find
\begin{displaymath}
R \otimes_{E^{(m)}} \Ext^i_{\fS_m}(W, E^{[m]}) =
R \otimes \Ext^i_{\fS_m}(W, \cO(\fS_m)) = 0.
\end{displaymath}
We thus find that $\Ext^i_{\fS_m}(W, E^{[m]})$ vanishes, as required.

\textit{Step 3.} We claim that $\Ext^i_{\FI}(M, \EE)=0$ for $i>0$ and any finitely generated $\FI$-module $M$. An important theorem of Nagpal \cite{nagpal} states that $\Sigma^r M$ is semi-induced for all sufficiently large $r$. Fix such $r$. We thus have
\begin{displaymath}
E^{[r]} \otimes \Ext^i_{\FI}(M, \EE) = \Ext^i_{\FI}(\Sigma^r M, \Sigma^r \EE) = 0.
\end{displaymath}
In the first step, we used the derived version of the isomorphism in Step~1 (which follows easily from the underived version), and in the second we used the vanishing from Step~2. Since $E$ is strictly infinite, the unit $\bone \to E^{[r]}$ is faithfully flat (Proposition~\ref{prop:et-faithful}), and so the claim follows. This proves that $\Hom_{\FI}(-, \EE)$ is exact.

\textit{Step 4.} We finally show that the functor kills torsion. Let $M$ be a finitely generated torsion $\FI$-module. Then $\Sigma^r{M} = 0$ for $r$ sufficiently large. Thus, by Step~1, we have $E^{[r]} \otimes \Hom_{\FI}(M, \EE) = 0$. As above, $\bone \to E^{[r]}$ is faithful flat, and so $\Hom_{\FI}(M, \EE) = 0$.
\end{proof}

\begin{remark}
If $\cT=\Vec$ and $E=k^n$ then $\EE$ is the principal injective $\FI$-module $\EE(S) = k[\Inj(S, [n])]^*$. Thus, in this case, $\Hom_{\FI}(-, \EE)$ is exact as well. This observation is what suggested to us that Proposition~\ref{prop:key} should be true.
\end{remark}

\subsection{Completion of proof}

Let $E$ be a strictly infinite \'etale algebra in $\cT$. We produce an exact tensor functor $\Phi \colon \Rep(\fS) \to \cT$ such that $\Phi(\VV) = E$. This will complete the proof of Theorem~\ref{thm:Sinf}.

Let $\EE$ be the $\cT$-valued $\FI$-module given by $\EE([n]) = E^{[n]}$. Define
\begin{displaymath}
\tilde{\Phi} \colon \Mod_{\FI} \to \cT, \qquad M \mapsto \Hom_{\FI}(M, \EE)^*.
\end{displaymath}
We have seen that $\tilde{\Phi}$ is exact and kills the torsion category (Proposition~\ref{prop:key}). Thus, by Proposition~\ref{prop:FI-S}, it induces an exact functor
\begin{displaymath}
\Phi \colon \Rep(\fS) \to \cT.
\end{displaymath}
We have
\begin{displaymath}
\Phi(\MM^{\lambda})
= \Hom_{\FI}(\tilde{\MM}^{\lambda}, \EE)^*
= \Hom_{\fS_n}(M^{\lambda}, E^{[n]})^*
= E^{(\lambda)},
\end{displaymath}
where $\lambda$ is a partition of $n$. The final identification above uses the canonical self-duality on the \'etale algebra $E^{(\lambda)}$. In particular, this shows that $\Phi(\VV) = E$ and, more generally, $\Phi(\VV^{\otimes r}) = E^{\otimes r}$. It thus follows that the restriction of $\Phi$ to $\Ten_{\infty}$ carries a natural tensor structure\footnote{Of course, this requires additional care with morphisms; we omit the details.}; recall that $\Ten_{\infty}$ is the full subcategory of $\Rep(\fS)$ spanned by direct sums of tensor powers of $\VV$. Thus by the $\Ten_{\infty}$ version of Corollary~\ref{cor:Sinf-Young-ff} (discussed in Remark~\ref{rmk:Ten-inf}), this tensor structure promotes uniquely to one on $\Phi$. This completes the proof.

\section{The main theorems} \label{s:main}

\subsection{The universal property}

Let $\cT$ be a rigid abelian tensor category. We now prove Theorem~\ref{mainthm}:

\begin{theorem} \label{thm:St}
We have an equivalence of groupoids
\begin{displaymath}
\Fun_{\rm ex}^{\otimes}(\uRep(\fS_t), \cT) \to \{ \text{strictly infinite \'etale algebras in $\cT$ of $p$-adic dimension $t$} \}
\end{displaymath}
given by $\Phi \mapsto \Phi(\bV)$.
\end{theorem}

\begin{proof}
From Theorem~\ref{thm:pushout}, the square
\begin{displaymath}
\xymatrix{
\Fun^{\otimes}_{\rm ex}(\uRep(\fS_t), \cT) \ar[r] \ar[d] & \Fun^{\otimes}_{\rm ex}(\Rep(\fS), \cT) \ar[d] \\
\Fun^{\otimes}(\uYoung_t, \cT) \ar[r] & \Fun^{\otimes}(\Young_{\infty}, \cT) }
\end{displaymath}
is 2-cartesian. It follows that the corresponding square of groupoids is also 2-cartesian. Applying the universal properties for $\Rep(\fS)$, $\uYoung_t$, and $\Young_{\infty}$ (Theorem~\ref{thm:Sinf} and Corollary~\ref{cor:Yt-univ}), we thus see that the square of groupoids
\begin{displaymath}
\xymatrix{
\Fun^{\otimes}_{\rm ex}(\uRep(\fS_t), \cT) \ar[r] \ar[d] &
\{ \text{strictly infinite $A$} \} \ar[d] \\
\{ \text{sequences $(A_{p^n})_{n \ge 0}$ with $t = \sum_{n \ge 0} p^n \uDim{A_{p^n}}$} \} \ar[r] &
\{ \text{sequences $(A_{p^n})_{n \ge 0}$} \} }
\end{displaymath}
is 2-cartesian. Here $A$ and $A_{p^n}$ are \'etale algebras in $\cT$, the bottom map is the obvious inclusion, and the right map takes $A$ to the sequence with $A_1=A$ and $A_{p^n} = 0$ for $n \ge 1$ (see Lemma~\ref{lem:Sinf-Y-exact-2}). The result thus follows.
\end{proof}

\subsection{An application} \label{ss:ssfib}

Suppose $k$ is perfect. We now give an interesting application of the mapping property. Let $\Sigma$ be the set of values $a \in \bZ_p$ for which there exists a semi-simple pre-Tannakian category $\cT$ and an \'etale algebra $A \in \cT$ of $p$-adic dimension $a$. We first observe some properties of this set.

\begin{proposition}
The set $\Sigma$ is a subring of $\bZ_p$ and contains all elements of $\bZ_p \cap \bQ$. Moreover, if $a \in \Sigma$ then there is an infinite-like \'etale algebra $A$ in a semi-simple pre-Tannakian category of $p$-adic dimension $a$.
\end{proposition}

\begin{proof}
Suppose $a, b \in \Sigma$ and let $\cT$ and $\cU$ be pre-Tannakian categories with \'etale algebras of dimensions $A$ and $B$. Consider the category $\cT \boxtimes \cU$, which is semi-simple pre-Tannakian since $k$ is perfect. This contains the \'etale algebras $(A \boxtimes \bone) \oplus (\bone \boxtimes B)$ and $A \boxtimes B$, which have $p$-adic dimensions $a+b$ and $ab$. Thus $\Sigma$ is closed under addition and multiplication. It is clear that $\Sigma$ contains~0 and~1.

The Delannoy category \cite{line} is a semi-simple pre-Tannakian category that contains an \'etale algebra $\cC(\bR)$ of $p$-adic dimension $-1$. Thus $-1 \in \Sigma$, and so $\Sigma$ is a subring of $\bZ_p$. Let $q$ be a power of a prime number different from $p$. Kriz's quantum Delannoy category \cite{KrizDelannoy} for $\bF_q$ (the unipotent version) is semi-simple in characteristic $p$ and its basic \'etale algebra has $p$-adic dimension $1/q$; thus $1/q \in \Sigma$ for all such $q$. This implies that $\Sigma$ contains $\bZ_p \cap \bQ$. (Note: the claims about $p$-adic dimension in this paragraph follow from calculations of the relevant measures; see the proof of Proposition~\ref{prop:p-adic}.)

Finally, let $a \in \Sigma$. If $a \notin \bN$ then any \'etale algebra of $p$-adic dimension $a$ is infinite-like, and so there is nothing to prove. If $a \in \bN$ then the algebra $\bone^{\oplus (a+1)} \oplus \cC(\bR)$ in Delannoy is infinite-like of $p$-adic dimension $a$.
\end{proof}

\begin{corollary} \label{cor:ratss}
Suppose $t \in \bZ_p$ is a rational number. Then there exists a semi-simple pre-Tannakian category $\cT$ and an exact tensor functor $\uRep(\fS_t) \to \cT$.
\end{corollary}

\begin{proof}
Since $t \in \Sigma$, there is a semi-simple pre-Tannakian category $\cT$ and an infinite-like \'etale algebra $A$ in $\cT$ of $p$-adic dimension $t$. Theorem~\ref{thm:St} thus gives an exact tensor functor $\uRep(\fS_t) \to \cT$.
\end{proof}

A natural question is whether $\Sigma$ contains the irrational elements of $\bZ_p$. We do not know any example or obstruction. We thank Pavel Etingof for pointing this question out to us.

\subsection{Abelianizations}

Let $\cT$ be a rigid tensor category with $\End_{\cT}(\bone) = k$. Recall from \S \ref{ss:abel} that there is a collection of tensor functors $\{ \cT \to \cU_i \}_{i \in I}$, where each $\cU_i$ is rigid abelian with $\End_{\cU_i}(\bone)$ a field, called the \defn{abelianizations} of $\cT$. The \defn{spectrum} $\bSpec(\cT)$ is the set $I$ parametrizing the abelianizations. It comes with a natural Stone topology. We now aim to determine the spectrum of $\uYoung_t$.

Recall from \S \ref{ss:abel} the set $\sW = \bZ_p \sqcup \bN$, with its classical locus $\bN$ and non-classical locus $\bZ_p$. We let $\sX = \sW^{\bN}$, and define $\sX_t$ to be the inverse image of $t$ under the map $\vert \cdot \vert \colon \sX \to \bZ_p$. For $x \in \sW$, we associate a pre-Tannakian category $\cR_x$ as follows: if $x=n$ is classical then $\cR_x = \Rep(\fS_n)$, while if $x=u$ is non-classical then $\cR_x = \uRep(\fS_u)$. We let $E_x$ be the basic \'etale algebra of $\cR_x$, namely, $V_n$ in the classical case and $\bV_u$ in the non-classical case (where the subscript indicates $p$-adic dimension). For $x \in \sX$, we let $\cU_x$ be the Deligne tensor product of the categories $\cR_{x_i}$ over $i \in \bN$, which is a pre-Tannakian category\footnote{Since all these categories are defined over $\bF_p$, it is not necessary for $k$ to be perfect.} over $k$. We let $E_{x,i} = E_{x_i}$, regarded in $\cU_x$.

The next proposition describes the spectrum of $\uYoung_t$ as a set.

\begin{proposition} \label{prop:spec}
We have the following:
\begin{enumerate}
\item For $x \in \sX_t$, there is a tensor functor $\Phi_x \colon \uYoung_t \to \cU_x$ corresponding to $(E_{x,\bullet})$.
\item The functor $\Phi_x$ is faithful if and only if $x_0$ is non-classical.
\item The functor $\Phi_x$ preserves \'etale algebra monomorphisms if and only if $x_0$ is non-classical and $x_i$ is the classical~0 for all $i \ge 1$.
\item Each $\Phi_x$ is an abelianization of $\uYoung_t$, and the map $\sX_t \to \bSpec(\uYoung_t)$ given by $x \mapsto \cU_x$ is a bijection.
\end{enumerate}
\end{proposition}

\begin{proof}
(a) The $p$-adic dimension of $E_{x,i}$ is $\vert x_i \vert$, and so $\sum_{i \ge 0} p^i \uDim{E_{x,i}} = \vert x \vert$. Thus for $x \in \sX_t$, we have a natural tensor functor $\Phi_x \colon \uYoung_t \to \cU_x$ by Corollary~\ref{cor:Yt-univ}(b). Note that the graded object of $\EtAlg(\cU_x)$ corresponding to $\Phi_x$ is $(E_{x,i})_{i \ge 0}$ (where $E_{x,i}$ is really place in degree $p^i$).

(b) This follows from Corollary~\ref{cor:Yt-univ}.

(c) If $\Phi_x$ preserves \'etale algebra momorphisms then by Corollary~\ref{cor:Y-comb}, $E_{x,i} = 0$ for $i \ge 1$ and $E_{x,0}$ is strictly infinite. This shows that $x_0$ is non-classical and $x_i$ is the classical~0 for $i>0$. Conversely, suppose these conditions hold. Then $\Phi_x$ is the inclusion $\uYoung_t \to \uRep(\fS_t)$. Suppose $f \colon A \to B$ is a morphism of \'etale algebras in $\uYoung_t$ that is not a monomorphism in $\EtAlg(\uRep(\fS_t))$. The proof of Proposition~\ref{prop:et-faithful} shows that there are distinct algebra homomorphisms $a, b \colon \bone \oplus \bone \to A$ with $f \circ a = f \circ b$. Since $a$ and $b$ are morphisms in $\uYoung_t$, we see that $f$ is not a monomorphism in $\EtAlg(\uYoung_t)$. Thus $\Phi_x$ preserves monomorphisms of \'etale algebras.

(d) Suppose that $\cT$ is an arbitrary rigid abelian tensor category with $\End_{\cT}(\bone)$ a field and $\Phi \colon \uYoung_t \to \cT$ is a tensor functor. By Corollary~\ref{cor:Yt-univ}(b), $\Phi$ corresponds to a sequence $(A_i)_{i \ge 0}$ of \'etale algebras in $\cT$ with $t = \sum_{i \ge 0} p^i \uDim{A_i}$ (with the same reindexing as above). Note that since $\End_{\cT}(\bone)$ is a field, an \'etale algebra in $\cT$ has a $p$-adic dimension in $\bZ_p$, and ``strictly infinite'' is the same as ``infinite-like.'' Let $x_i = \uDim{A_i}$. If $A_i$ is infinite-like then Theorem~\ref{thm:St} provides an exact tensor functor $\Psi_i \colon \uRep(\fS_{x_i}) \to \cT$ satisfying $\Psi_i(\bV_{x_i}) = A_i$; in this case, we regard $x_i \in \sW$ as non-clasical. If $A_i$ is finite-like then $x_i=n$ is necessarily a natural number, and (by a well-known result) there is an exact tensor functor $\Psi_i \colon \Rep(\fS_n) \to \cT$ satisfying $\Psi_i(V_n) = A_i$; in this case, we consider $x_i \in \sW$ to be classical. We thus have a point $x \in \sX_t$. The tensor product of the $\Psi_i$'s is an exact tensor functor $\Psi \colon \cU_x \to \cT$. Since $\Psi(E_{x,\bullet}) = A_{\bullet}$, Corollary~\ref{cor:Yt-univ}(b) provides a natural isomorphism $\Phi = \Psi \circ \Phi_x$ of tensor functors. Thus the result follows.
\end{proof}

\begin{remark}
We constructed the functor $\Phi_x \colon \uYoung_t \to \cU_x$ using the universal property of $\uYoung_t$. There is a slightly different way of constructing $\Phi_x$ that is worth mentioning. Let $u_i = \vert x_i \vert$, so that $t = \sum_{i \ge 0} p^i u_i$. Let $R_u$ be the universal Boolean algebra in $\Et(\Young_u)$. Let $R_u(p^n)$ be the regrade, defined similarly to Example~\ref{ex:young-regrade}; this belongs to $\Bool_{p^nu}(\Et(\uYoung_u))$. Then $\Phi_x$ is the composition
\begin{displaymath}
\uYoung_t \to \boxtimes_{i \ge 0} \uYoung_{p^i u_i} \to \boxtimes_{i \ge 0} \uYoung_{u_i} \to \boxtimes_{i \ge 0} \cE_{x_i}.
\end{displaymath}
Here the first functor comes from the universal property applied to $\prod_{i \ge 0} R_{p^i u_i}$; note that this product is finite in each degree to due the regrades; this functor can also be seen as an infinite analog of Example~\ref{ex:young-sum}. The second functor comes from~\ref{ex:young-regrade}. Finally, the third comes from using either the inclusion $\uYoung_t \to \uRep(\fS_t)$ or the functor $\uYoung_t \to \Rep(\fS_n)$ when $t=n$.
\end{remark}

Corollary~\ref{maincor2} follows immediately from Proposition~\ref{prop:spec}(b,c). The next proposition completes the proof of Theorem~\ref{mainthm2}.

\begin{proposition}
The bijection $\sX_t \to \bSpec(\uPerm_t)$ is a homeomorphism.
\end{proposition}

\begin{proof}
We indicate the main ideas without delving into full detail. We begin by recalling a general result. Suppose $X$ is a compact Hausdorff space, $\{x_i\}_{i \in I}$ is a sequence in $X$ indexed by a set $I$, and $\fF$ is an ultrafilter on $I$. One can then define the limit of $x_i$ with respect to $\fF$: this is the unique point $y \in X$ such that for every open neighborhood $U$ of $y$, the set of indices $i$ for which $x_i \in U$ belongs to $\fF$. This construction defines a map
\begin{displaymath}
\lambda_X \colon \beta(I) \times \Fun(I, X)  \to X,
\end{displaymath}
where $\beta(I)$ is the set of ultrafilters on $I$, i.e., the Stone--\v{C}ech compactification of the discrete set $I$. These maps uniquely determine the topology on $X$. A classical theorem of Manes characterizes exactly which systems of maps correspond to compact Hausdorff spaces, but we will not need this.

Let $Y = \bSpec(\uPerm_t)$. Suppose $y=(y_i)_{i \in I}$ is a sequence in $Y$ and $\fF \in \beta(I)$. The ultraproduct of the $\fU_{y_i}$'s is a rigid abelian category with $\End(\bone)$ a field equipped with a map from $\uPerm_t$. This map factors through $\fU_z$ for a unique $z \in Y$. The topology on $Y$ is characterized $\lambda_Y(\fF, y) = z$.

Recall that $\sW$ is equipped with the unique compact Hausdorff topology such that the classical points are isolated and $\vert \cdot \vert \colon \sW \to \bZ_p$ is continuous. Let $x=(x_i)_{i \in I}$ be a sequence in $\sW$. If there is some set $J \subset I$ in $\fF$ such that $x_j$ is the same classical point $n$ for all $j \in J$ then $\lambda_{\sW}(\fF, x) = n$. Otherwise, $\lambda_{\sW}(\fF, x) = \lambda_{\bZ_p}(\fF, \vert x \vert)$, regarded as a non-classical point. The topology on $X = \sX_t$ is induced from the product topology, so $\lambda_X$ is computed by using $\lambda_{\sW}$ in each coordinate.

It is now easy to verify that the bijection $f \colon X \to Y$ is compatible with the $\lambda$'s. Indeed, let $x=(x_i)_{i \in I}$ be a sequence in $X$. For $j \in \bN$, write $x_{i,j} \in \sW$ for the $j$th component of $x_{i,j}$. Let $\cT$ be the ultraproduct of the categories $\cU_{x_i}$. The functor $\uPerm_t \to \cT$ corresponds to the sequence $(A_j)_{j \ge 0}$, where $A_j$ is the \'etale algebra in $\cT$ represented by the sequence $(E_{x_i,j})_{i \in I}$. The algebra $A_j$ is $n$-to-1 over $\bone$ if and only if $E_{x_i,j}$ is for all $i$ in some set in $\fF$. Otherwise, $A_j$ is infinite-like and its $p$-adic dimension is $\lambda_{\bZ_p}(\fF, \vert x_{\bullet, j} \vert)$. This shows that $\cT$ belongs through the abelianization $\cU_z$ where $z = \lambda_X(\fF, x)$. The shows that $f$ is compatible with the $\lambda$'s, as required.
\end{proof}

\begin{remark} \label{rmk:stone}
We make some remarks related to the above proof.

(a) The characterization of the topology on the spectrum works in general. Precisely, let $\cT$ be a rigid tensor category with $\End_{\cT}(\bone) = k$ and let $X = \bSpec(\cT)$. Then $X$ is identified with $\Spec(R)$ where $R$ is the endomorphism algebra of the tensor unit in the universal category of Barbieri--Viale and Kahn, and this gives $X$ a Stone topology. The map $\lambda_X$ for this topology is as described in the proof: take the ultraproduct of a family of abelianizations, and look at which abelianization it belongs to.

(b) One can use this approach to construct the topology on $\bSpec(\cT)$ without using the universal category of Barbieri--Viale and Kahn. First, one can directly verify the axioms of Manes's theorem to show that the $\lambda$'s defined a compact Hausdorff topology on the set $\bSpec(\cT)$. Then one can use Coulembier's theory of homological kernels \cite{HomKer} to show that this is a Stone topology.

(c) There is an analogy with model theory here. Let $\fT$ be a first-order theory and let $X$ be the set of models of $\fT$ up to elementary equivalence. The set $X$ carries a Stone topology that can be defined in two equivalent ways. First, $X$ is the spectrum of the Lindenbaum--Tarski algebra of $\fT$ (sentences modulo equivalence over the theory). Second, if $\{M_i\}_{i \in I}$ is a family of models of $\fT$ and we have an ultrafilter on $I$ then the ultraproduct is also a model for $\fT$; this can be used to define the maps $\lambda_X$. The fact that the two approaches define the same topology is a consequence of \L{}os's theorem. We thus have the beginnings of a dictionary: additive tensor categories correspond to theories, and abelianizations to models.

It would be interesting to develop these ideas in more detail.
\end{remark}

\appendix
\section{Some category theory}

In this section, we discuss some concepts from category theory that we require.

\subsection{2-cartesian squares} \label{ss:2cart}

Let $F \colon \cC \to \cD$ and $G \colon \cD' \to \cD$ be functors. The \defn{2-fiber product} $\cC \times_{\cD} \cD'$ is the category whose objects are triples $(X, Y, i)$ where $X$ is an object of $\cC$, $Y$ is an object of $\cD'$, and $i \colon F(X) \to G(Y)$ is an isomorphism in $\cD$. Morphisms are defined in the natural manner.

Now, suppose that
\begin{equation} \label{eq:square}
\xymatrix{
\cC' \ar[r]^{G'} \ar[d]_{F'} & \cC \ar[d]^F \\
\cD' \ar[r]^G & \cD }
\end{equation} 
is a square of categories that commutes up to a given isomorphism $\eta \colon F \circ G' \to G \circ F'$. We then obtain a functor
\begin{displaymath}
\cC' \to \cC \times_{\cD} \cD', \qquad Z \mapsto (G'(Z), F'(Z), \eta_Z).
\end{displaymath}
We say that the square is \defn{2-cartesian} if this functor is an equivalence.

We say that a property $P$ of functors is \defn{stable under base change} if for any 2-cartesian square as in \eqref{eq:square}, if $F$ has $P$ then $F'$ has $P$. We leave the following proposition to the reader.

\begin{proposition} \label{prop:2base-change}
The following properties are stable under base change: (1) faithful; (2) full; (3) fully faithful; (4) essentially surjective; (5) equivalence; (6) conservative.
\end{proposition}

The next proposition can be useful when trying to show that a square is 2-cartesian.

\begin{proposition} \label{prop:2fib-ff}
Consider a commutative square as in \eqref{eq:square}. Suppose that $F$ and $F'$ are fully faithful. Then the canonical functor $\cC' \to \cC \times_{\cD} \cD'$ is fully faithful.
\end{proposition}

\begin{proof}
Let $\cQ = \cC \times_{\cD} \cD'$ and let $i \colon \cC' \to \cQ$ be the canonical functor. The projection $p \colon \cQ \to \cD'$ is fully faithful by Proposition~\ref{prop:2base-change}. We have $p \circ i = F'$, which is also fully faithful. Thus $i$ is fully faithful.
\end{proof}

The next proposition gives a criterion for a square of abelian categories to be a 2-pushout. It is used to prove Proposition~\ref{prop:pushout0}.

\begin{proposition} \label{prop:2pushout}
Consider a commutative square as in \eqref{eq:square}. Suppose that all categories are $k$-linear abelian, and all functors are exact. Additionally, suppose:
\begin{enumerate}
\item $F$ and $F'$ are Serre quotients.
\item $\ker{F}$ is the Serre subcategory of $\cC$ generated by $G'(\ker{F'})$.
\end{enumerate}
Then \eqref{eq:square} is a push-out in the 2-category of $k$-linear abelian categories and exact functors. This means that for any $k$-linear abelian category $\cT$, the square
\begin{displaymath}
\xymatrix{
\Fun_{\rm ex}(\cD, \cT) \ar[r] \ar[d] & \Fun_{\rm ex}(\cD', \cT) \ar[d] \\
\Fun_{\rm ex}(\cC, \cT) \ar[r] & \Fun_{\rm ex}(\cC', \cT) }
\end{displaymath} 
is 2-cartesian.
\end{proposition}

\begin{proof}
Since $F$ and $F'$ are Serre quotients faithful, the two vertical maps in the above diagram are fully faithful. Thus the map from $\Fun_{\rm ex}(\cD, \cT)$ to the 2-fiber product is fully faithful (Proposition~\ref{prop:2fib-ff}). It remains to prove essential surjectivity. Let $(\Phi, \Psi, \alpha)$ be an object in the 2-fiber product, i.e., $\Phi \colon \cC \to \cT$ and $\Psi \colon \cD' \to \cT$ are exact functors, and $\alpha \colon \Phi \circ G' \to \Psi \circ F'$ is an isomorphism. If $X$ belongs to the kernel of $F'$, the isomorphism $\alpha$ shows that $G'(X)$ belongs to the kernel of $\Phi$. Thus the kernel of $\Phi$ contains $G'(\ker{F'})$, and therefore contains $\ker{F}$. Hence $\Phi$ factors as $\Theta \circ F$ for some exact functor $\Theta \colon \cD \to \cT$. Since $\Theta \circ G$ is an exact functor $\cD' \to \cT$ and $F'$ is a Serre quotient, the isomorphism $\alpha \colon \Theta \circ G \circ F' \to \Psi \circ F'$ extends uniquely to an isomorphim $\Theta \circ G \to \Psi$. We thus see that the image of $\Theta$ in the 2-fiber product is isomorphic to $(\Phi, \Psi, \alpha)$, as required.
\end{proof}

\subsection{Highest weight categories} \label{ss:hwc}

We briefly review the theory of highest weight categories originating in \cite{CPS}. Let $\cC$ be a finite length $k$-linear abelian category that has enough projectives and finitely many simple objects (up to isomorphism). Suppose furthermore that $\End(L) = k$ for all simple objects $L$; this implies that all $\Hom$ spaces in $\cC$ are finite dimensional over $k$. A \defn{highest weight structure} on $\cC$ consists of a finite poset $\Lambda$ and for each $\lambda \in \Lambda$ objects $L(\lambda)$ and $\Delta(\lambda)$ such that the following axioms hold:
\begin{itemize}
\item The $L(\lambda)$ are simple, and each simple object of $\cC$ is isomorphic to a unique $L(\lambda)$.
\item The head of $\Delta(\lambda)$ is $L(\lambda)$, and every simple constituent of $\ker(\Delta(\lambda) \to L(\lambda))$ has the form $L(\mu)$ with $\mu<\lambda$.
\item The projective cover $P(\lambda)$ of $L(\lambda)$ admits a finite length filtration $0 = F_0 \subset \cdots \subset F_n = P(\lambda)$ such that $F_i/F_{i-1} \cong \Delta(\mu_i)$ for each $1 \le i \le n$, with $\mu_n = \lambda$ and $\mu_i>\lambda$ for $1 \le i \le n-1$.
\end{itemize}
The objects $\Delta(\lambda)$ are called the \defn{standard objects}. A \defn{highest weight category} is a category $\cC$ as above\footnote{Our definition requires that each simple object is absolutely simple, and is thus slightly more restrictive than the standard definition. This restrictive formulation is sufficient for our purposes.} equipped with a highest weight structure. An example is the category $\Pol_n$ of degree $n$ polynomial functors (\S \ref{ss:poly}).

Let $\cC$ be a highest weight category. Then $\cC$ necessarily has enough injectives; write $I(\lambda)$ for the injective envelope of $L(\lambda)$. Moreover, there are objects $\nabla(\lambda)$ for each $\lambda$ such that the following conditions hold:
\begin{itemize}
\item $\nabla(\lambda)$ has socle $L(\lambda)$, and every simple constituent of $\coker(L(\lambda) \to \nabla(\lambda))$ has the form $L(\mu)$ with $\mu<\lambda$.
\item $I(\lambda)$ admits a filtration $0 = F_0 \subset \cdots \subset F_n = I(\lambda)$ such that $F_i/F_{i-1} \cong \nabla(\mu_i)$ with $\mu_1=\lambda$ and $\mu_i>\lambda$ for $i>1$.
\end{itemize}
The objects $\nabla(\lambda)$ are unique, and called the \defn{costandard objects}.

An object of $\cC$ is \defn{standard-filtered} if it has a filtration where the graded pieces are standard; \defn{costandard-filtered} is defined analogously. An object is \defn{tilting} if it is both standard-filtered and costandard-filtered. Write $\Tilt(\cC)$ for the full subcategory of $\cC$ spanned by tilting modules. This is an additive subcategory of $\cC$. The indecomposable tilting modules are naturally indexed by $\Lambda$. Precisely, for each $\lambda \in \Lambda$ there exists an indecomposable tilting module $T(\lambda)$ that admits a standard filtration $0 = F_0 \subset \cdots \subset F_n = T(\lambda)$ such $F_i/F_{i-1} \cong \Delta(\mu_i)$ with $\mu_1 = \lambda$ and $\mu_i<\lambda$ for $i>1$.

The \defn{Ringel dual} of $\cC$ is a highest weight category $\cC^*$ with poset $\Lambda^{\rm op}$ and a given equivalence
\begin{displaymath}
\Proj(\cC^*) \to \Tilt(\cC), \qquad P^*(\lambda) \mapsto T(\lambda).
\end{displaymath}
Here $\Proj(-)$ denotes the category of projective objects, and $P^*(\lambda)$ is the indecomposable projective of $\cC^*$ indexed by $\lambda$. It is known that the Ringel dual exists, and is unique up to equivalence. The double Ringel dual of $\cC$ is equivalent to $\cC$.

Let $\Gamma$ be a downwards closed subset of $\Lambda$, meaning $\lambda \in \Gamma$ and $\mu \le \lambda$ implies $\mu \in \Gamma$. Let $\cC[\Gamma]$ be the Serre subcategory of $\cC$ generated by the simples $L(\lambda)$ with $\lambda \in \Gamma$. Then $\cC[\Gamma]$ is a highest weight category in the obvious manner: the poset is $\Gamma$, and for $\lambda \in \Gamma$ the corresponding simple, standard, costandard, and indecomposable tilting module of $\cC[\Gamma]$ are $L(\lambda)$, $\Delta(\lambda)$, $\nabla(\lambda)$, and $T(\lambda)$. Typically, the projective cover of $L(\lambda)$ in $\cC$ differs from the one in $\cC[\Gamma]$, and similarly for injective envelopes.

We require an extension of the theory of highest weight categories in which infinitely many simple objects are allowed. Suppose now that $\cC$ is a finite length $k$-linear abelian category such that each simple $L$ satisfies $\End(L) = k$. A \defn{lower-finite highest weight structure} on $\cC$ consists of a lower-finite\footnote{This means that for each $\lambda \in \Lambda$, there are only finitely many $\mu \le \lambda$.} poset $\Lambda$ and for each $\lambda \in \Lambda$ objects $L(\lambda)$ and $\Delta(\lambda)$ such that the $L(\lambda)$ parametrize the simple objects of $\cC$, and for each finite downwards closed subset $\Gamma$ of $\Lambda$ the category $\cC[\Gamma]$ is a highest weight category (in the classical sense) with simple objects $L(\lambda)$ and standard objects $\Delta(\lambda)$. A \defn{lower-finite highest weight category} is a category equipped with such a structure. An example is the category $\uPol_t$ of interpolated polynomial functors (\S \ref{ss:Polt}). Semi-infinite highest weight theory was developed in detail in \cite{BS}.

Let $\cC$ be a lower-finite highest weight category. Then $\cC$ has costandard objects $\nabla(\lambda)$ and indecomposable tilting objects $T(\lambda)$. Indeed, the classical theory produces these objects in $\cC[\Gamma]$ for any finite downwards closed subset $\Gamma$ containing $\lambda$, and the resulting objects are independent of $\Gamma$.

We record a few additional properties of highest weight categories we need.

\begin{proposition} \label{prop:hwc}
Let $\cC$ be a lower-finite highest weight category. Then:
\begin{enumerate}
\item Every object of $\cC$ has a finite resolution by standard-filtered objects.
\item Every standard-filtered object of $\cC$ has a finite co-resolution by tilting modules.
\item The natural functor $\rK^b(\Tilt(\cC)) \to \rD^b(\cC)$ is an equivalence.
\item We have $\Ext^i_{\cC}(\Delta(\lambda), \nabla(\mu)) =  0$ for all $i>0$ and all $\lambda, \mu \in \Lambda$.
\item An object $X$ is standard-filtered if and only if $\Ext^1_{\cC}(X, \nabla(\lambda)) = 0$ for all $\lambda \in \Lambda$. There is a similar characterization of costandard-filtered objects.
\end{enumerate}
\end{proposition}

\begin{proof}
These statements can be proved in each $\cC[\Gamma]$, with $\Gamma$ finite (for (d), a Yoneda extension lives in some $\cC[\Gamma]$ with $\Gamma$ finite). In the finite case, they are well-known. See, for instance, \cite[Appendix~A]{Riche}.
\end{proof}

\begin{remark} \label{rmk:ext-tilt}
It is a consequence of Proposition~\ref{prop:hwc} that if $X$ is standard-filtered and $Y$ is costandard-filtered then $\Ext^i_{\cC}(X, Y) = 0$ for all $i>0$. In particular, this holds when $X$ and $Y$ are both tilting.
\end{remark}

We defined lower-finite highest weight categories in terms of the finite truncations. This definition can be somewhat inconvenient to check since it requires looking at projective covers in finite truncations. The following proposition gives a more direct characterization of these categories. It is used in the proof of Theorem~\ref{thm:Pol-inf}.

\begin{proposition} \label{prop:hwc-Ext}
Let $\cC$ be a finite length $k$-linear abelian category with simple objects $L(\lambda)$ indexed by the lower-finite poset $\Lambda$. Suppose that for each $\lambda \in \Lambda$ we have objects $\Delta(\lambda)$ and $\nabla(\lambda)$ satisfying the following conditions:
\begin{enumerate}
\item $L(\lambda)$ is the head of $\Delta(\lambda)$ and the socle of $\nabla(\lambda)$.
\item The simple constituents of $\ker(\Delta(\lambda) \to L(\lambda))$ and $\coker(L(\lambda) \to \nabla(\lambda))$ are of the form $L(\mu)$ with $\mu<\lambda$.
\item For $i \in \{ 0, 1, 2 \}$ and $\lambda, \mu \in \Lambda$, the group
\begin{displaymath}
\Ext^i_{\cC}(\Delta(\lambda), \nabla(\mu))
\end{displaymath}
vanishes unless $i=0$ and $\lambda=\mu$, in which case it is one-dimensional.
\end{enumerate}
Then $\cC$ is a lower-finite highest weight category with standards $\Delta(\lambda)$ and costandards $\nabla(\lambda)$.
\end{proposition}

\begin{proof}
We first note that (a) and (c) imply $\End(L(\lambda)) = k$, from which it follows that all $\Hom$ spaces in $\cC$ are finite dimensional. Now, let $\lambda \in \Lambda$ be given, and let $\Gamma$ be the set of $\mu \in \Lambda$ with $\mu \le \lambda$. For $\mu \in \Gamma$, consider the short exact sequence
\begin{displaymath}
0 \to L(\mu) \to \nabla(\mu) \to C \to 0,
\end{displaymath}
where $C$ is the cokernel. Applying $\Hom(\Delta(\lambda), -)$, we obtain an exact sequence
\begin{displaymath}
\Hom(\Delta(\lambda), C) \to \Ext^1(\Delta(\lambda), L(\mu)) \to \Ext^1(\Delta(\lambda), \nabla(\mu))
\end{displaymath}
Since $\Delta(\lambda)$ has head $L(\lambda)$ and every simple constituent of $C$ has the form $L(\nu)$ with $\nu < \mu \le \lambda$, the left group vanishes. The right group vanishes by assumption. We thus see that $\Ext^1(\Delta(\lambda), -)$ vanishes for all simples in $\cC[\Gamma]$, and so $\Delta(\lambda)$ is the projective cover of $L(\lambda)$ in $\cC[\Gamma]$. Similarly, $\nabla(\lambda)$ is the injective envelope of $L(\lambda)$ in $\cC[\Gamma]$. The result now follows from \cite[Corollary~3.64]{BS} when $k$ is algebraically closed. The case when $k$ is not closed is similar; see \cite[Appendix~A]{Riche} for details.
\end{proof}

\subsection{Dominant subcategories} \label{ss:res}

Let $\cE$ be a $k$-linear abelian category and let $\cE_0$ be a full additive subcategory. Recall that $\cE_0$ is \defn{dominant} if for any $k$-linear abelian category $\cT$, the restriction functor
\begin{displaymath}
\Fun_{\rm ex}(\cE, \cT) \to \Fun(\cE_0, \cT)
\end{displaymath}
is fully faithful. We have encountered a number of dominant subcategories, e.g., $\Young_{\infty}$ in $\Rep(\fS)$. We now develop the theory of dominant categories. Throughout the following discussion, $\cE$ is a $k$-linear abelian category and $\cE_0$ is a full additive subcategory.

We begin with two criteria for dominance.

\begin{proposition} \label{prop:dom-quot}
If every object of $\cE$ is a quotient of an object of $\cE_0$ then $\cE_0$ is dominant.
\end{proposition}

\begin{proof}
Let $F,G \colon \cE \to \cT$ be exact functors and let $\alpha_0 \colon F \vert_{\cE_0} \to G \vert_{\cE_0}$ be a natural transformation. Given an object $X$ of $\cE$, choose a presentation
\begin{displaymath}
P_1 \to P_0 \to X \to 0
\end{displaymath}
with $P_0$ and $P_1$ in $\cE_0$. Now, consider the following diagram
\begin{displaymath}
\xymatrix{
F(P_1) \ar[r] \ar[d]^{\alpha_0} & F(P_0) \ar[r] \ar[d]^{\alpha_0} & F(X) \ar[r] \ar@{..>}[d] & 0 \\
G(P_1) \ar[r] & G(P_0) \ar[r] & G(X) \ar[r] & 0. }
\end{displaymath}
Since the left square commutes, there is a unique dotted morphism making the right square commute. We define $\alpha_X$ to be this morphism. One then verifies that $\alpha \colon F \to G$ is a natural transformation. This shows that $\alpha_0$ extends uniquely to a natural transformation $\alpha$, as required.
\end{proof}

\begin{proposition} \label{prop:dom-Kb-Db}
Suppose that the natural functor
\begin{displaymath}
\rK^b(\cE_0) \to \rD^b(\cE)
\end{displaymath}
is an equivalence. Then $\cE_0$ is a dominant subcategory of $\cE$.
\end{proposition}

\begin{proof}
Let $F,G \colon \cE \to \cT$ be exact functors and let $\alpha_0 \colon F \vert_{\cE_0} \to G \vert_{\cE_0}$ be a natural transformation. Applying this map to complexes in $\cE_0$ gives a natural transformation $\tilde{\alpha} \colon \tilde{F} \to \tilde{G}$, where $\tilde{F} \colon \rD^b(\cE) \to \rD^b(\cT)$ is the derived functor of $F$, and similarly for $\tilde{G}$. Restricting to the heart gives the desired map $\alpha \colon F \to G$. One then shows that $\alpha$ is the unique extension of $\alpha_0$. We leave the details to the reader.
\end{proof}

\begin{corollary} \label{cor:tilt-dom}
Let $\cC$ be a lower-finite highest weight category. Then $\Tilt(\cC)$ is a dominant subcategory of $\cC$.
\end{corollary}

We next observe that dominance promotes to the multi-exact case:

\begin{proposition} \label{prop:multi-dom}
Let $\cE_0$ be a dominant subcategory of $\cE$. Then for any $k$-linear abelian category $\cT$ and any $n$, the restriction functor
\begin{displaymath}
\{ \text{multi-exact functors $\cE^n \to \cT$} \} \to
\{ \text{multi-linear functors $\cE_0^n \to \cT$} \}
\end{displaymath}
is fully faithful.
\end{proposition}

\begin{proof}
We prove the proposition for $n=2$, the general case being similar. Let $F$ and $G$ belong to $\Fun_{\rm ex}(\cE^2, \cT)$, and let $\alpha \colon F \vert_{\cE_0^2} \to G \vert_{\cE_0^2}$ be a natural transformation. For $X \in \cE_0$ fixed, $F(X, -)$ and $G(X, -)$ are exact functors $\cE \to \cT$, and $\alpha_{X, \cdot}$ is a natural transformation between their restrictions to $\cE_0$. Thus by dominance, $\alpha_{X, \cdot}$ extends uniquely to a natural transformation, still denoted $\alpha_{X, \cdot}$ between $F(X,-)$ and $G(X,-)$ on all of $\cE$.

We claim that $\alpha$ defines a natural transformation $F \to G$ on $\cE_0 \times \cE$. We already have naturality in the second variable, so it suffices to show naturality in the first. Thus let $f \colon X \to X'$ be a morphism in $\cE_0$. We must show that for any $Y \in \cE$, the diagram
\begin{displaymath}
\xymatrix{
F(X, Y) \ar[r]^{\alpha_{X,Y}} \ar[d]_{F(f, \id_Y)} & G(X, Y) \ar[d]^{G(f, \id_Y)} \\
F(X', Y) \ar[r]^{\alpha_{X',Y}} & G(X', Y) }
\end{displaymath}
commutes. For $X$ and $X'$ fixed, the two paths define two natural transformations $F(X, -) \to G(X', -)$ of functors on $\cE$. These morphisms agree on $\cE_0$, and thus agree on $\cE$ by dominance. This establishes the claim.

Now, for $Y \in \cE$ fixed, $F(-, Y)$ and $G(-, Y)$ are exact functors $\cE \to \cT$, and $\alpha_{\cdot, Y}$ is a natural transformation between their restrictions to $\cE_0$. Thus by dominance, $\alpha_{\cdot,Y}$ extends uniquely to a natural transformation, still denoted $\alpha_{\cdot, Y}$ between $F(-, Y)$ and $G(-, Y)$ on all of $\cE$. The same argument used above shows that $\alpha$ defines a natural transformation $F \to G$ on all of $\cE^2$, as required.
\end{proof}

We next show that dominance has implications for tensor functors. In what follows, we suppose that $\cE$ is an abelian tensor category with exact tensor product, and that $\cE_0$ is a dominant full tensor subcategory.

\begin{proposition} \label{prop:tensor-promote}
Let $\cT$ be an abelian tensor category and let $F \colon \cE \to \cT$ be an exact functor. Assume that $F(X) \otimes -$ is an exact functor on $\cT$ for all $X \in \cE$. Then restriction defines a bijection
\begin{equation} \label{eq:tensor-promote}
\{ \text{SM structures on $F$} \} \to
\{ \text{SM structures on $F \vert_{\cE_0}$} \}
\end{equation}
where SM stands for symmetric monoidal.
\end{proposition}

\begin{proof}
Assume $F(\bone) \cong \bone$, as otherwise both sides are empty. A symmetric monoidal structure on $F$ is a natural isomorphism $\gamma_{X,Y} \colon F(X) \otimes F(Y) \to F(X \otimes Y)$ that is compatible with the associativity and commutativity constraints. Note that compatibility with the unit is not extra data; see \cite[\S 2.4]{EGNO}. Since $\gamma$ is a morphism between bi-exact functors, it is determined by its restriction to $\cE_0$ by Proposition~\ref{prop:multi-dom}. Thus \eqref{eq:tensor-promote} is injective.

Now, suppose $\gamma_0$ is a symmetric monoidal structure on $F \vert_{\cE_0}$. By Proposition~\ref{prop:multi-dom}, $\gamma_0$ promotes uniquely to an isomorphism $\gamma$ as above. Consider the following diagram:
\begin{displaymath}
\xymatrix{
(FX \otimes FY) \otimes FZ \ar[r] \ar[d]_{\alpha} &
F(X \otimes Y) \otimes FZ \ar[r] &
F((X \otimes Y) \otimes Z) \ar[d]^{F\alpha} \\
FX \otimes (FY \otimes FZ) \ar[r] &
FX \otimes F(Y \otimes Z) \ar[r] &
F(X \otimes (Y \otimes Z)), }
\end{displaymath}
where $\alpha$ indicates the relevant associativity constraints. The objects in this diagram are multi-exact functors $\cE^3 \to \cT$. Since $\gamma_0$ is compatible with associativity, the diagram commutes when restricted to $\cE_0$. Thus Proposition~\ref{prop:multi-dom} shows that the diagram commutes on all of $\cE$. This shows that $\gamma$ is compatible with associativity. Compatibility with the symmetry is similar. Thus $\gamma$ is a symmetric monoidal structure on $F$. This shows that \eqref{eq:tensor-promote} is surjective.
\end{proof}

\begin{proposition} \label{prop:ten-dom}
Let $\cT$ be an abelian tensor category with exact tensor product. Then the square
\begin{displaymath}
\xymatrix{
\Fun^{\otimes}_{\rm ex}(\cE, \cT) \ar[r] \ar[d] & \Fun^{\otimes}(\cE_0, \cT) \ar[d] \\
\Fun_{\rm ex}(\cE, \cT) \ar[r] & \Fun(\cE_0, \cT) }
\end{displaymath}
is 2-cartesian. Moreover, the restriction functor
\begin{displaymath}
\Fun^{\otimes}_{\rm ex}(\cE, \cT) \to \Fun^{\otimes}(\cE_0, \cT)
\end{displaymath}
is fully faithful.
\end{proposition}

\begin{proof}
We must show that the natural functor
\begin{equation} \label{eq:ten-dom}
\Fun^{\otimes}_{\rm ex}(\cE, \cT) \to
\Fun^{\otimes}(\cE_0, \cT) \times_{\Fun(\cE_0, \cT)} \Fun_{\rm ex}(\cE, \cT)
\end{equation}
is an equivalence.

We first show that \eqref{eq:ten-dom} is fully faithful. Faithfulness is clear, since the forgetful functor $\Fun_{\rm ex}^{\otimes}(\cE, \cT) \to \Fun_{\rm ex}(\cE, \cT)$ is faithful. Now, suppose $F,G \colon \cE \to \cT$ are exact tensor functors, and $\alpha$ is a morphism between their images. This means that $\alpha \colon F \to G$ is a natural transformation that is monoidal on $\cE_0$. We claim that $\alpha$ itself is monoidal. This means that the two natural maps $F(X) \otimes F(Y) \to G(X \otimes Y)$ agree. Since both sides are bi-exact tensor functors and the maps agree on $\cE_0$, they agree on $\cE$ by Proposition~\ref{prop:multi-dom}. This establishes the claim, and shows that \eqref{eq:ten-dom} is full.

We now show that \eqref{eq:ten-dom} is essentially surjective. An object in the 2-fiber product is a triple $(F, G, \alpha)$, where $F \colon \cE \to \cT$ is an exact functor, $G \colon \cE_0 \to \cT$ is a monoidal functor, and $\alpha \colon F \vert_{\cE_0} \to G$ is an isomorphism of functors. Transfer the monoidal structure on $G$ to $F \vert_{\cE_0}$ via $\alpha$, and then extend it to a monoidal structure on $F$ via Proposition~\ref{prop:tensor-promote}. Thus $F$ is now an object of $\Fun^{\otimes}_{\rm ex}(\cE, \cT)$. It is clear that its image in the 2-fiber product is isomorphic to $(F, G, \alpha)$, and so \eqref{eq:ten-dom} is essentially surjective.

The final statement follows since the property fully faithful is stable under base change (Proposition~\ref{prop:2base-change}).
\end{proof}

\section{\'Etale algebras} \label{s:etale}

In this section, we discuss \'etale algebras in tensor categories. Most of this material is well-known already. See \cite[\S 4, \S 5]{discrete} and \cite[\S 3]{delmap} for additional background.

\subsection{Some category theory} \label{ss:extensive}

The category of \'etale algebras in a tensor category is a ``set-like category.'' Before discussing \'etale algebras, we review several classes of set-like categories that we will require. Let $\cS$ be a category. We consider the following conditions:
\begin{itemize}
\item[(A1)] $\cS$ has finite limits.
\item[(A2)] $\cS$ is \defn{extensive}: it has finite coproducts and for any objects $X$ and $Y$, the functor
\begin{displaymath}
\cS_{/X} \times \cS_{/Y} \to \cS_{/(X \amalg Y)}, \qquad (A, B) \mapsto A \amalg B
\end{displaymath}
is an equivalence, where $\cS_{/X}$ denotes the category of objects over $X$.
\item[(A3)] $\cS$ has complements: for every monomorphism $A \to X$, there is a monomorphism $B \to X$ such that the induced map $A \coprod B \to X$ is an isomorphism.
\item[(A4)] $\cS$ has effective quotients. Let $X$ be an object with an equivalence relation $R \subset X \times X$. Then: (a) the quotient $X \to Y$ exists, that is, $X \to Y$ is the coequalizer of $R \rightrightarrows X$; (b) the natural map $R \to X \times_Y X$ is an isomorphism; and (c) given any $Y' \to Y$, the sequence $R' \rightrightarrows X' \to Y'$ obtained by pullback is a coequalizer sequence.
\item[(A5)] The final object $\bbone$ is atomic (it has exactly two subobjects, namely $\emptyset$ and $\bbone$), and every object has only finitely many subobjects.
\end{itemize}
We give names to some combinations of these conditions:
\begin{itemize}
\item $\cS$ is \defn{lextensive} if it satisfies (A1) and (A2).
\item $\cS$ is \defn{lextensive with complements} if it satisfies (A1)--(A3).
\item $\cS$ is a \defn{Boolean pretopos} if it satisfies (A1)--(A4).
\item $\cS$ is \defn{pre-Galois} if it satisfies (A1)--(A5).
\end{itemize}
We note that in a lextensive category, the complement of a subobject is unique, if it exists. One can show that the above definition of pre-Galois agrees with the one from \cite{bcat}. We say that a functor between lextensive categories is \defn{additive} if it preserves finite coproducts, and \defn{left-exact} if it preserves finite limits. We write $\LEx^{\oplus}(-, -)$ for the category of additive left-exact functors.

Boolean pretopoi are very nice categories, as we now explain. Let $\cS$ be such a category. A \defn{fiber functor}\footnote{In categorical logic, the term ``set-valued model'' is used.} is a functor
\begin{displaymath}
\omega \colon \cS \to \mathbf{Sets}
\end{displaymath}
that is additive, left-exact, and preserves epimorphisms. Such a functor preserves monomorphisms and quotients by equivalence relations, though not necessarily all colimits. The key point is that $\cS$ has enough fiber functors: the collection of all fiber functors is jointly conservative, meaning that if $f$ is a morphism such that $\omega(f)$ is an isomorphism for all $\omega$, then $f$ is an isomorphism. This implies that the collection of all fiber functors is jointly faithful, and jointly reflects monomorphisms and epimorphisms. If the final object $\bbone$ of $\cS$ is atomic then there is a single conservative fiber functor. The above discussion essentially means that one can think of objects of $\cS$ as having an underlying set (or perhaps family of sets), and that the main categorical constructions and properties (like images, quotients, injectivity, etc.) take place on the underlying set(s).

Pre-Galois categories are especially nice: the main theorem of \cite{bcat} states that they are exactly the categories $\bS(G)$ of $G$-sets associated to a pro-oligomorphic group $G$; see \S \ref{ss:oligo} for the definition of $\bS(G)$.

Let $X$ be an object of $\cS$, and let $\cS_{/X}$ be the category of objects over $X$. If $\cS$ is lextensive or a Boolean pretopos then so is $\cS_{/X}$. If $\cS$ is pre-Galois and $X$ is atomic then $\cS_{/X}$ is pre-Galois. There is a natural functor $\cS \to \cS_{/X}$ that is additive and left-exact; if $\cS$ is a Boolean pretopos then it also preserves epimorphisms. Suppose $\cS$ is a Boolean pretopos, let $\omega$ be a fiber functor on $\cS$, and let $x \in \omega(X)$. Define $\omega_x \colon \cS_{/X} \to \mathbf{Sets}$ by taking $\omega_x(Y)$ to be the fiber of $\omega(Y)$ over $x$. One readily verifies that $\omega_x$ is a fiber functor on $\cS_{/X}$, and that every fiber functor on $\cS_{/X}$ has this form.

We close this discussion with the following simple observation.

\begin{proposition} \label{prop:lex}
Let $\cS$ and $\cS'$ be lextensive categories, and assume $\cS$ has complements. Let $\Psi \colon \cS \to \cS'$ be an additive functor that preserves finite products. Then $\Psi$ is left-exact.
\end{proposition}

\begin{proof}
Let $\Delta_X \subset X \times X$ be the diagonal and let $X^{[2]}$ be its complement. Since $\Psi$ is additive and preserves products, we have
\begin{displaymath}
\Psi(X) \times \Psi(X) = \Psi(\Delta_X) \amalg \Psi(X^{[2]})
\end{displaymath}
and $\Psi(\Delta_X) = \Delta_{\Psi(X)}$ is the diagonal of $\Psi(X)$. Let $f,g \colon X \to Y$ be maps in $\cS$, let $E \subset X$ be their equalizer, and let $F \subset X$ be the complement to $E$. The map $(f,g) \colon X \to Y \times Y$ factors through $\Delta_X$ when restricted to $E$, and factors through $X^{[2]}$ when restricted to $F$. Applying $\Psi$, we see that $(\Psi(f), \Psi(g))$ factors through $\Delta_{\Psi(X)}$ on $\Psi(E)$, and through $\Psi(X^{[2]})$ on $\Psi(F)$. Since $\Delta_{\Psi(X)}$ and $\Psi(X^{[2]})$ are disjoint, it follows that $\Psi(E)$ is exactly the equalizer of $\Psi(f)$ and $\Psi(g)$. Thus $\Psi$ preserves equalizers and finite products, and is therefore left-exact.
\end{proof}

\subsection{\'Etale algebras}

Let $\cT$ be a tensor category, and let $A$ be a rigid commutative algebra in $\cT$. The action of $A$ on itself by left multiplication gives a map $A \to \uEnd(A)$. Composing with the trace map on $\uEnd(A)$, we thus have a map $\epsilon_A \colon A \to \bone$, which we call the \defn{trace} on $A$. The composition of trace and multiplication gives a symmetric form $A \otimes A \to \bone$ called the \defn{trace pairing}. We say that $A$ is \defn{\'etale} if the trace pairing is perfect. Note that an \'etale algebra $A$ is canonically self-dual (via the trace pairing); we identify $A$ with its dual.

There is another useful characterization of \'etale algebras. Let $A$ be a commutative algebra in $\cT$. Regard $A$ as an $(A \otimes A)$-module via the multiplication map $\mu$. A \defn{$\mu$-splitting} of $A$ is a map $\delta \colon A \to A \otimes A$ of $(A \otimes A)$-modules such that $\mu \circ \delta = \id$. A \defn{splitting idempotent} is an idempotent $e \in \Gamma(A \otimes A)$ such that $\mu(e)=1$ and $(x \otimes 1) e = (1 \otimes x) e$ as maps $A \to A \otimes A$. These two notions are essentially equivalent: if $\delta$ is a $\mu$-splitting the $\delta(1)$ is a splitting idempotent, and if $e$ is a splitting idempotent then $\delta(x) = (x \otimes 1) e$ is a $\mu$-splitting \cite[Proposition~4.5]{discrete}. The algebra $A$ is \'etale if and only if it is rigid and admits a $\mu$-splitting \cite[Proposition~4.6]{discrete}. Moreover, in this case $\mu$-splitting is unique, and dual to $\mu$.

Let $\EtAlg(\cT)$ be the category of \'etale algebras in $\cT$, with morphisms being algebra morphisms. Let $\Et(\cT)$ be the opposite category to $\EtAlg(\cT)$; we think of this as the category of ``\'etale schemes'' in $\cT$. For an \'etale algebra $A$, we write $\Sp(A)$ for the corresponding object of $\Et(\cT)$, and for an \'etale scheme $X$, we write $\cO(X)$ for its corresponding algebra. If $f \colon Y \to X$ is a morphism of \'etale schemes, we write $f^* \colon \cO(X) \to \cO(Y)$ for the corresponding algebra homomorphism, and $f_* \colon \cO(Y) \to \cO(X)$ for the dual of $f^*$. If $\Phi \colon \cT \to \cT'$ is a tensor functor then $\Phi$ induces a functor $\hat{\Phi} \colon \Et(\cT) \to \Et(\cT')$.

The forgetful functor $\EtAlg(\cT) \to \cT$ certainly reflects monomorphisms and epimorphisms: if $f \colon A \to B$ is a morphism of \'etale algebras that is a monomorphism or epimorphism in $\cT$ then it is so in $\EtAlg(\cT)$ as well. However, it may fail to monomorphisms in general: a map of \'etale algebras might be an monomorphism in $\EtAlg(\cT)$ without being one in $\cT$. The next proposition shows that this is not an issue in the abelian case, or for epimorphisms.

\begin{proposition} \label{prop:et-faithful}
Suppose $\cT$ is Karoubian and let $f \colon A \to B$ be a map of \'etale algebras. The following are equivalent:
\begin{enumerate}
\item $f$ is a epimorphism in $\cT$.
\item $f$ is a epimorphism in $\EtAlg(\cT)$.
\end{enumerate}
If $\cT$ is rigid abelian then the following are equivalent:
\begin{enumerate}[start=3]
\item $f$ is a monomorphism in $\cT$.
\item $f$ is a monomorphism in $\EtAlg(\cT)$.
\item $f$ is faithfully flat.
\end{enumerate}
\end{proposition}

\begin{proof}
(a) $\Leftrightarrow$ (b). The forward direction is clear; the revere follows from \cite[Lemma~3.20]{delmap}.

(c) $\Leftrightarrow$ (d). It is clear that (c) implies (d). We now prove the contrapositive. Thus suppose $f$ is not a monomorphism in $\cT$, meaning $\ker(f)$ is non-zero. Since $\ker(f)$ is an ideal of $A$, it is generated by an idempotent $e \in \Gamma(A)$ \cite[Corollary~5.2(b)]{discrete}. Algebra maps $h \colon \bone \oplus \bone \to A$ correspond to idempotents of $\Gamma(A)$ via $h \mapsto h(1,0)$. Let $g$ and $g'$ be the maps corresponding to 0 and $e$. Then $g \ne g'$, but $f \circ g = f \circ g'$. Since $\bone \oplus \bone$ is \'etale, it follows that $f$ is not a monomorphism in $\EtAlg(\cT)$.

(c) $\Leftrightarrow$ (e). Suppose $f$ is faithfully flat. As above, $\ker(f)$ is generated by an idempotent $e \in \Gamma(A)$. We thus have
\begin{displaymath}
\ker(f) \otimes_A B = (e \ker{f}) \otimes_A B = 0,
\end{displaymath}
and so $\ker(f)=0$ by faithfulness. Thus $f$ is injective. Finally, suppose $f$ is injective. Every $A$-module is flat \cite[Proposition~5.1]{discrete}, and so $f$ is a flat map. If $M$ is an $A$-module then, since $M$ is flat, and the natural map $M \to M \otimes_A B$ is injective. Thus if $M \otimes_A B=0$ then $M=0$, and so $B$ is faithfully flat.
\end{proof}

The following important proposition explains the fundamental nature of $\Et(\cT)$.

\begin{proposition} \label{prop:Et-cat}
Let $\cT$ be a Karoubian tensor category. Then:
\begin{enumerate}
\item The category $\Et(\cT)$ is a lextensive category with complements.
\item If $\cT$ is a rigid abelian tensor category then $\Et(\cT)$ is a Boolean pretopos.
\item If $\cT$ is a pre-Tannakian category then $\Et(\cT)$ is a pre-Galois category.
\end{enumerate}
Now suppose that $\Phi \colon \cT \to \cT'$ is a tensor functor of Karoubian tensor categories.
\begin{enumerate}[start=4]
\item The functor $\hat{\Phi} \colon \Et(\cT) \to \Et(\cT')$ is additive and left-exact.
\item If $\cT$ and $\cT'$ are rigid abelian and $\Phi$ is exact then $\hat{\Phi}$ preserves epimorphisms.
\end{enumerate}
\end{proposition}

\begin{proof}
(a) and (d) are \cite[Proposition~3.16]{delmap}, while (c) is \cite[Theorem~6.1]{discrete}.

(b) We know from (a) that $\Et(\cT)$ is lextensive with complements, so it suffices to show that equivalence relations are effective. Let $X$ be an object of $\Et(\cT)$, and put $A = \cO(X)$. A subobject of $X \times X$ corresponds to a quotient of $A \otimes A$ by Proposition~\ref{prop:et-faithful}, which corresponds to an idempotent of $\Gamma(A \otimes A)$ by \cite[Corollary~5.2(b)]{discrete}. One easily sees that equivalence relations on $X$ exactly correspond to the E-idempotents defined in \cite[\S 5.3]{discrete}. Consider the following diagram
\begin{displaymath}
\xymatrix{
\{ \text{\'etale subalgebras of $A$} \} \ar@{=}[r] \ar@{=}[d] & \{ \text{E-idempotents of $A$} \} \ar@{=}[d] \\
\{ \text{quotients of $X$} \} \ar[r] & \{ \text{equivalence relations on $X$} \}. }
\end{displaymath}
By a quotient of $X$, we mean an isomorphism class of epimorphism $X \to Y$ in $\Et(\cT)$. We have just explained the right identification. The top identification is \cite[Proposition~5.12]{discrete}, and the left identification is Proposition~\ref{prop:et-faithful}. The bottom map takes an epimorphism $X \to Y$ to the equivalence relation $X \times_Y X$. One easily sees that the diagram commutes, and so the bottom map is a bijection. This implies that equivalence relations in $\Et(\cT)$ are effective, as required.

(e) By Proposition~\ref{prop:et-faithful}, a morphism $f \colon Y \to X$ is an epimorphism in $\Et(\cT)$ if and only if the map $f^* \colon \cO(X) \to \cO(Y)$ is a monomorphism in $\cT$. Since $\Phi$ is exact, it preserves monomorphisms, as required.
\end{proof}

\subsection{Distinct tuples and subsets} \label{ss:tuples}

Let $\cS$ be a lextensive category and let $X$ be an object of $\cS$. We say that $X$ is \defn{$\Delta$-complemented} if the diagonal in $X \times X$ admits a complement. Suppose this is the case. We write $X^{[2]}$ for the complement of the diagonal. For an arbitrary $n \ge 0$, we define $X^{[n]}$ to be the intersection of the inverse images of $X^{[2]}$ under the projection maps $X^n \to X^2$. By convention, $X^{[0]} = \bbone$ and $X^{[1]} = X$.

We say that $X$ is \defn{finite-like} if $X^{[n]} = \varnothing$ for some $n$, and \defn{infinite-like} otherwise. We say that $X$ is \defn{$d$-to-1} (over $\bbone$) if $X^{[d+1]} = \varnothing$ and $X^{[d]} \to \bbone$ is a universal epimorphism (i.e., an epimorphism after every base change). We say that $X$ is \defn{strictly infinite} if the map $X^{[n]} \to \bbone$ is a universal epimorphism for all $n \ge 0$; this could also be called ``$\infty$-to-1.'' If $X$ is infinite-like then the object $(X, \varnothing)$ of $\cS \times \cS$ is infinite-like but not strictly infinite. We also apply these definitions to a morphism $f \colon X \to S$ be passing to the category $\cS_{/S}$ of objects over $S$. Thus, for instance, we can say that $f$ is $d$-to-1, or $X$ is $d$-to-1 over $S$, and so on.

\begin{proposition} \label{prop:d-to-1}
Suppose $\cS$ is lextensive with complements, and let $f \colon Y \to X$ be a morphism. The following are equivalent:
\begin{enumerate}
\item $f$ is $d$-to-1.
\item There is a universal epimorphism $X' \to X$ such that $Y' = X' \times_X Y$ is isomorphic to $X' \times [d]$ as an object over $X'$.
\end{enumerate}
If $\cS$ is a Boolean pretopos, these are also equivalent to:
\begin{enumerate}[start=3]
\item $\omega(f)$ is a $d$-to-1 map of sets, for every fiber functor $\omega$.
\end{enumerate}
\end{proposition}

\begin{proof}
Write $(-)^{[n]}_{/X}$ for the construction $(-)^{[n]}$ in the category $\cS_{/X}$.

(a) $\Rightarrow$ (b). Let $X' = Y^{[d]}_{/X}$. By definition, the map $X' \to X$ is a universal epimorphism. Let $Y' \to X'$ be as in (b). This map comes with $d$ tautological sections. The complement of the union of their images is $Y^{[d+1]}_{/X}$ which is empty. Thus $Y'$ is isomorphic to $X' \times [d]$ over $X'$.

(b) $\Rightarrow$ (a). The relative version of $(-)^{[d]}$ commutes with base change. Thus $Y^{[d]}_{/X} \to X$ is a universal epimorphism after the base change to $X'$, and so it is already a universal epimorphism. Similarly, $Y^{[d+1]}_{/X}$ vanishes after base change to $X'$, and so it already vanishes.

In the Boolean pretopos case, the implications (a) $\Leftrightarrow$ (c) are clear.
\end{proof}

Now suppose that $\cS$ is a Boolean pretopos. We define $X^{(n)}$ as the quotient of $X^{[n]}$ by the action of the symmetric group $\fS_n$. More generally, for a partition $\lambda$, we define $X^{(\lambda)}$ as the quotient of $X^{[n]}$ by the Young subgroup $\fS_{\lambda} \subset \fS_n$. If $\omega$ is a fiber functor then $\omega(X^{[n]})$ is the subset of $\omega(X)^n$ consisting of tuples with distinct coordinates, and $\omega(X^{(n)})$ is the set of $n$-element subsets of $\omega(X)$.

Let $\cT$ be a Karoubian tensor category, and consider $\Et(\cT)$. This is a lextensive category with complements (Proposition~\ref{prop:Et-cat}). Let $A$ be an \'etale algebra in $\cT$ and let $X = \Sp(A)$. We write $A^{[n]}$ for the coordinate ring of $X^{[n]}$. Explicitly, if $e \in \Gamma(A^{\otimes 2})$ is the splitting idempotent and $f = 1-e$ then $A^{[2]} = f A^{\otimes 2}$. More generally, $A^{[n]} = f_n A^{\otimes n}$, where $f_n = \prod_{1 \le i<j \le n} f_{i,j}$, and $f_{i,j}$ is $f$ places in tensor factors $i$ and $j$. We apply the terms finite-like, infinite-like, and so on, to $A$ as well. If $\cT$ is rigid abelian then $\Et(\cT)$ is a Boolean pretopos. In this case, we also define $A^{(n)}$ to be the coordinate ring of $X^{(n)}$. Explicitly, $A^{(n)}$ is the $\fS_n$-invariant algebra of $A^{[n]}$.

\subsection{Uniform maps} \label{ss:uniform}

Let $\cT$ be a tensor category. Let $f \colon Y \to X$ be a morphism $\Et(\cT)$ with $X$ non-empty. Recall that there is a push-forward map $f_* \colon \cO(Y) \to \cO(X)$, which induces a map on invariants $f_* \colon \Gamma(\cO(Y)) \to \Gamma(\cO(X))$. We say that $f$ is \defn{uniform} of degree $a \in k$ if $f_*(1) = a$; in this case, we write $\udeg(f) = a$. Note that the natural map $k \to \Gamma(\cO(X))$ is injective, and so the degree is uniquely determined.

The following proposition summarizes the basic properties of uniform maps.

\begin{proposition} \label{prop:uniform}
We have the following (in which $X$ and $X'$ are non-empty):
\begin{enumerate}
\item Let $f \colon Y \to X$ be a morphism, let $Y = Y_1 \sqcup Y_2$, and let $f_i$ be the restriction of $f$ to $Y_i$. If two of $f$, $f_1$, and $f_2$ are uniform then so is the third, and then $\udeg{f} = \udeg{f_1} + \udeg{f_2}$.
\item Let $f \colon Y \to X$ and $g \colon Z \to Y$ be morphisms with $Y$ non-empty. If $f$ and $g$ are uniform then so is $f \circ g$, and $\udeg(f \circ g) = \udeg(f) \cdot \udeg(g)$.
\item Let $f \colon Y \to X$ be a morphism, let $X' \to X$ be a morphism, and let $f' \colon Y' \to X'$ be the base change of $f$. If $f$ is uniform of degree $a$ then so is $f'$. The converse holds if $\cO(X) \to \cO(X')$ is a monomorphism in $\cT$; this holds, for instance, if $\cT$ is rigid abelian and $X' \to X$ is an epimorphism.
\item If $\cT$ is rigid abelian and $f \colon Y \to X$ is $d$-to-1 then $f$ is uniform of degree $d$.
\end{enumerate}
\end{proposition}

\begin{proof}
(a), (b), and the forward direction of (c) are proved in \cite[\S 3.4]{delmap}; the reverse direction in (c) is proved in the same way. (d) follows from (c), as there is an epimorphism $X' \to X$ such that $Y' = X' \times [d]$ (Proposition~\ref{prop:d-to-1}).
\end{proof}

Suppose now that $\cT$ is rigid abelian. In characteristic~0, the degree of a map can be any element of the coefficient field. The situation is quite different in positive characteristic:

\begin{proposition} \label{prop:deg-Fp}
Suppose $\cT$ is rigid abelian. Let $f \colon Y \to X$ be a map in $\Et(\cT)$, and let $a = f_*(1)$. Then $a^p = a$. Thus if $f$ is uniform then its degree belongs to $\bF_p$. In general, there is a decomposition $X = \bigsqcup_{i=1}^r X_i$ such that $f^{-1}(X_i) \to X_i$ is uniform for each $i$.
\end{proposition}

\begin{proof}
Replacing $\cT$ with the category of $\cO(X)$-modules, which is itself rigid abelian \cite[Proposition~5.1]{discrete}, we reduce to the case $X = \bbone$. In this case, $a$ is simply the categorical dimension of $\cO(Y)$. It is well-known that this satisfies $a^p = a$; see the proof of \cite[Lemma~2.2]{EtingofHarmanOstrik}. Thus if $X$ is not empty and $a \in k \subset \Gamma(\cO(X))$ then $a \in \bF_p$. In general, $\Gamma(\bone)$ decomposes into a finite product such that the image of $a$ in each factor belongs to $\bF_p$; this proves the final statement.
\end{proof}

\subsection{Torsors}

Let $\cS$ be a Boolean pretopos and let $G$ be a finite group. We say that an action of $G$ on an object $X$ of $\cS$ is \defn{free} if the map $G \times X \to X \times X$ given by $(g, x) \mapsto (gx, x)$ is a monomorphism. Suppose that $G$ acts on $Y$ and $Y \to X$ is a $G$-invariant map in $\cS$, where $G$ acts trivially on $X$. We say that $Y$ is a \defn{trivial $G$-torsor} over $X$ if $Y$ is isomorphic to $G \times X$ as a $G$-equivariant object over $X$. We say that $Y$ is a \defn{$G$-torsor} over $X$ if there is an epimorphism $X' \to X$ such that the base change $Y' \to X'$ of $Y$ is a trivial $G$-torsor over $X'$. We require the following simple observation.

\begin{proposition} \label{prop:quot-torsor}
If $G$ acts freely on $X$ then $X$ is a $G$-torsor over $G/X$.
\end{proposition}

\begin{proof}
Consider the map
\begin{displaymath}
G \times X \to X \times_{G/X} X, \qquad (g, x) \mapsto (gx, x).
\end{displaymath}
This is a $G$-equivariant map of objects over $X$. It is clearly an isomorphism when $\cS$ is the category of sets. Thus, in general, it becomes an isomorphism after applying any fiber functor, and so it is itself an isomorphism.
\end{proof}

\begin{proposition}
For any object $X$, the symmetric group $\fS_n$ acts freely on $X^{[n]}$. In particular, $X^{[n]} \to X^{(n)}$ is an $\fS_n$-torsor.
\end{proposition}

\begin{proof}
This can be checked after applying a fiber functor, and is clear in the category of sets.
\end{proof}

We now apply these observations to \'etale algebras.

\begin{proposition} \label{prop:et-torsor}
Let $\cT$ be a rigid abelian tensor category, let $A$ be an \'etale algebra in $\cT$, and let $n \ge 0$. Then there is an \'etale algebra $B$ and a faithfully flat algebra homomorphism $A^{(n)} \to B$ such that $B \otimes_{A^{(n)}} A^{[n]}$ is isomorphic to $B \otimes \cO(\fS_n)$ as $\fS_n$-equivariant $B$-algebras.
\end{proposition}

\begin{proof}
This follows from Proposition~\ref{prop:quot-torsor}; note that Proposition~\ref{prop:et-faithful} ensures that an epimorphism in $\Et(\cT)$ corresponds to a faithfully flat algebra homomorphism.
\end{proof}

\begin{corollary}
Let $\cT$ be a rigid abelian tensor category, let $A \in \EtAlg(\cT)$, and let $n \in \bN$.
\begin{enumerate}
\item $\wedge^n{A}$ is an \'etale locally free $A^{(n)}$-module of rank one.
\item $A^{[n]}=0$ if and only if $A^{(n)}=0$ if and only if $\wedge^n{A}=0$.
\end{enumerate}
\end{corollary}

\begin{proof}
We have a decomposition
\begin{displaymath}
A^{\otimes n} = \bigoplus A^{[m]},
\end{displaymath}
where the sum is taken over equivalence relations on $[n]$ with $m$ equivalence classes. Each factor other than $A^{[n]}$ is fixed by a transposition in $\fS_n$, and that transposition acts trivially on the factor. Thus these factors map to~0 in the exterior power. We thus find
\begin{displaymath}
\wedge^n{A} = (A^{[n]} \otimes \sgn)_{\fS_n}.
\end{displaymath}
Applying Proposition~\ref{prop:et-torsor}, let $A^{(n)} \to B$ be a faithfully flat map, with $B$ \'etale, such that $B \otimes_{A^{(n)}} A^{[n]}$ is isomorphic to $B \otimes \cO(\fS_n)$ as $\fS_n$-equivariant $B$-algebras; note that $B$ is \'etale as an $A^{(n)}$-algebra \cite[Proposition~3.11]{delmap}. Then
\begin{displaymath}
B \otimes_{A^{(n)}} \wedge^n{A} = B \otimes (\cO(\fS_n) \otimes \sgn)_{\fS_n} = B,
\end{displaymath}
and so $\wedge^n{A}$ is locally free of rank one as an $A^{(n)}$-module. The equivalences in (b) are now clear.
\end{proof}

\subsection{$p$-adic dimension} \label{ss:padic}

If $\cT$ is a rigid tensor category then every object $X$ of $\cT$ has a dimension $\udim{X}$, which is an element of the ring $\End_{\cT}(\bone)$. If $\cT$ is rigid abelian and $\End_{\cT}(\bone)$ is a field, then it is well-known that $\udim{X}$ belongs to the prime subfield $\bF_p$. We now explain that for \'etale algebras, one can define a $p$-adic dimension. We first explain how this works when $\cT$ is pre-Tannakian, as the relevant claims follow directly from results in the literature. We then handle the case when $\cT$ is rigid abelian, which is somewhat more involved.

\begin{proposition} \label{prop:p-adic}
Let $\cT$ be a pre-Tannakian category, and let $A$ be an \'etale algebra in $\cT$. There is then a unique value $a \in \bZ_p$ satisfying
\begin{displaymath}
\udim{A^{(n)}} = \binom{a}{n} \pmod{p}
\end{displaymath}
for all $n \ge 0$. We call $a$ the \defn{$p$-adic dimension} of $A$, and denote this $\uDim{A}$. Suppose $B$ is a second \'etale algebra of $p$-adic dimension $b$. Then:
\begin{enumerate}
\item $\uDim(A \oplus B) = a+b$.
\item $\uDim(A \otimes B) = ab$.
\item $\uDim{A^{[n]}} = a(a-1) \cdots (a-n+1)$ and $\uDim{A^{(n)}} = \binom{a}{n}$ for any $n \ge 0$.
\item If $A$ is finite-like then $a=n$, where $n$ is the maximum integer with $A^{[n]} \ne 0$.
\end{enumerate}
\end{proposition}

\begin{proof}
Since $\cT$ is pre-Tannakian, the category $\Et(\cT)$ of \'etale schemes in $\cT$ is pre-Galois by \cite[Theorem~6.1]{discrete}. It is therefore equivalent to the category of $\bS(G)$ of finitary smooth $G$-sets for some pro-oligomorphic group $G$. Moreover, there is a $k$-valued measure $\mu$ on $G$ such that $\mu(X) = \udim{\cO(X)}$ for every $G$-set $X$ \cite[Theorem~7.3]{discrete}\footnote{The reference \cite{discrete} assumes $k$ is algebraically closed. This is used only to ensure that a map of atomic \'etale algebras is uniform. This is automatic in positive characteristic due to Proposition~\ref{prop:deg-Fp}.}. By \cite[Corollary~5.2]{repst}, $\mu$ is valued in $\bF_p$ and lifts uniquely to a $\bZ_p$-valued measure $\tilde{\mu}$. Let $a = \tilde{\mu}(\Sp{A})$. The measure axioms imply that this satisfies the stated identity. Moreover, (a)--(d) also follow easily from the measure axioms.
\end{proof}

Now suppose that $\cT$ is rigid abelian. Let $R = \End_{\cT}(\bone)$. The ring $R$ is absolutely flat, and so $\fX = \Spec(R)$ is a Stone space. If $X$ is an object of $\cT$ then $d = \udim{X}$ is an element of $R$ which satisfies $d^p = d$ (Proposition~\ref{prop:deg-Fp}). We can thus regard $d$ as a continuous function $\fX \to \bF_p$. For \'etale algebras, we aim to lift this to a $\bZ_p$-valued function. We will need the following lemma, which we leave to the reader.

\begin{lemma} \label{lem:binom}
Let $q_i \colon \fX \to \bF_p$ be continuous functions for $i \ge 0$, with $q_0=1$. The following are equivalent:
\begin{enumerate}
\item There exists a continuous function $a \colon \fX \to \bZ_p$ such that $q_n = \binom{a}{n}$ modulo $p$ for all $n$.
\item Given any $n \ge 0$ with base $p$ expansion $n = \sum_{i=0}^r p^i d_i$, we have
\begin{displaymath}
q_n = \prod_{i=0}^r \binom{q_{p^i}}{d_i}.
\end{displaymath}
\end{enumerate}
\end{lemma}

The following is our main result on $p$-adic dimension in the rigid abelian case.

\begin{proposition}
Let $\cT$ be a rigid abelian tensor category, and let $\fX = \Spec(R)$ be as above. Suppose $A$ is an \'etale algebra in $\cT$. There is then a unique continuous function $a \colon \fX \to \bZ_p$ such that
\begin{displaymath}
\udim{A^{(n)}} = \binom{a}{n} \pmod{p}
\end{displaymath}
holds as functions $\fX \to \bF_p$ for all $n \ge 0$. We call $a$ the \defn{$p$-adic dimension} of $A$, and denote it $\uDim{A}$.
\end{proposition}

\begin{proof}
Put $q_n = \udim{A^{(n)}}$. It suffices to establish the identity in Lemma~\ref{lem:binom}(b). Thus fix $n \ge 0$ with base $p$ expansion $n = \sum_{i=0}^r p^i d_i$. Let $\lambda$ be the partition $((p^r)^{d_r}, \ldots, p^{d_1}, 1^{d_0})$, i.e., $\lambda$ has $d_0$ copies of 1, $d_1$ copies of $p$, and so on; let $s = d_0 + \cdots + d_r$ be the number of parts of $\lambda$.

Let $\cY$ be the category of $\sY$-smooth $\fS$-sets. Consider the set
\begin{displaymath}
\prod_{i=0}^r (\Omega^{(p^i)})^{[d_i]}
\end{displaymath}
An element of this set is a tuple $(A_1, \ldots, A_s)$ of distinct (but not necessarily disjoint) subsets of $\Omega$, where $A_i$ has cardinality $\lambda_i$. Each orbit is isomorphic to $\Omega^{(\mu)}$ for some partition $\mu$, where the size of $\mu$ is the cardinality of $\bigcup_{i=1}^s A_i$. In particular, we see that $\Omega^{(\lambda)}$ appears as an orbit, and every other orbit has the form $\Omega^{(\mu)}$ with $\vert \mu \vert<n$. Write
\begin{displaymath}
\prod_{i=0}^r (\Omega^{(p^i)})^{[d_i]} = \Omega^{(\lambda)} \sqcup \coprod_{\mu \in S} \Omega^{(\mu)}
\end{displaymath}
where $S$ is a multi-set of partitions of size $<n$. For a partition $\mu$ of $m$, let $c(\mu)$ be the index of the Young subgroup $\fS_{\mu}$ in the ambient symmetric group $\fS_m$; note that the union map $\Omega^{(\mu)} \to \Omega^{(m)}$ has degree $c(\mu)$. Let $c_m$ be the sum of the $c(\mu)$ with $\mu \in S$ of size $m$.

Let $\mu_{\tau}$ be the universal measure on $\fS$ valued in the ring $\bZ\langle \tau \rangle$ of integer-valued polynomials. Taking the measure of the above identity, we find
\begin{displaymath}
c \prod_{i=0}^r \binom{\binom{\tau}{p^i}}{d_i} = c(\lambda) \binom{\tau}{n} + \sum_{m=0}^{n-1} c_m \binom{\tau}{m}, \qquad c = \prod_{i=0}^r d_i!.
\end{displaymath}
Now, by various versions of Lucas's theorem, the left side and the first term on the right side are congruent modulo $p$ when $\tau$ is specialized to any integer. It follows that the sum on the right is divisible by $p$ for any $\tau \in \bZ$, and so we conclude that each $c_m$ is divisible by $p$.

Now, returning to our situation, let $X = \Sp(A)$, regarded as an object of $\Et(\cT)$. We have exactly the same decomposition
\begin{displaymath}
\prod_{i=0}^r (X^{(p^i)})^{[d_i]} = X^{(\lambda)} \sqcup \coprod_{\mu \in S} X^{(\mu)}.
\end{displaymath}
One can prove this directly, or appeal to Proposition~\ref{prop:Y-comb}, as it provides an additive left-exact functor $\cY \to \Et(\cT)$ taking $\Omega^{(\lambda)}$ to $X^{(\lambda)}$. If $\mu$ has size $m$ then the natural map $X^{(\mu)} \to X^{(m)}$ is uniform of degree $c(\mu)$, and so the dimension of $\cO(X^{(\mu)})$ is $c(\mu) q_m$. Thus, taking dimensions in the above identity, we find
\begin{displaymath}
c \prod_{i=0}^r \binom{q_{p^i}}{d_i} = c(\lambda) q_n + \sum_{m=0}^{n-1} c_m q_m.
\end{displaymath}
Since $c=c(\lambda)$ and $c_m=0$ in $k$, we obtain the required identity.
\end{proof}

\begin{remark} \label{rmk:p-adic}
The properties (a)--(c) in Proposition~\ref{prop:p-adic} continue to hold in the rigid abelian setting; (d) holds if we assume $\Sp(A) \to \bbone$ is $n$-to-1. One can prove this directly, or argue as follows. First, reduce to the case where $\End_{\cT}(\bone)$ is a field by passing to a Serre quotient of $\cT$ (corresponding to a chosen point of $\fX$). If $A$ and $B$ have $p$-adic dimensions $a$ and $b$ and are strictly infinite, then Theorem~\ref{mainthm} provides an exact tensor functor
\begin{displaymath}
\uRep(\fS_a) \boxtimes \uRep(\fS_b) \to \cT.
\end{displaymath}
If $A$ is not strictly infinite, use $\Rep(\fS_a)$ instead, and similarly for $B$. By Proposition~\ref{prop:p-adic}(a), the direct sum of the two basic algebras in the source has $p$-adic dimension $a+b$; it thus follows that $A \oplus B$ has $p$-adic dimension $a+b$ as well. The other properties are similar.
\end{remark}

\begin{remark}
The paper \cite{EtingofHarmanOstrik} studied $p$-adic dimension in pre-Tannakian categories. In the case of \'etale algebras, the two $p$-adic dimensions they define coincide, and also coincide with our $p$-adic dimension.
\end{remark}

\subsection{Frobenius algebras} \label{ss:Frob}

Let $\cT$ be a tensor category and let $A$ be an object equipped with an associative multiplication $\mu$ and a co-associative co-multiplication $\delta$. Consider the following two conditions:
\begin{enumerate}
\item[(F1)] We have $(1 \otimes \mu) (\delta \otimes 1) = \delta \mu = (\mu \otimes 1)(1 \otimes \delta)$ as maps $A \otimes A \to A \otimes A$.
\item[(F2)] We have $\mu \delta = \id_A$.
\end{enumerate}
A \defn{Frobenius algebra} is a triple $(A, \mu, \delta)$ such that (F1) holds, $\mu$ admits a unit, and $\delta$ admits a co-unit. A Frobenius algebra is called \defn{special} if (F2) holds.

Special commutative Frobenius algebras are equivalent to \'etale algebras. Precisely, if $A$ is a special commutative Frobenius algebra then it is \'etale as a commutative algebra, while if $B$ is a commutative \'etale algebra then $B$ admits a unique special Frobenius algebra structure extending the given algebra structure. See \cite[Proposition~4.11]{discrete}.

We define a \defn{non-unital Frobenius algebra} in the same way, except we do not ask that $\mu$ admit a unit. It turns out that the unit is automatic in the rigid setting:

\begin{proposition} \label{prop:Frob-unit}
Let $\cT$ be a rigid tensor category and let $A$ be a non-unital special commutative co-commutative Frobenius algebra. Then $A$ has a unit, and is \'etale as an algebra.
\end{proposition}

\begin{proof}
Let $B$ be the dual of $A$. Thus $B$ is a unital commutative algebra with a given comultiplication $\delta \colon B \to B \otimes B$ satisfying (F1) and (F2). These axioms imply that $\delta$ is a $\mu$-splitting, and so $B$ is \'etale by \cite[Proposition~4.6]{discrete}. It therefore admits a special Frobenius algebra structure extending the algebra structure by \cite[Proposition~4.11]{discrete}. The comultiplication for this structure is a $\mu$-splitting, and thus coincides with $\delta$ since $\mu$-splittings are unique \cite[Proposition~4.6]{discrete}. Thus $(B, \delta)$ is co-unital, and so $A$ is unital, i.e., it is a Frobenius algebra. It is therefore \'etale as an algebra by \cite[Proposition~4.11]{discrete}.
\end{proof}

\section{Oligomorphic groups} \label{s:oligo}

In this section, we review oligomorphic groups and their associated tensor categories. Most of this material is originally due to \cite{repst} and \cite{delmap}. The results in \S \ref{ss:Perm-univ} are new.

\subsection{Oligomorphic groups} \label{ss:oligo}

An \defn{oligomorphic permutation group} is a permutation group $(G, \Omega)$ such that $G$ has finitely many orbits on $\Omega^n$ for all $n \ge 0$. A \defn{pro-oligomorphic group} is a topological group $G$ such that $G$ is Hausdorff, non-archimedean (the open subgroups form a neighborhood basis of the identity), and Roelcke precompact ($U \backslash G / V$ is finite for all open subgroups $U$ and $V$). If $(G, \Omega)$ is oligomorphic then $G$ carries a natural pro-oligomorphic topology: the pointwise stabilizers of finite subsets of $\Omega$ form a neighborhood basis of the identity. See \cite[\S 2.2]{repst}.

Let $G$ be a pro-oligomorphic group. An action of $G$ on a set $X$ is \defn{smooth} if the stabilizer of any point is open, and \defn{finitary} if $G$ has finitely many orbits on $X$. We use the term ``$G$-set'' to mean ``set with finitary smooth $G$-action.'' We write $\bS(G)$ for the category of $G$-sets. Importantly, this category is closed under finite products \cite[\S 2.3]{repst}. In fact, $\bS(G)$ is a pre-Galois category, as defined in \S \ref{ss:extensive}.

A \defn{stabilizer class} in $G$ is a collection $\sE$ of open subgroups of $G$ such that: (a) $\sE$ contains $G$; (b) $\sE$ is stable under conjugation; (c) $\sE$ is stable under finite intersections; and (d) $\sE$ forms a neighborhood basis of the identity. Let $\sE$ be a stabilizer class. We say that a $G$-set is \defn{$\sE$-smooth} if the stabilizer of any point belongs to $\sE$. We write $\bS(G, \sE)$ for the category of $\sE$-smooth $G$-sets. This category is lextensive, but not pre-Galois unless $\sE$ consists of all open subgroups. The main example of a stabilizer class that is relevant for this paper is the class $\sY$ of Young subgroups of the infinite symmetric group; see \S \ref{ss:symgp} for additional discussion.

\subsection{The category \texorpdfstring{$\uPerm(G, \mu)$}{Perm(G, mu)}}

Fix a pro-oligomorphic group $G$. A \defn{measure} for $G$ valued in a commutative ring $R$ is a rule $\mu$ that assigns to each morphism $f \colon Y \to X$ of transitive $G$-sets a value $\mu(f)$ in $R$ such that the following conditions hold:
\begin{enumerate}
\item $\mu(f) = 1$ if $f$ is an isomorphism.
\item $\mu(g \circ f) = \mu(g) \cdot \mu(f)$ when defined.
\item Let $f \colon Y \to X$ be a map of transitive $G$-sets, let $X' \to X$ be another map of transitive $G$-sets, and let $f' \colon Y' \to X'$ be the base change of $f$. Let $Y' = \bigsqcup_{i=1}^n Y'_i$ be the orbit decomposition of $Y'$, and let $f'_i$ be the restriction of $f'$ to $Y'_i$. Then $\mu(f) = \sum_{i=1}^n \mu(f'_i)$.
\end{enumerate}
It is often convenient to extend a measure additively, in the following sense. Let $f \colon Y \to X$ be a morphism with $X$ transitive. Let $Y = \bigsqcup_{i=1}^n Y_i$ be the orbit decomposition of $Y$, and let $f_i$ be the restriction of $f$ to $Y_i$. We then define $\mu(f)$ to be $\sum_{i=1}^n \mu(f_i)$. With this notation, axiom (c) can be restated as $\mu(f') = \mu(f)$, meaning $\mu$ is invariant under base change.

Let $\mu$ be a measure for $G$ valued in the field $k$. In \cite[\S 8]{repst}, we introduced a category $\uPerm(G, \mu)$. We recall the basic idea of the construction. The objects are indexed by $G$-sets; we write $[X]$ for the object corresponding to $X \in \bS(G)$. A morphism $[X] \to [Y]$ is a $G$-invariant function $Y \times X \to k$. Composition is convolution of functions, defined using the measure $\mu$ mimicking ordinary matrix multiplication. The category is additive and has a tensor product $\otimes$. On objects, we have
\begin{displaymath}
[X] \oplus [Y] = [X \sqcup Y], \qquad
[X] \otimes [Y] = [X \times Y].
\end{displaymath}
The category $\uPerm(G, \mu)$ is rigid. In fact, every object is self-dual and canonically carries the structure of an \'etale algebra.

There is a slightly more general story. Let $\sE$ be a stabilizer class. We define a measure for $G$ \defn{relative to $\sE$} to be a rule $\mu$ that assigns a value to each morphism of transitive $\sE$-smooth $G$-sets such that the same axioms hold. Given such a measure $\mu$ valued in $k$, we obtain a tensor category $\uPerm(G, \sE, \mu)$ whose objects are indexed by $\sE$-smooth $G$-sets. We refer to this as the ``relative case'' of the construction. The relative case is used to describe our category $\uPerm_t$ in \S \ref{ss:young-oligo}.

\subsection{The universal property for \texorpdfstring{$\uPerm(G, \mu)$}{Perm(G, mu)}} \label{ss:oligo-univ}

We now review the general approach to universal properties for oligomorphic categories developed in \cite[\S 4]{delmap}. Let $G$ be a pro-oligomorphic group with stabilizer class $\sE$, and let $\mu$ be a measure for $(G, \sE)$ valued in $k$. Suppose $\cT$ is a Karoubian tensor category and we have a tensor functor
\begin{displaymath}
\Phi \colon \uPerm(G, \sE, \mu) \to \cT.
\end{displaymath}
Every object of $\bS(G, \sE)$ gives an \'etale algebra in $\uPerm(G, \sE, \mu)$, and $\Phi$ preserves \'etale algebras. We thus obtain an induced functor
\begin{displaymath}
\hat{\Phi} \colon \bS(G, \sE) \to \Et(\cT).
\end{displaymath}
The functor $\hat{\Phi}$ is additive (compatible with finite co-products) and left-exact (compatible with finite limits). It is also compatible with $\mu$ in the following sense: if $f \colon Y \to X$ is a map in $\bS(G, \sE)$ with $X$ transitive then either $\hat{\Phi}(X) = \varnothing$ or $\hat{\Phi}(f)$ is uniform of degree $\mu(f)$. Write $\LEx^{\oplus}_{\mu}(\bS(G, \sE), \Et(\cT))$ for the groupoid of functors that are additive, left-exact, and compatible with $\mu$. Then:

\begin{proposition} \label{prop:oligo-univ}
We have an equivalence of categories
\begin{displaymath}
\Fun^{\otimes}(\uPerm(G, \sE, \mu), \cT) \to \LEx^{\oplus}_{\mu}(\bS(G, \sE), \Et(\cT)), \qquad \Phi \mapsto \hat{\Phi}.
\end{displaymath}
Moreover, $\Phi$ is faithful if and only if $\hat{\Phi}$ is faithful, and $\hat{\Phi}$ is faithful if and only if $\hat{\Phi}(X) \ne \varnothing$ for every transitive object $X$ of $\bS(G, \sE)$.
\end{proposition}

\begin{proof}
The equivalence is \cite[Theorem~4.2]{delmap}. The statements about faithfulness are \cite[Propositions~4.7 and~4.8]{delmap}. We note that \cite{delmap} is written in the absolute case, but the same arguments work for general stabilizer classes.
\end{proof}

To apply Proposition~\ref{prop:oligo-univ}, we typically proceed in two steps. First, we ignore the measure, and characterize additive left-exact functors $\bS(G, \sE) \to \Et(\cT)$. This is a purely combinatorial problem, and so it is useful to extricate it from the world of tensor categories: we replace $\Et(\cT)$ with a general lextensive category (see \S \ref{ss:extensive}). Second, we determine which functors from the first step are compatible with $\mu$. This is exactly the strategy used in \S \ref{s:young} to determine the universal property of $\uYoung_t$. We illustrate the strategy in a simpler situation in \S \ref{ss:symgp}.

\subsection{The category \texorpdfstring{$\Perm(G)$}{Perm(G)}} \label{ss:PermG}

Let $G$ be a pro-oligomorphic group. For a $G$-set $X$, we let $k[X]$ be the free vector space on $X$, equipped with its natural $G$-action. We define $\Perm(G)$ to be the full subcategory of the category of $k[G]$-modules spanned by these objects. This is a tensor category, though typically not rigid or abelian. If $\sE$ is a stabilizer class, there is a natural full subcategory $\Perm(G, \sE)$ of $\Perm(G)$.

Let $f \colon Y \to X$ be a map of $G$-sets. Then there is a $G$-equivariant map $f_* \colon k[Y] \to k[X]$, defined by $f_*(e_y) = e_{f(y)}$ on basis vectors. If $f$ is finite (i.e., finite-to-one) then there is also a $G$-equivariant map $f^* \colon k[X] \to k[Y]$, defined by $f^*(e_x) = \sum_{f(y)=x} e_y$ on basis vectors. These two kinds of maps generate all maps, in the following precise sense:

\begin{proposition} \label{prop:Perm-basis}
Let $X$ and $Y$ be two $G$-sets. Let $A_1, \ldots, A_n$ be the $G$-orbits on $X \times Y$ that are finite over $X$, and let $p_i \colon A_i \to X$ and $q_i \colon A_i \to Y$ be the projections. Then the maps $(q_i)_* p_i^*$ for $1 \le i \le n$ form a basis for $\Hom_G(k[X], k[Y])$.
\end{proposition}

\begin{proof}
Let $U_i = (q_i)_* p_i^*$ and let $T \colon k[X] \to k[Y]$ be a $G$-equivariant map. We can represent $T$ as $G$-invariant $Y \times X$ matrix $M$, i.e., a $G$-invariant function $M \colon Y \times X \to k$. Since elements of $k[Y]$ are finite sums of basis vectors, $M$ is column-finite meaning that $M$ is supported on the union of the $A_i$'s. Let $c_i$ be the common value $M$ assumes on $A_i$. A simple computation shows that $T = \sum_{i=1}^n c_i U_i$, so the $U_i$ span. It is clear that the $U_i$'s are linearly independent (consider their matrices).
\end{proof}

\begin{proposition} \label{prop:Perm-subcat}
Suppose $\mu$ is a measure on $G$. Then $\Perm(G)$ is naturally identified with a (typically non-full) subcategory of $\uPerm(G, \mu)$.
\end{proposition}

\begin{proof}
Morphisms $k[X] \to k[Y]$ in $\Perm(G)$ correspond to $G$-invariant functions $Y \times X \to k$ whose support is finite over $X$. Morphisms $[X] \to [Y]$ in $\uPerm(G, \mu)$ correspond to arbitrary $G$-invariant functions $Y \times X \to k$. We thus have a natural inclusion on the $\Hom$ spaces. A simple computation shows compatibility with composition.
\end{proof}

\begin{remark} \label{rmk:intermediate}
The objects of $\uPerm(G, \mu)$ and $\Perm(G)$ are both indexed by $G$-sets. If $f \colon Y \to X$ is a map of $G$-sets then there is an associated morphism $f_*$ in both categories. The morphism $f^*$ always exists in $\uPerm(G, \mu)$, but exists in $\Perm(G)$ only when $f$ is finite. This suggests that there might be intermediate categories between $\Perm(G)$ and $\uPerm(G, \mu)$ in which $f^*$ is defined for a class of morphisms lying strictly between finite morphisms and all morphisms. We leave this as an interesting direction for future exploration.
\end{remark}

\subsection{The universal property for \texorpdfstring{$\Perm(G)$}{Perm(G)}} \label{ss:Perm-univ}

We now describe the tensor functors from $\Perm(G)$ to rigid tensor categories, by adapting the method of \cite{delmap}. Everything here works in the relative case, but we present it in the absolute case to simplify notation.

Let $\cT$ be a rigid tensor category, and let $\Phi \colon \Perm(G) \to \cT$ be a tensor functor. If $X$ is a $G$-set then $k[X]$ is a non-unital Frobenius algebra in $\Perm(G)$ (see \S \ref{ss:Frob}): the basis vectors $e_x$ are orthogonal idempotents for multiplication, and group-like for co-multiplication. It follows that $\Phi(k[X])$ is an \'etale algebra in $\cT$ (Proposition~\ref{prop:Frob-unit}). If $f \colon Y \to X$ is a map of $G$-sets then $f_* \colon k[Y] \to k[X]$ is a coalgebra homomorphism, and so the dual of $\Phi(f_*)$ is an algebra homomorphism $\Phi(k[X]) \to \Phi(k[Y])$; there is thus a map $\Sp{\Phi(k[Y])} \to \Sp{\Phi(k[X])}$ in $\Et(\cT)$. We have thus constructed a (covariant) functor
\begin{displaymath}
\hat{\Phi} \colon \bS(G) \to \Et(\cT), \qquad X \mapsto \Sp{\Phi(k[X])}.
\end{displaymath}
This functor is clearly additive and preserves finite products; it is thus left-exact by Proposition~\ref{prop:lex}. We note that it has one additional property:

\begin{proposition}
Notation as above, suppose $f \colon Y \to X$ is a finite map of transitive $G$-sets of degree $d$ and $\hat{\Phi}(X)$ is non-empty. Then the map $\hat{\Phi}(f)$ is uniform of degree $d$.
\end{proposition}

\begin{proof}
Since $f$ is finite, we have a map $f^* \colon k[X] \to k[Y]$, and $f_* f^* = d$. Let $\langle, \rangle_X$ be the natural pairing on $k[X]$, where the basis vectors are orthonormal, and let $\langle , \rangle_Y$ be the one on $Y$. Then one easily verifies that $f_*$ and $f^*$ are adjoint with respect to the pairings. Now, the pairing
\begin{displaymath}
\langle , \rangle_X \colon k[X] \otimes k[X] \to \bone
\end{displaymath}
is the composition of multiplication and the co-unit. Applying $\Phi$, it therefore becomes the canonical trace pairing on the \'etale algebra $\Phi(k[X])$. We thus see that $\Phi(f_*)$ and $\Phi(f^*)$ are adjoint under the trace pairings, which means that $\Phi(f^*)$ is the dual morphism to $\Phi(f_*)$. Since $\Phi(f_*) \Phi(f^*) = d$, the result follows.
\end{proof}

The above discussion motivates the following definition: we say that an additive left-exact functor $\Psi \colon \bS(G) \to \Et(\cT)$ is \defn{compatible with finite morphisms} if whenever $f \colon Y \to X$ is a finite map of transitive $G$-sets of degree $d$, the map $\Psi(f)$ is uniform of degree $d$. We write $\LEx^{\oplus}_{\rm fin}(\bS(G), \Et(\cT))$ for the full subcategory of $\LEx^{\oplus}(\bS(G), \Et(\cT))$ spanned by such functors. We now come to the main result we are after:

\begin{proposition} \label{prop:Perm-univ}
Let $\cT$ be a rigid Karoubian tensor category. Then the functor
\begin{displaymath}
\Fun^{\otimes}(\Perm(G), \cT) \to \LEx^{\oplus}_{\rm fin}(\bS(G), \Et(\cT)), \qquad
\Phi \mapsto \hat{\Phi}
\end{displaymath}
is an equivalence of groupoids.
\end{proposition}

\begin{proof}
We have already shown that the stated functor is well-defined. We construct the inverse functor. Let $\Psi \colon \bS(G) \to \Et(\cT)$ be an additive left-exact functor compatible with finite morphisms. We define a tensor functor $\Phi \colon \Perm(G) \to \cT$. On objects, we define $\Phi(k[X]) = \cO(\Psi(X))$. Let $X$ and $Y$ be $G$-sets, let $A_1, \ldots, A_n$ be the orbits on $X \times Y$ that are finite over $X$, and let $p_i \colon A_i \to X$ and $q_i \colon A_i \to Y$ be the projection maps. The maps $(q_i)_* p_i^*$ are a $k$-basis for the space of maps $k[X] \to k[Y]$ in $\Perm(G)$ (Proposition~\ref{prop:Perm-basis}). We define $\Phi((q_i)_* p_i^*) = \Psi(q_i)_* \Psi(p_i)^*$, and extend $\Phi$ linearly to arbitrary morphisms. It is clear that $\Phi$ preserves identity morphisms.

We now show that $\Phi$ is compatible with composition. Let $X$, $Y$, and $Z$ be three $G$-sets, let $A$ be an orbit on $X \times Y$ that is finite over $X$, and let $B$ be an orbit on $Y \times Z$ that is finite over $Y$. Consider the following diagram
\begin{displaymath}
\xymatrix{
&& C \ar[ld]_c \ar[rd]^{c'} \\
& A \ar[ld]_a \ar[rd]^{a'} && B \ar[ld]_b \ar[rd]^{b'} \\
X && Y && Z }
\end{displaymath}
where $C$ is the fiber product of $A$ and $B$ over $Y$ and the morphisms are projections. Let $C_1, \ldots, C_n$ be the orbits on $C$ and let $\ol{C}_i$ be the image of $C_i$ in $X \times Z$. Since finite morphisms are stable under base change, $C$ is finite over $A$ and thus over $X$; hence each $\ol{C}_i$ is also finite over $X$, and so $C_i$ is finite over $\ol{C}_i$. Let $d_i$ be the degree of the map $\pi_i \colon C_i \to \ol{C}_i$. Let $p_i \colon C_i \to X$ and $q_i \colon C_i \to Z$, and let $\ol{p}_i$ and $\ol{q}_i$ be the analogous maps from $\ol{C}_i$. Now, working in $\Perm(G)$, we have
\begin{displaymath}
b'_* b^* a'_* a^* = (b'c')_* (ac)^* = \sum_{i=1}^n (q_i)_* p_i^* = \sum_{i=1}^n (\ol{q}_i \pi_i)_* (\ol{p}_i \pi_i)^* = \sum_{i=1}^n d_i (\ol{q}_i)_* \ol{p}_i^*.
\end{displaymath}
This identity expresses the composition on the left side as a linear combination of basis vectors. Since $\Psi$ is compatible with finite morphisms, we have $\Psi(\pi_i)_* \Psi(\pi_i)^* = d_i$. Also, since $\Psi$ is left-exact, the square in the above diagram remains cartesian after applying $\Psi$, and so the push-pull identity in the first step above remains valid in $\cT$ by \cite[Proposition~3.15]{delmap}. Thus the above calculation can be carried out in $\cT$ as well, and yields
\begin{displaymath}
\Psi(b')_* \Psi(b)^* \Psi(a')_* \Psi(a)^* = \sum_{i=1}^n d_i \Psi(\ol{q}_i)_* \Psi(\ol{p}_i)^*.
\end{displaymath}
These two identities thus show
\begin{displaymath}
\Phi((b'_* b^*) \circ (a'_* a^*)) = \Phi(b'_* b^*) \circ \Phi(a'_* a^*),
\end{displaymath}
and so $\Phi$ is compatible with composition.

We have thus constructed a well-defined $k$-linear functor $\Phi$. For $G$-sets $X$ and $Y$, we have a natural isomorphism
\begin{displaymath}
i_{X,Y} \colon \Phi(k[X] \otimes k[Y]) \to \Phi(k[X]) \otimes \Phi(k[Y])
\end{displaymath}
since $\Psi$ is compatible with products. Since the associativity and unit constraints in $\Perm(G)$ are induced by those on $\bS(G)$, it follows that the isomorphism $i$ is also compatible with these constraints. It remains to show that $i$ is natural in $X$ and $Y$. Suppose $f \colon X' \to X$ is a map of $G$-sets. One easily verifies that $i_{X,Y}$ is natural for $f_* \colon k[X'] \to k[X]$; the key point is that $f_* \otimes \id_{k[Y]} = (f \times \id_Y)_*$ and $\Psi$ is compatible with products. Similarly, if $f$ is finite then $i_{X,Y}$ is compatible with $f^*$. Since such morphisms generate all morphisms in $\Perm(G)$, it follows that $i$ is natural.

We have thus shown that $\Phi$ is naturally a tensor functor. It is clear that $\Psi \mapsto \Phi$ is functorial for isomorphisms, and that this construction is quasi-inverse to $\Phi \mapsto \hat{\Phi}$. This completes the proof.
\end{proof}

\begin{remark}
The definition of $\Perm(G)$ and the above results extend easily to the relative case, in which one works with $\sE$-smooth sets throughout (for some stabilizer class $\sE$).
\end{remark}

\subsection{The symmetric group} \label{ss:symgp}

Let $\fS$ be the infinite symmetric group acting on the set $\Omega = \{1, 2, \ldots\}$. For the purposes of this section, one can take $\fS$ to be the union of the finite symmetric groups, or the group of all self-bijections of $\Omega$; it makes no difference. This is the prototypical example of an oligomorphic group, and case of primary interest in this paper.

Recall that $\fS(n)$ is the subgroup of $\fS$ fixing $\{1, \ldots, n\}$ pointwise. We mention three stabilizer classes in $\fS$:
\begin{itemize}
\item The collection of all open subgroups. Any open subgroup is conjugate to $H \times \fS(n)$ for some subgroup $H$ of the finite symmetric group $\fS_n$ \cite[Proposition~14.1]{repst}. A transitive $\fS$-set is thus isomorphic to $\Omega^{[n]}/H$ for some $n$ and some $H \subset \fS_n$.
\item The collection $\sE$ of all conjugates of the subgroups $\fS(n)$, for $n \ge 0$. These are exactly the subgroups that appear as stabilizers of points in $\Omega^{[n]}$. An $\sE$-smooth transitive $\fS$-set is isomorphic to $\Omega^{[n]}$ for some $n$. We let $\cE = \bS(\fS, \sE)$ be the category of $\sE$-smooth $\fS$-sets in what follows.
\item The collection $\sY$ of Young subgroups, i.e., subgroups conjugate to $\fS_{\lambda} \times \fS(n)$ for some partition $\lambda$ of $n$, where $\fS_{\lambda} \subset \fS_n$ is the Young subgroup. A $\sY$-smooth transitive $\fS$-set is isomorphic to $\Omega^{(\lambda)} = \Omega^{[n]}/\fS_{\lambda}$ for some $\lambda$. The category of $\sY$-smooth $\fS$-sets is the category $\cY$ studied in \S \ref{s:young}.
\end{itemize}
We have established a universal property for $\cY$ (Proposition~\ref{prop:Y-comb}). The category $\cE$ has a simpler universal property:

\begin{proposition} \label{prop:Sym-E-univ}
Let $\cS$ be a lextensive category. We have an equivalence of groupoids
\begin{displaymath}
\LEx^{\oplus}(\cE, \cS) \to \{ \text{$\Delta$-complemented objects in $\cS$} \}
\end{displaymath}
given by $\Psi \mapsto \Psi(\Omega)$. Moreover, $\Psi \in \LEx^{\oplus}(\cE, \cS)$ is faithful if and only if $\Psi(\Omega)$ is infinite-like.
\end{proposition}

\begin{proof}
See \cite[Proposition~5.3]{delmap}.
\end{proof}

Recall that $k$ is our coefficient field of characteristic $p$. For a $p$-adic integer $t \in \bZ_p$, there is a unique $k$-valued measure $\mu_t$ on $\fS$ characterized by $\mu_t(\Omega^{(n)}) = \binom{t}{n}$ for all $n \ge 0$ \cite[\S 14.7]{repst}. The measure $\mu_t$ defines a measure relative to $\sY$, and one can show that these are all the measures relative to $\sY$ \cite[Remark~14.15]{repst}.

The stabilizer class $\sE$ behaves differently regarding measures: for any $t \in k$, there is a unique measure $\mu_t$ on $\fS$ relative to $\sE$ satisfying $\mu_t(\Omega) = t$, and these account for all such measures \cite[Proposition~14.16]{repst}. Let
\begin{displaymath}
\cR_t = \uPerm(\fS, \sE, \mu_t)
\end{displaymath}
be the associated tensor category. It too has a universal property:

\begin{proposition} \label{prop:Rt-univ}
For a Karoubian tensor category $\cT$, we have an equivalence of groupoids
\begin{displaymath}
\Fun^{\otimes}(\cR_t, \cT) \to \{ \text{\'etale algebras in $\cT$ of categorical dimension $t$} \}
\end{displaymath}
given by $\Phi \mapsto \Phi([\Omega])$.
\end{proposition}

\begin{proof}
We apply the relative version of Proposition~\ref{prop:oligo-univ}. Giving an additive left-exact functor $\cE \to \Et(\cT)$ is equivalent to giving an object in $\Et(\cT)$ by Proposition~\ref{prop:Sym-E-univ}, since all objects in $\Et(\cT)$ are $\Delta$-complemented. One then verifies that the functor corresponding to $X \in \Et(\cT)$ is compatible with $\mu_t$ if and only if $\cO(X)$ has dimension $t$. We omit the details.
\end{proof}

\begin{remark}
If $t \notin \bF_p$ then $\cR_t$ does not admit any abelianization: indeed, the dimension $d$ of an object in a rigid abelian tensor category satisfies $d^p = d$. If $t \in \bF_p$ then the abelianizations of $\cR_t$ can be determined from Theorem~\ref{mainthm}: they are the categories $\uRep(\fS_u)$, where $u \in \bZ_p$ lifts $t$, and the categories $\Rep(\fS_n)$, where $n \in \bN$ lifts $t$. The space of abelianizations is the clopen subset of $\sW$ consisting of points lifting $t$. (Here $\sW$ is as in \S \ref{ss:abel}.)
\end{remark}

\begin{remark}
The category $\cR_t$ is equivalent to the category $\Rep_1(S_t, k)$ of \cite[Definition~2.17]{Deligne}; this is closely related to the additive envelope of the partition category with parameter $t$. The Karoubi envelope of $\cR_t$ is what Deligne called $\Rep(S_t, k)$. Proposition~\ref{prop:Rt-univ} is essentially equivalent to Deligne's universal property \cite[Proposition~8.3]{Deligne}.
\end{remark}

\end{document}